\documentclass[a4paper,11pt,reqno]{amsart}

\usepackage[T1]{fontenc}
\usepackage{lmodern}
\usepackage{microtype}
\usepackage[a4paper,textwidth=160mm,textheight=235mm,centering,headheight=14pt,headsep=7mm]{geometry}
\usepackage{amsmath,amssymb,mathtools,mathrsfs,esint}
\usepackage{xcolor}
\definecolor{refblue}{RGB}{35,75,110}
\usepackage[
unicode,
colorlinks=true,
linkcolor=blue,
citecolor=blue,
urlcolor=blue
]{hyperref}
\usepackage[noabbrev]{cleveref}
\numberwithin{equation}{section}
\allowdisplaybreaks[1]
\theoremstyle{plain}
\newtheorem{theorem}{Theorem}[section]
\newtheorem{lemma}[theorem]{Lemma}
\newtheorem{proposition}[theorem]{Proposition}
\newtheorem{corollary}[theorem]{Corollary}
\theoremstyle{definition}

\theoremstyle{remark}
\newtheorem{remark}[theorem]{Remark}
\crefname{theorem}{Theorem}{Theorems}
\crefname{lemma}{Lemma}{Lemmas}
\crefname{proposition}{Proposition}{Propositions}
\crefname{corollary}{Corollary}{Corollaries}
\crefname{definition}{Definition}{Definitions}
\crefname{remark}{Remark}{Remarks}
\crefname{equation}{equation}{equations}
\crefname{section}{Section}{Sections}
\crefname{subsection}{Section}{Sections}

\newcommand{\R}{\mathbb{R}}

\newcommand{\cA}{\mathcal{A}}

\newcommand{\eps}{\varepsilon}
\newcommand{\dd}{\,\mathrm{d}}

\newcommand{\Efl}{\mathcal E_{s+\ln}}
\newcommand{\El}{\mathcal E_{\ln}}
\newcommand{\Es}{\mathcal E_s}
\newcommand{\QL}{\mathcal Q_L}
\newcommand{\Hfl}{\mathcal H^{s+\ln}}
\newcommand{\Hflzero}{\mathcal H_0^{s+\ln}}
\newcommand{\lam}{\lambda_1^{s+\ln}}
\newcommand{\Ext}{\operatorname{Ext}_s}
\newcommand{\wgt}{z^{1-2s}}
\newcommand{\one}{\mathbf 1}
\newcommand{\sphere}{\mathbb S}
\newcommand{\cD}{\mathcal D}
\newcommand{\pl}{\phi_L}

\hypersetup{
  pdftitle={Quantitative rearrangement and sharp Faber--Krahn stability for the fractional-logarithmic Laplacian},
  pdfsubject={Research manuscript},
  pdfauthor={Huyuan Chen, Rui Chen, and Bobo Hua}
}

\title[Quantitative rearrangement and Faber--Krahn stability]
{Quantitative Fractional Rearrangement and
Sharp Faber--Krahn Stability}

\author{Huyuan Chen}
\address{Center for Mathematics and Interdisciplinary Sciences,
Fudan University, Shanghai 200433, China;
Shanghai Institute for Mathematics and Interdisciplinary Sciences,
Shanghai 200433, China}
\email{chenhuyuan@yeah.net; chenhuyuan@simis.cn}

\author{Rui Chen}
\address{School of Mathematical Sciences, Fudan University,
Shanghai 200433, China;
Brandenburg University of Technology Cottbus--Senftenberg,
03046 Cottbus, Germany}
\email{chenrui23@m.fudan.edu.cn}

\author{Bobo Hua}
\address{School of Mathematical Sciences, Fudan University,
Shanghai 200433, PR China;
Shanghai Center for Mathematical Sciences, Fudan University,
Shanghai 200433, PR China}
\email{bobohua@fudan.edu.cn}

\date{}



\begin{document}
\raggedbottom

\begin{abstract}
We establish a quantitative rearrangement inequality
for general nonnegative functions, controlling the
squared Fraenkel asymmetry by the fractional
P\'olya--Szeg\H{o} deficit and the energy distance
of the rearrangement from a radial comparison function
satisfying two-sided boundary power bounds.
As applications, we prove a sharp quadratic
Faber--Krahn inequality for the fractional-logarithmic
Laplacian on small-volume domains, with optimal
stability scale $R^{-2s}\log(1/R)$, and sharp quadratic
stability for fractional Poincar\'e--Sobolev inequalities
throughout the subcritical range.
We further determine the optimal small-order
dependence of the fractional stability constant,
$\kappa_n(s)\asymp_n s$ as $s\downarrow0$,
and obtain the sharp quadratic Faber--Krahn
inequality for the logarithmic Laplacian.
\end{abstract}

\maketitle

\section{Introduction and main results}\label{sec:intro}

The classical Faber--Krahn inequality states that balls
minimize the first Dirichlet eigenvalue of the Laplacian
among open sets of prescribed measure. Write $B_R=B_R(0)$ and $B=B_1$.
For an open set
$\Omega\subset\R^n$ with $0<|\Omega|<\infty$, let
$R_\Omega=(|\Omega|/\omega_n)^{1/n}$, where
$\omega_n=|B_1|$. Then $\lambda_1(\Omega)
\ge\lambda_1(B_{R_\Omega}),$
where $\lambda_1$ denotes the first Dirichlet
eigenvalue of the classical Laplacian.
Its sharp quantitative form~\cite{BDPV} asserts that
\[
R_\Omega^2\bigl(
\lambda_1(\Omega)
-\lambda_1(B_{R_\Omega})
\bigr)
\ge c_n\cA(\Omega)^2,
\]
where the Fraenkel asymmetry is defined by
\[
\cA(\Omega)
=
\inf_{y\in\R^n}
\frac{|\Omega\triangle B_{R_\Omega}(y)|}{|\Omega|}.
\]

\subsection{Earlier quantitative inequalities}

Faber~\cite{Fab} and Krahn~\cite{Kra,Krb} proved the
classical Faber--Krahn inequality. Early quantitative
estimates were obtained by Melas~\cite{Mel} and
Hansen and Nadirashvili~\cite{HN}, under geometric
or topological assumptions. Fusco, Maggi and
Pratelli~\cite{FMP08} established the sharp
quantitative isoperimetric inequality and subsequently
obtained a fourth-power Faber--Krahn estimate for
general open sets~\cite{FMP09}. A third-power estimate
with an explicit constant follows from
\cite[Theorem~7.11]{BDP}. Brasco, De Philippis and
Velichkov~\cite[Main Theorem]{BDPV} proved the optimal
quadratic inequality. Their proof passes through
torsional rigidity and uses a selection principle
and free-boundary regularity to reduce the problem
to nearly spherical sets, where the second variation
gives the quadratic bound. We refer to
\cite[Section~7.2]{BDP} for further historical results
and the relation with the Saint--Venant inequality.

Quantitative rearrangement inequalities were studied
by Cianchi, Esposito, Fusco and Trombetti~\cite{CEFT}.
Allen, Kriventsov and Neumayer established
linear-to-nonlinear stability principles~\cite{AKNlin}
and sharp estimates controlling both the domain
asymmetry and the first eigenfunction~\cite{AKNsharp}.
Their subsequent work~\cite{AKNres} controls
resolvents and higher Dirichlet eigenfunctions.
Fleschler, Tolsa and Villa~\cite{FTV} obtained
quantitative spectral inequalities involving
Newtonian capacity and Hausdorff content.
Fusco and Zhang~\cite[Theorem~1.1]{FZ}
extended sharp quadratic Faber--Krahn stability
to the Dirichlet $p$-Laplacian.
Quantitative inequalities for the expected
lifetime of Brownian motion were obtained
by Kim~\cite{Kim}.

For the restricted fractional Laplacian,
the qualitative Faber--Krahn inequality follows
from symmetric rearrangement;
see \cite{AL,BLP,BCV}.
Brasco, Cinti and Vita~\cite[Theorem~1.3]{BCV}
proved a quantitative inequality with asymmetry
power $3/s$ and conjectured the optimal power $2$.
For bounded Lipschitz sets satisfying a uniform
exterior-ball condition, their
Theorem~6.3 improves the power to $2+1/s$.
Their argument uses the Caffarelli--Silvestre
extension~\cite{CS} and quantitative isoperimetry
on its horizontal level sets. The nonoptimal
exponents arise when the asymmetry of these
level sets is transferred to the original domain
at extension height zero. Related results include
fractional shape derivatives~\cite{DFW},
the second variation of fractional torsion
at the ball~\cite{GNRvar}, and
quantitative Faber--Krahn inequalities for
mixed local and nonlocal operators~\cite{BDVV}.
Brandolini, de Bonis, Ferone, Piscitelli and
Volzone~\cite{BDFPV} established a fractional
Kohler--Jobin comparison relating the first
Dirichlet eigenvalue to fractional torsional
rigidity.

For the logarithmic Laplacian, Chen and
Weth~\cite{CW} developed the Dirichlet theory,
proved a qualitative Faber--Krahn inequality
for bounded Lipschitz sets, and identified
the first-order asymptotics of the principal
fractional eigenvalue as $s\downarrow0$.
Feulefack, Jarohs and Weth
\cite[Theorem~1.1]{FJW} extended the eigenvalue
asymptotics to higher eigenvalues and established
convergence results for the corresponding
eigenfunctions. Further spectral estimates
were obtained by Laptev and Weth~\cite{LW},
while Chen, Hauer and Weth~\cite{CHW}
studied an extension characterization.
The equality case of the logarithmic
Faber--Krahn inequality on bounded Lipschitz
sets is also addressed in
\cite[Theorem~1.4]{CCHua}.
Feulefack~\cite{Feul} studied the distinct
logarithmic Schr\"odinger operator
$(I-\Delta)^{\ln}$, whose Fourier symbol is
$\log(1+|\xi|^2)$.

For the fractional-logarithmic Laplacian,
Chen, Chen and Hauer~\cite{CCH} established
its singular-integral representation,
Dirichlet energy spaces, spectral properties,
and eigenvalue asymptotics. Chen, Chen and
Hua~\cite[Theorems~1.1--1.2]{CCHua}
proved that balls minimize the first
Dirichlet eigenvalue at sufficiently small
volume and constructed counterexamples
at large volume using anisotropic boxes.
Further results concern potential theory
and regularity~\cite{ChenPot}, and the
conformal fractional-logarithmic operator
on the sphere~\cite{CCHsphere}.
The integral kernel of $(-\Delta)^{s+\ln}$
has a negative part at large distances.
Since small measure does not imply bounded
diameter, controlling this negative interaction
requires estimates beyond the fractional
rearrangement inequality.

Two recent works are particularly relevant
to our approach. Guerra, Machado and
Ramos~\cite{GMR} gave a direct proof of
the sharp classical Faber--Krahn inequality
with a computable dimensional constant.
Their proof controls the variation of the
asymmetry of torsion superlevel sets
using the Cauchy--Schwarz and isoperimetric
deficits, without a selection principle. Goldman, Novaga and Ruffini
\cite[Theorems~1.1--1.2]{GNR}
extended this approach to the restricted
fractional Laplacian, proving sharp quadratic
Faber--Krahn and Saint--Venant inequalities.
They work with the horizontal level sets
of the Caffarelli--Silvestre extension
of the fractional torsion function.
A weak vertical flux identity and
weighted averages recover the asymmetry
at extension height zero.

Motivated by these results, we establish
a quantitative rearrangement inequality
for general nonnegative functions,
without requiring a torsion equation.
We obtain horizontal estimates independent
of the support diameter and control the
part of the domain where the function vanishes.
The resulting inequality yields sharp
fractional-logarithmic stability and,
through uniform Bessel extension estimates,
the optimal small-order fractional stability.

\subsection{Quantitative rearrangement and fractional-logarithmic stability}

For a nonnegative function $f$, let $f^*$ denote
its symmetric decreasing rearrangement.
The energy spaces, quadratic forms, and Dirichlet
eigenvalues are defined in \cref{sec:realizations}.

Our first theorem controls the Fraenkel asymmetry
by the fractional P\'olya--Szeg\H{o} deficit and
the energy distance from a prescribed radial function.
The comparison function need not satisfy an
eigenvalue or torsion equation; only radial
monotonicity and two boundary power bounds are required.
Write $d(x)=1-|x|$ for $x\in B$.

\begin{theorem}\label{thm:functional}
Let $n\ge2$, $0<s<1$, and
$0<\eta<\min\{s,1-s,1/6\}$.
Suppose that $\phi\in\mathcal H^s(\R^n)$ is
nonnegative, radial, and radially nonincreasing,
with $\|\phi\|_2=1$, and vanishes almost everywhere
in $\R^n\setminus B$. Assume that there exist
$c_0,C_0>0$ such that, for almost every $x\in B$,
\begin{equation}\label{eq:powers}
c_0d(x)^{s+\eta}
\le\phi(x)\le
C_0d(x)^{s-\eta}.
\end{equation}
Then, for every open set $D\subset\R^n$
with $|D|=\omega_n$ and every
nonnegative $f\in\mathcal H^s(\R^n)$ satisfying
$\|f\|_2=1$ and vanishing almost everywhere
in $\R^n\setminus D$,
\begin{equation}\label{eq:functional}
\cA(D)^2
\le C\left[
\Es(f,f)-\Es(f^*,f^*)
+\Es(f^*-\phi,f^*-\phi)
\right],
\end{equation}
where $C$ depends only on $n,s,\eta,c_0,C_0$.
\end{theorem}

Unlike the fractional Saint--Venant inequality
in~\cite{GNR}, \cref{thm:functional} applies
to general nonnegative functions without requiring
a torsion equation. The comparison function $\phi$
need only satisfy the boundary bounds
\eqref{eq:powers}, and $f$ may vanish on a subset
of $D$ of positive measure. The fractional
rearrangement deficit controls the deviation
from radial symmetry, while the energy distance
from $\phi$ also controls $|D\setminus\{f>0\}|$.

Our proof builds on the level-set methods of
\cite{GMR,GNR}. Using a bounded radial flow,
\cref{lem:horizontal} gives a horizontal estimate
independent of the support diameter, removing
the confinement dependence in
\cite[Proposition~3.4]{GNR}.
Consequently, the extension from bounded sets
to arbitrary open sets of finite measure requires
only direct approximation, rather than the
quantitative truncation in \cite[Section~4]{GNR}.
The positive kernel representation in
\cref{lem:lift} yields the radial derivative
estimates in \cref{lem:radial-estimates}.
Following \cite[Lemma~3.5 and
Proposition~3.6]{GNR}, \cref{lem:flux}
establishes the weak vertical flux identity
for general nonnegative functions.
Combined with \cref{lem:window}, these estimates
control moving and fixed radial averages down
to height zero. The boundary lower bound
in \eqref{eq:powers} then controls the missing
part of the support. The condition $\eta<1/6$
ensures that the averaging denominators remain
positive at the transition height.

\begin{remark}
For $s=1$ and $f\in H_0^1(D)$, an analogue of
\eqref{eq:functional} holds when $\phi$ is the
normalized first Dirichlet eigenfunction of
$-\Delta$ on $B$, by its eigenvalue equation
and the sharp Faber--Krahn inequality \cite{BDPV}.
However, the estimate fails for some radial
nonincreasing comparison functions, even under
the boundary bounds
$c_0d^{1+\eta}\le\phi\le C_0d^{1-\eta}$
with $0<\eta<1/6$.

Indeed, let $a_j=8^{-j}$ and choose a normalized
radial nonincreasing $\phi\in H_0^1(B)$ with
$\phi\asymp d^{1+\eta}$ and $|\nabla\phi|\le Cd^\eta$,
constant on each annulus
$B_{1-2a_j}\setminus B_{1-4a_j}$.
Set $T_j=\operatorname{diag}(e^{a_j},e^{-a_j},1,\ldots,1)$
and $D_j=T_jB$.
Keeping the inner level sets unchanged and applying
$T_j$ to the outer ones, with a constant function
on the intervening region, gives positive functions
$f_j\in H_0^1(D_j)$ with $f_j^*=\phi$.
Since $\det T_j=1$, we have $|D_j|=|B|$ and
$\cA(D_j)\asymp a_j$. Moreover,
\[
\begin{aligned}
\|\nabla f_j\|_2^2-\|\nabla\phi\|_2^2
&\le Ca_j^2
\int_{B\setminus B_{1-2a_j}}|\nabla\phi|^2\,\dd x\le Ca_j^{3+2\eta}
=o(\cA(D_j)^2).
\end{aligned}
\]
Since $f_j^*=\phi$, the comparison term vanishes,
and the quadratic estimate fails.
\end{remark}

\smallskip

We next apply \cref{thm:functional} to the
fractional-logarithmic Laplacian. For $0<R<1$, set
$L_R=2\log(1/R)$ and $S_s(R)=R^{-2s}\log(1/R)$.
The following theorem strengthens the small-volume
Faber--Krahn inequality in~\cite{CCHua} by a sharp
quadratic remainder.

\begin{theorem}\label{thm:main}
Let $n\ge2$ and $0<s<1$.
There exist constants $R_0\in(0,1)$ and
$c,C,\eps_0>0$, depending only on $n,s$,
such that the following statements hold: for every $R\in(0,R_0)$ and every open set
$\Omega\subset\R^n$ with $|\Omega|=|B_R|$,
\begin{equation}\label{eq:main}
\lam(\Omega)-\lam(B_R)
\ge cS_s(R)\cA(\Omega)^2.
\end{equation}

Moreover, for every $R\in(0,R_0)$ and
$|\eps|\le\eps_0$, let
\[
T_\eps=\operatorname{diag}
(e^\eps,e^{-\eps},1,\ldots,1),
\qquad
E_{R,\eps}=RT_\eps B.
\]
Then $c|\eps|\le\cA(E_{R,\eps})\le C|\eps|$,
and
$0\le\lam(E_{R,\eps})-\lam(B_R) \le CS_s(R)\eps^2$.
\end{theorem}

The proof begins with the scaling identity
\eqref{eq:scale}, which reduces the small-volume
problem to the shifted form $\QL=\Efl+L\Es$
on sets of measure $\omega_n$. The comparison
must use the exact first ball eigenvalue
$\lambda_L$: an approximation by
$L\lambda_{1}^{s}(B)+O(1)$ would leave an error
that cannot be absorbed near equality.
In \cref{lem:rearr}, we retain the fractional
rearrangement deficit, while \cref{lem:gap}
uses the ball spectral gap to control the
fractional energy distance to its first
eigenfunction $\phi_L$. Together, these give
the spectral comparison \eqref{eq:transfer}.
The interior estimates in \cref{lem:interior}
and the boundary barriers in
\cref{prop:barriers} verify the assumptions
of \cref{thm:functional}, with constants
independent of sufficiently large $L$.
The barriers follow by differentiating
Dyda's formula~\cite[Theorem~1]{Dyda}
in the fractional order while keeping
the boundary exponent fixed.

A further difficulty is that the
fractional-logarithmic kernel changes sign
at large distances, so the nonnegative
comparison does not directly apply to
signed test functions. In \cref{lem:signed},
we separate the positive and negative
parts and use the loss in the measures
of their supports to absorb the negative-kernel
interaction, following
\cite[proof of Theorem~1.1, Step~2]{CCHua}.
This preserves the quadratic estimate
without restricting the diameter of the domain.
For sharpness, we use volume-preserving
ellipsoids and the affine Fourier energy
identity, together with
\cite[Lemma~5.1]{GNR}.
The resulting upper bound shows that
neither the asymmetry exponent $2$ nor
the order $S_s(R)$ can be improved.
The optimal numerical constants are not
determined. In particular, $\lam(\Omega)=\lam(B_R)$
forces $\Omega$ to agree with a ball
up to a set of measure zero.

\smallskip

We also apply \cref{thm:functional} to the
fractional Poincar\'e--Sobolev inequalities.
The following theorem improves the asymmetry
exponent in \cite[Theorem~1.3]{BCV} to the
optimal value $2$ throughout the subcritical range.

\begin{theorem}\label[theorem]{thm:frac-sobolev}
Let $n\ge2$, $0<s<1$, and
$1\le q<2_s^*:=2n/(n-2s)$. For every open set
$\Omega\subset\R^n$ with $0<|\Omega|<\infty$, set
\[
\Lambda_{s,q}(\Omega)
:=
\inf_{\substack{u\in\mathcal H_0^s(\Omega),\,
\|u\|_q=1}}\Es(u,u).
\]
There exists $c=c(n,s,q)>0$ such that
\[
R_\Omega^{2s+n(2/q-1)}
\bigl(
\Lambda_{s,q}(\Omega)
-\Lambda_{s,q}(B_{R_\Omega})
\bigr)
\ge c\cA(\Omega)^2.
\]
The power $2$ cannot be decreased.
\end{theorem}

The proof uses an auxiliary Dirichlet problem on $B$,
whose right-hand side is determined by the rearrangement
of a minimizer on $\Omega$.
By convex duality (cf.~\cite[Theorem~2.10]{Carlen}),
we control the fractional energy distance to the solution
of this problem by the Rayleigh deficit.
Uniform two-sided boundary bounds then allow us to
apply \cref{thm:functional} throughout the subcritical
range.
The optimality of the exponent follows from
volume-preserving ellipsoidal perturbations.

\begin{remark}
For $q=1$ and $q=2$, \cref{thm:frac-sobolev}
recovers the sharp fractional Saint--Venant and
Faber--Krahn inequalities, respectively,
proved in \cite{GNR}. The case $q=2$ also follows from \cref{thm:main}.
Indeed, for every fixed open set $D\subset\R^n$
with $|D|=\omega_n$, the scaling identity
and the Rayleigh characterization give
\[
\lim_{R\downarrow0}
\frac{\lam(RD)-\lam(B_R)}{2S_s(R)}
=
\lambda_1^s(D)-\lambda_1^s(B).
\]
Thus, dividing \eqref{eq:main} by $2S_s(R)$
and passing to the limit as $R\downarrow0$, we obtain
\[
\lambda_1^s(D)-\lambda_1^s(B)
\ge\frac c2\cA(D)^2.
\]
\end{remark}

\subsection{Uniform fractional stability and the logarithmic limit}

The constant in \cref{thm:frac-sobolev} may depend
on $s$. To determine its order as $s\downarrow0$,
define the optimal stability constant at unit-ball
volume by
\[
\kappa_n(s)
=\inf_{\substack{
D\subset\R^n\ \mathrm{open},\ |D|=\omega_n\\
\cA(D)>0}}
\frac{\lambda_{1}^{s}(D)-\lambda_{1}^{s}(B)}
{\cA(D)^2}.
\]
The following theorem determines the order of
$\kappa_n(s)$, with a lower bound uniform over
all admissible domains.

\begin{theorem}\label[theorem]{thm:small-order}
For every $n\ge2$, there exist
$s_0\in(0,1/4)$ and $c_n,C_n>0$, depending only on $n$,
such that, for every $0<s<s_0$ and every open set
$D\subset\R^n$ with $|D|=\omega_n$,
\begin{equation}\label{eq:uniform-small}
\lambda_{1}^{s}(D)-\lambda_{1}^{s}(B)
\ge c_n s\,\cA(D)^2.
\end{equation}
For every $0<s<s_0$, the best constant satisfies
$c_ns\le\kappa_n(s)\le C_ns$.
\end{theorem}

By fractional homogeneity, \eqref{eq:uniform-small}
also gives, for every open set $\Omega\subset\R^n$
with $0<|\Omega|<\infty$,
\[
R_\Omega^{2s}
\bigl(\lambda_{1}^{s}(\Omega)
-\lambda_{1}^{s}(B_{R_\Omega})\bigr)
\ge c_ns\cA(\Omega)^2.
\]

The main difficulty is to obtain a lower bound
with a constant independent of $s$.
The fixed-order estimates of \cite{GNR}
do not provide the required dependence as
$s\downarrow0$. We instead compare the fractional
energy deficit divided by $s$ with the fixed
quadratic form
\[
\mathscr H(u)
=\int_{\R^n}\log(1+|\xi|^2)
|\widehat u(\xi)|^2\dd\xi.
\]
Using heat-semigroup rearrangement and the
small-order spectral asymptotics in
\cite[Theorem~1.1]{FJW},
\cref{lem:fixed-energy} controls the rearrangement
loss and the distance from the fractional ball
eigenfunction $\varphi_s$ in the energy $\mathscr H$.
In \cref{lem:bessel-ext}, we use the extension with
weight $\omega(z)=zK_0(z)^2$ from the Krein
representation in~\cite{DMY} and the variational
extension theory of~\cite{KM}. Unlike the fractional extension,
its reciprocal weight satisfies
$\int_0^{1/4}\omega(z)^{-1}\dd z<\infty$,
which gives an $L^2$ height estimate independent
of $s$. The uniform boundary lower bound in
\cref{lem:small-ball-profile} and the radial
derivative and vertical variation estimates in
\cref{lem:bessel-profile} then allow the moving
and fixed-averaging argument to be applied
with constants independent of $s$.
This yields the uniform functional estimate
in \cref{lem:uniform-corner} and hence
\eqref{eq:uniform-small}.

For the upper bound, we use volume-preserving
ellipsoids and the fractional ball eigenfunction
as a trial function. The uniform angular expansion
\eqref{eq:affine-angular} gives an eigenvalue
deficit of order at most $s\eps^2$, while
\cite[Lemma~5.1]{GNR} gives
$\cA(E_\eps)\asymp|\eps|$.
Thus $\kappa_n(s)\le C_ns$, proving that the
order $s$ is optimal. 
The uniform lower bound also permits passage
to the logarithmic limit.

The uniform estimate in \cref{thm:small-order}
also yields a sharp quantitative Faber--Krahn
inequality for the logarithmic Laplacian.
The first fractional eigenvalue of the unit ball
satisfies
$\lambda_{1}^{s}(B)=1+s\lambda_1^{\ln}(B)+o(s)$
as $s\downarrow0$, by
\cite[Theorem~1.5]{CW} and
\cite[Theorem~1.1(i)]{FJW}.
Passing to the limit in \eqref{eq:uniform-small}
gives the following result.

\begin{corollary}\label[corollary]{thm:log-endpoint}
For every $n\ge2$, there exists $c_n>0$ such that
every open set $\Omega\subset\R^n$ with
$0<|\Omega|<\infty$ satisfies
\begin{equation}\label{eq:log-sharp}
\lambda_1^{\ln}(\Omega)
-\lambda_1^{\ln}(B_{R_\Omega})
\ge c_n\cA(\Omega)^2.
\end{equation}
The power $2$ cannot be decreased.
\end{corollary}

For the lower bound, we apply
\eqref{eq:uniform-small} to each fixed normalized
$u\in C_c^\infty(D)$, where $|D|=\omega_n$.
The Fourier representation gives
$(\Es(u,u)-1)/s\to\mathcal E_{\ln}(u,u)$.
Together with the ball eigenvalue expansion,
this yields \eqref{eq:log-sharp} at unit-ball volume
after taking the Rayleigh infimum.
The scaling identity
$\lambda_1^{\ln}(tD)=\lambda_1^{\ln}(D)-2\log t$
then gives the inequality at every volume,
without an additional volume factor. For optimality, we also use the volume-preserving
ellipsoids $E_\eps=T_\eps B$.

\medskip
\Cref{sec:forms} establishes the Dirichlet
realizations, spectral comparisons, and ball
eigenfunction estimates.
\Cref{sec:levels} proves the horizontal
level-set estimates, weak vertical flux identity,
and radial derivative bounds.
These results are combined in \cref{sec:corner}
to prove \cref{thm:functional}.
\Cref{sec:applications} proves \cref{thm:main} and
\cref{thm:frac-sobolev}, including the optimality
of the corresponding stability estimates.
Finally, \cref{sec:fixed-energy} establishes
the uniform small-order inequality in \cref{thm:small-order} and
the logarithmic limit in \cref{thm:log-endpoint}.

\section{Dirichlet forms, rearrangement and ball estimates}
\label{sec:forms}

We first recall the Dirichlet energy spaces
and the associated quadratic forms.
The scaling identities reduce the
small-volume problem to the shifted form
$\QL$ on sets of normalized measure.
We then establish a rearrangement inequality
with a fractional energy remainder and a
uniform spectral estimate controlling the
fractional energy distance to the first
eigenfunction of $\QL$ on the unit ball.
Finally, we prove interior and boundary
bounds for this eigenfunction, with constants
independent of sufficiently large $L$, as
required in \cref{thm:functional}.

\subsection{Variational setting and notation}
\label{sec:realizations}

In this paper, we use the unitary Fourier transform
\[
\widehat u(\xi)
=(2\pi)^{-n/2}
\int_{\R^n}e^{-ix\cdot\xi}u(x)\dd x,
\]
and write
$\langle u,v\rangle=\int_{\R^n}u(x)v(x)\dd x$
for real-valued functions in $L^2(\R^n)$.
For $u\in C_c^\infty(\R^n)$, the fractional,
fractional-logarithmic, and logarithmic quadratic
forms are given by
\[
\Es(u,u)=\int_{\R^n}|\xi|^{2s}
|\widehat u(\xi)|^2\dd\xi,\quad
\Efl(u,u)=\int_{\R^n}|\xi|^{2s}\log|\xi|^2
|\widehat u(\xi)|^2\dd\xi,
\]
and
\[
\El(u,u)=\int_{\R^n}\log|\xi|^2
|\widehat u(\xi)|^2\dd\xi.
\]

For $\alpha\in\{s,s+\ln,\ln\}$, we define
the corresponding energy space by
$\mathcal H^\alpha(\R^n) :=\{u\in L^2(\R^n): \|u\|_{\mathcal H^\alpha}<\infty\}$,
equipped with the squared norm
\[
\|u\|_{\mathcal H^\alpha}^2
:=\int_{\R^n}w_\alpha(\xi)
|\widehat u(\xi)|^2\dd\xi,
\]
where
\[
w_\alpha(\xi)=
\begin{cases}
1+|\xi|^{2s},
&\alpha=s,\\
1+|\xi|^{2s}\log(2+|\xi|^2),
&\alpha=s+\ln,\\
1+\log(1+|\xi|^2),
&\alpha=\ln.
\end{cases}
\]
These energy spaces agree, up to equivalent norms,
with the corresponding spaces in~\cite{CCH,CCHua}.

For an open set $\Omega\subset\R^n$ of finite
positive measure, we define
\[
\mathcal H_0^\alpha(\Omega)
:=\overline{C_c^\infty(\Omega)}
^{\mathcal H^\alpha(\R^n)},
\qquad \alpha\in\{s,s+\ln,\ln\}.
\]
The corresponding first Dirichlet eigenvalues,
denoted by $\lambda_{1}^{s}(\Omega)$,
$\lam(\Omega)$, and $\lambda_1^{\ln}(\Omega)$,
respectively, are given by
\[
\inf_{\substack{
u\in\mathcal H_0^\alpha(\Omega),\,
\|u\|_2=1}}
\mathcal E_\alpha(u,u),
\qquad \alpha\in\{s,s+\ln,\ln\}.
\]

The fractional-logarithmic form is finite on
$\Hfl(\R^n)$ and satisfies
\[
\Efl(u,u)\ge-\frac{1}{es}\|u\|_2^2,
\qquad u\in\Hfl(\R^n),
\]
since $r^{2s}\log r^2\ge-1/(es)$ for $r\ge0$.
For the logarithmic form, every
$u\in\mathcal H_0^{\ln}(\Omega)$ satisfies
$\|\widehat u\|_\infty \le(2\pi)^{-n/2}|\Omega|^{1/2}\|u\|_2$.
Consequently,
\[
\int_{|\xi|<1}
|\log|\xi|^2|\,|\widehat u(\xi)|^2\dd\xi
\le C_n|\Omega|\|u\|_2^2.
\]
Together with the high-frequency bound,
this shows that $\El$ extends continuously
to $\mathcal H_0^{\ln}(\Omega)$ and satisfies
$\El(u,u)\ge-C_n|\Omega|\|u\|_2^2$ for $u\in\mathcal H_0^{\ln}(\Omega)$.

For arbitrary open sets, we retain the above
definitions by closure. In general, we only have
\[
\mathcal H_0^\alpha(\Omega)
\subseteq
\left\{
u\in\mathcal H^\alpha(\R^n):
u=0\ \text{a.e. in }\R^n\setminus\Omega
\right\},
\qquad \alpha\in\{s,s+\ln,\ln\},
\]
and the reverse inclusion requires additional
assumptions on $\Omega$.

\smallskip

Throughout, we work with real-valued functions,
since allowing complex-valued test functions does
not change the Rayleigh infima. For each quadratic
form above, the associated symmetric bilinear form
is defined by polarization:
\[
\mathcal E(u,v)
=\frac14\bigl[
\mathcal E(u+v,u+v)
-\mathcal E(u-v,u-v)
\bigr].
\]

Throughout, $c$ and $C$ denote positive constants
that may vary from line to line, with their
dependence specified when necessary.
In the small-order estimates, these constants
are independent of $s\in(0,s_0(n))$ once
$s_0(n)$ is fixed.
For nonnegative quantities $a$ and $b$,
we write $a\asymp b$ if
$cb\le a\le Cb$, with constants independent
of the parameters under consideration.
We write $t_+=\max\{t,0\}$,
$t_-=\max\{-t,0\}$, and $\one_E$ for the
indicator function of $E$.
We write $e_1=(1,0,\ldots,0)$ in each Euclidean
space under consideration and $T^{-T}=(T^{-1})^T$
for the inverse transpose of an invertible matrix $T$.
We denote by $\sphere^j$ the unit sphere
in $\R^{j+1}$, by $\mathscr H^j$ the
$j$-dimensional Hausdorff measure, and by
$\mathcal L^j$ the $j$-dimensional Lebesgue measure.
For $0<\mu(E)<\infty$, we set
\[
\fint_E h\dd\mu
:=\frac{1}{\mu(E)}\int_E h\dd\mu.
\]
The exact rearrangement deficit $\mathfrak d$
is defined in \cref{sec:levels}.

\begin{remark}
\label[remark]{rem:exhaustion}
Let $\Omega\subset\R^n$ be open with
$0<|\Omega|<\infty$, and set $\Omega_j=\Omega\cap B_j$.
We discard the finitely many initial indices for which
$|\Omega_j|=0$. For each of the three Rayleigh infima above, denoted
here by $\lambda$, the closure convention gives $\lambda(\Omega_j)\downarrow\lambda(\Omega).$
Indeed, the variational spaces increase with $j$,
and every function in $C_c^\infty(\Omega)$ belongs
to $C_c^\infty(\Omega_j)$ for all sufficiently large $j$.
The triangle inequality for symmetric differences gives
\[
\bigl||\Omega_j|\cA(\Omega_j)-|\Omega|\cA(\Omega)\bigr|
\le2|\Omega\setminus\Omega_j|.
\]
Thus $R_{\Omega_j}\to R_\Omega$ and
$\cA(\Omega_j)\to\cA(\Omega)$. The same variational
argument on the concentric balls gives
$\lambda(B_{R_{\Omega_j}})\to\lambda(B_{R_\Omega})$.
Consequently, it suffices to prove the spectral
inequalities for bounded open sets; exhaustion
preserves all constants and the stated volume restrictions.
\end{remark}

\subsection{Rescaling and rearrangement inequalities}
\label{sec:rescaling}

Let $D\subset\R^n$ be an open set of finite positive
measure. For $L\in\R$, define the shifted quadratic
form and its first Rayleigh value by
\[
\QL(u,v):=\Efl(u,v)+L\Es(u,v),
\qquad
F_L(D):=\inf_{\substack{u\in\Hflzero(D),\,
\|u\|_2=1}}\QL(u,u).
\]
For the reference ball $B$, we write $\lambda_L:=F_L(B)$.

\smallskip

For $R>0$ and $u(x)=R^{-n/2}v(x/R)$, we have $\widehat u(\xi)=R^{n/2}\widehat v(R\xi).$
Since the Fourier weights defining $\Hfl(\R^n)$
are comparable under each fixed dilation,
this change of variables induces an isomorphism
from $\Hflzero(D)$ onto $\Hflzero(RD)$.
Moreover,
\[
\Efl(u,u)
=R^{-2s}\bigl(\Efl(v,v)-2\log R\,\Es(v,v)\bigr).
\]
Consequently, setting $L_R:=-2\log R$, we obtain
(cf.~\cite[Lemma~4.1]{CCHua})
\begin{equation}\label{eq:scale}
\lam(RD)=R^{-2s}F_{L_R}(D).
\end{equation}

We next identify the Dirichlet energy spaces on balls
with the functions that vanish almost everywhere outside
the ball. This allows rearranged functions to be used
as ball competitors. For general open sets, this identification
may fail without additional assumptions on
the domain; see~\cite[Theorem~3.29]{McLean2000}
and~\cite[Section~3.5]{ChandlerWildeHewettMoiola2017}
for the fractional Sobolev spaces.

\begin{lemma}
\label{lem:ball-support}
Let $B\subset\R^n$ be an open ball. For
$\alpha\in\{s,s+\ln,\ln\}$, one has
\[
\mathcal H_0^\alpha(B)
=
\{u\in\mathcal H^\alpha(\R^n):
u=0\ \text{a.e. in }B^c\}.
\]
\end{lemma}

\begin{proof}[\textnormal{\textbf{Proof}}]
It suffices to prove the reverse inclusion for
the unit ball $B=B_1(0)$.
Let $u\in\mathcal H^\alpha(\R^n)$ vanish
almost everywhere on $B^c$.
For $0<t<1$, set $u_t(x)=u(x/t)$.
Then $u_t=0$ almost everywhere outside $B_t$, and $\widehat{u_t}(\xi)=t^n\widehat u(t\xi).$

Let $w_\alpha$ denote the Fourier weight defining
$\mathcal H^\alpha(\R^n)$. For $1/2\le t<1$,
$w_\alpha(\xi/t)\le Cw_\alpha(\xi)$ for $\xi\in\R^n$.
Hence, writing $T_tu(x)=u(x/t)$, we obtain
\[
\begin{aligned}
\|T_tu\|_{\mathcal H^\alpha}^2
&=t^n\int_{\R^n}w_\alpha(\xi/t)
|\widehat u(\xi)|^2\dd\xi\le C\|u\|_{\mathcal H^\alpha}^2.
\end{aligned}
\]
For $\varphi\in\mathcal S(\R^n)$,
the Fourier identity $\widehat{T_t\varphi}(\xi)
=t^n\widehat\varphi(t\xi)$
and dominated convergence give
$\|T_t\varphi-\varphi\|_{\mathcal H^\alpha}\to0$
as $t\uparrow1$.
Since $\mathcal S(\R^n)$ is dense in
$\mathcal H^\alpha(\R^n)$, the uniform bound
above yields
\[
\begin{aligned}
\|T_tu-u\|_{\mathcal H^\alpha}
&\le (C+1)\|u-\varphi\|_{\mathcal H^\alpha}+\|T_t\varphi-\varphi\|_{\mathcal H^\alpha}
\longrightarrow0
\end{aligned}
\]
by first letting $t\uparrow1$ and then
$\varphi\to u$ in $\mathcal H^\alpha(\R^n)$.

For fixed $t<1$, let $\rho_\varepsilon$ be a
standard mollifier with
$0<\varepsilon<1-t$. Then
$\rho_\varepsilon*u_t\in C_c^\infty(B)$.
Moreover, by dominated convergence in Fourier
variables,
$\|\rho_\varepsilon*u_t-u_t\|_{\mathcal H^\alpha} \longrightarrow0$ as $\varepsilon\downarrow0$.
A diagonal argument yields a sequence in
$C_c^\infty(B)$ converging to $u$ in
$\mathcal H^\alpha(\R^n)$.
The result for arbitrary balls follows by
translation and dilation.
\end{proof}

We recall the integral representation of the
fractional-logarithmic quadratic form
from~\cite[Section~2]{CCHua}. 
Set
\[
c_{n,s}
=\frac{4^s s\,\Gamma(n/2+s)}
{\pi^{n/2}\Gamma(1-s)},
\qquad
b_{n,s}=\partial_s\log c_{n,s},
\]
where $\Gamma$ denotes the gamma function.
For $L\in\R$, define the shifted kernel
\[
K_{s,L}(r):=
c_{n,s}(L+b_{n,s}-2\log r)r^{-n-2s},
\qquad r>0.
\]
The unshifted fractional-logarithmic kernel is
obtained by setting $L=0$.
Combining the integral representations of
$\Es$ and $\Efl$ established in~\cite{CCH}
(see also~\cite[Section~2]{CCHua}), we obtain,
for $u\in C_c^\infty(\R^n)$,
\begin{equation}\label{eq:kernel}
\QL(u,u)
=\frac12\iint_{\R^{2n}}
(u(x)-u(y))^2K_{s,L}(|x-y|)
\dd x\dd y.
\end{equation}

The Fourier definition shows that $\QL$ is
continuous on $\Hfl(\R^n)$. The next lemma separates
the positive singular kernel from its integrable negative
part and proves that positive and negative parts of a
function remain in $\Hfl(\R^n)$. These facts justify
the rearrangement and signed-test comparisons below.

For $L\in\R$, set
\begin{equation}\label{eq:rl}
    r_L:=e^{(L+b_{n,s})/2},
\qquad
K_{s,L}^\pm:=(K_{s,L})_\pm,
\end{equation}
and define
\[
I_L^\pm(u):=
\frac12\iint_{\R^{2n}}
(u(x)-u(y))^2K_{s,L}^\pm(|x-y|)
\dd x\dd y.
\]
We write $I_L^\pm(u,v)$ for the associated bilinear forms.

\begin{lemma}
\label[lemma]{lem:kernel-properties}
Let $0<s<1$ and $L\in\R$.
The following properties hold.
\begin{enumerate}
\item The kernel $K_{s,L}^+$ is nonnegative and
radially nonincreasing, with
\[
\operatorname{supp}K_{s,L}^+\subseteq[0,r_L],
\qquad
\operatorname{supp}K_{s,L}^-\subseteq[r_L,\infty).
\]
Moreover,
\[
K_{s,L}^-\in L^1(\R^n)\cap L^\infty(\R^n),
\qquad
I_L^-(u)\le2\|K_{s,L}^-\|_1\|u\|_2^2.
\]

\item For every $u\in\Hfl(\R^n)$,
both $I_L^+(u)$ and $I_L^-(u)$ are finite,
and
$\QL(u,u)=I_L^+(u)-I_L^-(u)$.

\item The positive-kernel energy satisfies
$\|u\|_2^2+I_L^+(u) \asymp\|u\|_{\Hfl}^2$.
Consequently,
$\Hfl(\R^n) = \{u\in L^2(\R^n):I_L^+(u)<\infty\}$.

\item If $\Phi:\R\to\R$ is Lipschitz
with $\Phi(0)=0$, then
$I_L^+(\Phi(u)) \le\operatorname{Lip}(\Phi)^2I_L^+(u)$.
In particular, $\Phi(u)\in\Hfl(\R^n)$
whenever $u\in\Hfl(\R^n)$.
\end{enumerate}
\end{lemma}

\begin{proof}[\textnormal{\textbf{Proof}}]
By the definition of $K_{s,L}$, we have
\[
K_{s,L}^+(r)=2c_{n,s}\log(r_L/r)\,
r^{-n-2s}\one_{(0,r_L)}(r),\quad
K_{s,L}^-(r)=2c_{n,s}\log(r/r_L)\,
r^{-n-2s}\one_{(r_L,\infty)}(r).
\]
The first kernel is radially nonincreasing on
$(0,\infty)$ and strictly decreasing on $(0,r_L)$.
The second belongs to
$L^1(\R^n)\cap L^\infty(\R^n)$.
Moreover,
\[
I_L^-(u)\le\iint_{\R^{2n}}
\bigl(u(x)^2+u(y)^2\bigr)
K_{s,L}^-(|x-y|)\dd x\dd y=2\|K_{s,L}^-\|_1\|u\|_2^2.
\]
This proves (1). For the remaining assertions, define
\[
m_L^\pm(\xi):=
\int_{\R^n}
(1-\cos(h\cdot\xi))K_{s,L}^\pm(|h|)\dd h.
\]
Plancherel's theorem and Tonelli's theorem give
\[
I_L^\pm(u)
=\int_{\R^n}m_L^\pm(\xi)
|\widehat u(\xi)|^2\dd\xi,
\]
with the integrals initially allowed to
take the value $+\infty$.
The kernel identity \eqref{eq:kernel} yields
$m_L^+(\xi)-m_L^-(\xi) =|\xi|^{2s}(\log|\xi|^2+L)$,
while $0\le m_L^-(\xi)\le2\|K_{s,L}^-\|_1.$
Since $m_L^+$ is nonnegative and bounded
on compact subsets of $\R^n$, and
\[
m_L^+(\xi)
=|\xi|^{2s}(\log|\xi|^2+L)+O(1)
\qquad |\xi|\to\infty,
\]
we obtain
$1+m_L^+(\xi) \asymp 1+|\xi|^{2s}\log(2+|\xi|^2)$.
Here the comparison constants may depend
on $n,s,L$. Consequently,
\[
\|u\|_2^2+I_L^+(u)=\int_{\R^n}(1+m_L^+(\xi))
|\widehat u(\xi)|^2\dd\xi\asymp\|u\|_{\Hfl}^2.
\]
This proves (3) and shows that
$I_L^+(u)<\infty$ for every
$u\in\Hfl(\R^n)$. Together with (1)
and the multiplier identity, it gives
\[
I_L^+(u)-I_L^-(u)=\int_{\R^n}
|\xi|^{2s}(\log|\xi|^2+L)
|\widehat u(\xi)|^2\dd\xi=\QL(u,u),
\]
which proves (2). Finally, let $\Phi:\R\to\R$ be Lipschitz
with $\Phi(0)=0$ and Lipschitz constant
$\operatorname{Lip}(\Phi)$. Then
$|\Phi(u(x))-\Phi(u(y))| \le\operatorname{Lip}(\Phi)|u(x)-u(y)|$
and hence
$I_L^+(\Phi(u)) \le\operatorname{Lip}(\Phi)^2I_L^+(u)$.
Since also $\|\Phi(u)\|_2
\le\operatorname{Lip}(\Phi)\|u\|_2,$
the norm equivalence in (3) implies
$\Phi(u)\in\Hfl(\R^n)$.
\end{proof}

We refine the rearrangement argument
in~\cite[proof of Theorem~1.1, Step~1]{CCHua}
by retaining the fractional energy loss. This term
will enter the right-hand side of \eqref{eq:functional}.

\begin{lemma}
\label[lemma]{lem:rearr}
There exists $L_*=L_*(n,s)$ such that, for every
$L\ge L_*$ and every nonnegative
$f\in\Hfl(\R^n)$ satisfying
$|\{f>0\}|\le\omega_n$, one has
$f^*\in\Hflzero(B)$ and
\[
\QL(f,f)-\QL(f^*,f^*)
\ge
(L-L_*)\bigl[\Es(f,f)-\Es(f^*,f^*)\bigr].
\]
\end{lemma}

\begin{proof}[\textnormal{\textbf{Proof}}]
Set $L_*:=2\log2-b_{n,s},\,
R:=e^{-L_*/2}.$
For $f\not\equiv0$, define $g_R(x):=R^{-n/2}f(x/R).$
Since
$|\{g_R>0\}| =R^n|\{f>0\}| \le\omega_nR^n$,
the rearrangement estimate
in~\cite[proof of Theorem~1.1, Step~1]{CCHua}
gives
\[
\Efl(g_R,g_R)
\ge\Efl(g_R^*,g_R^*),
\qquad
g_R^*\in\Hfl(\R^n).
\]
Moreover, $g_R^*$ vanishes almost everywhere
outside $B_R$. By
Lemma~\ref{lem:ball-support} and dilation,
we obtain $f^*\in\Hflzero(B)$. Since $g_R^*(x)=R^{-n/2}f^*(x/R)$,
the scaling identity gives
\[
\Efl(g_R,g_R)-\Efl(g_R^*,g_R^*)=R^{-2s}
\bigl[
\mathcal Q_{L_*}(f,f)
-\mathcal Q_{L_*}(f^*,f^*)
\bigr].
\]
For $L\ge L_*$, using
$\QL=\mathcal Q_{L_*}+(L-L_*)\Es$,
we obtain
\[
\QL(f,f)-\QL(f^*,f^*)\ge
(L-L_*)
\bigl[\Es(f,f)-\Es(f^*,f^*)\bigr].
\]
The case $f\equiv0$ is immediate.
\end{proof}

\subsection{Spectral gap and energy-distance estimates}
\label{sec:ball-gap}

We next establish a spectral estimate for $\QL$
on the unit ball that controls the fractional
energy distance to its first eigenfunction.
Combined with Lemma~\ref{lem:rearr}, this gives
a lower bound for the Rayleigh deficit in terms
of the fractional rearrangement deficit and
the energy distance of the rearranged function
to the first eigenfunction.

Let $\nu_{k,s}:=\lambda_{k}^{s}(B)$, $k=1,2$,
denote the first two Dirichlet eigenvalues
associated with $\Es$ on $\mathcal H_0^s(B)$,
with $\nu_{1,s}<\nu_{2,s}$, and let
$\lambda_{k,L}$, $k=1,2$, denote the first two
Dirichlet eigenvalues associated with $\QL$
on $\Hflzero(B)$. Recall that
$\lambda_L=\lambda_{1,L}=F_L(B)$.

\begin{lemma}
\label[lemma]{lem:gap}
For all sufficiently large $L$, the first
eigenvalue $\lambda_L$ is simple, and its
normalized nonnegative eigenfunction $\pl$
is radially nonincreasing. Moreover,
\[
\lim_{L\to\infty}\frac{\lambda_L}{L}=\nu_{1,s}.
\]
There exist constants $c,C>0$, independent
of $L$, such that $\Es(\pl,\pl)\le C,$
and, for every nonnegative
$g\in\Hflzero(B)$ with $\|g\|_2=1$,
\[\QL(g,g)-\lambda_L
\ge cL\Es(g-\pl,g-\pl).\]
\end{lemma}

\begin{proof}[\textnormal{\textbf{Proof}}]
\textbf{Step 1: Eigenvalue comparison.}
The continuous embedding
$\Hflzero(B)\hookrightarrow\mathcal H_0^s(B)$
and the compact embedding
$\mathcal H_0^s(B)\hookrightarrow L^2(B)$
(see~\cite[Theorem~7.1]{DNPV})
give discrete spectra.

Since $\Efl(u,u)\ge-(es)^{-1}\|u\|_2^2$,
the min--max principle yields
$\lambda_{k,L}\ge L\nu_{k,s}-\frac1{es}$ for $k=1,2$.
On the other hand, for every normalized
$\varphi\in C_c^\infty(B)$,
\[
\frac{\lambda_L}{L}
\le\Es(\varphi,\varphi)
+\frac1L\Efl(\varphi,\varphi).
\]
Using the density of $C_c^\infty(B)$
in $\mathcal H_0^s(B)$, we obtain $\lim_{L\to\infty}\frac{\lambda_L}{L}
=\nu_{1,s}.$
Since $\nu_{2,s}>\nu_{1,s}$, it follows that,
for all sufficiently large $L$,
\[
\lambda_{2,L}-\lambda_L
\ge\frac{\nu_{2,s}-\nu_{1,s}}{2}L.
\]
In particular, $\lambda_L$ is simple.
For sufficiently large $L$, we have
$K_{s,L}(r)>0$ for $0<r<2$.
By Lemma~\ref{lem:kernel-properties}, taking
absolute values does not increase $\QL$
for functions in $\Hflzero(B)$.
Let $u$ be a real-valued normalized first
eigenfunction. By Lemma~\ref{lem:rearr},
\[
\lambda_L
\le\QL((|u|)^*,(|u|)^*)
\le\QL(|u|,|u|)
\le\QL(u,u)=\lambda_L.
\]
Thus both $|u|$ and $(|u|)^*$ are normalized
first eigenfunctions. By simplicity, they
coincide almost everywhere. Hence the
normalized nonnegative first eigenfunction
$\pl$ is radially nonincreasing.

Furthermore,
$L\Es(\pl,\pl) \le\QL(\pl,\pl)+\frac1{es} =\lambda_L+\frac1{es}$.
Hence
\[
\Es(\pl,\pl)
\le\frac{\lambda_L+(es)^{-1}}L
\le C.
\]

\smallskip
\noindent
\textbf{Step 2: Control of the fractional energy distance.}
Let $g\in\Hflzero(B)$ satisfy
$g\ge0$ and $\|g\|_2=1$. Set
$t:=\langle g,\pl\rangle\in[0,1]$ and $h:=g-t\pl$.
Then $\langle h,\pl\rangle=0$ and $\|h\|_2^2=1-t^2.$
Since $\pl$ is an eigenfunction,
$\QL(g,g)-\lambda_L =\QL(h,h)-\lambda_L\|h\|_2^2 =:D_L(h)$.
By the spectral-gap estimate,
$D_L(h) \ge(\lambda_{2,L}-\lambda_L)\|h\|_2^2 \ge cL\|h\|_2^2$.
Moreover,
\[
D_L(h)\ge L\Es(h,h)
-\left(\lambda_L+\frac1{es}\right)\|h\|_2^2\ge L\Es(h,h)-CL\|h\|_2^2.
\]
Combining these two inequalities gives $L\Es(h,h)\le CD_L(h).$
Since $0\le t\le1$, $(1-t)^2\le\|h\|_2^2.$
Consequently,
\[
\begin{aligned}
L\Es(g-\pl,g-\pl)
&\le2L\Es(h,h)
+2L(1-t)^2\Es(\pl,\pl)\\&\le CD_L(h)
=C\bigl[\QL(g,g)-\lambda_L\bigr].
\end{aligned}
\]
This completes the proof.
\end{proof}

Combining Lemmas~\ref{lem:rearr}
and~\ref{lem:gap}, we obtain the following
estimate. For all sufficiently large $L$,
every nonnegative $f\in\Hfl(\R^n)$ satisfying
$\|f\|_2=1$ and $|\{f>0\}|\le\omega_n$
satisfies
\begin{equation}\label{eq:transfer}
\QL(f,f)-\lambda_L
\ge cL\bigl[\Es(f,f)-\Es(f^*,f^*)+\Es(f^*-\pl,f^*-\pl)
\bigr],
\end{equation}
where $c>0$ is independent of $L$.

\subsection{Uniform boundary bounds on the ball}
\label{sec:ball}

Recall from Lemma~\ref{lem:gap} that, for
sufficiently large $L$, $\pl$ denotes the
unique nonnegative $L^2$-normalized first
eigenfunction of $\QL$ on $B$, corresponding
to $\lambda_L=F_L(B)$.
We establish bounds for $\pl$ that are
independent of $L$. We first prove an $L^\infty$
bound and positivity on each smaller ball. These
estimates allow us to compare $\pl$ with power
barriers away from the boundary. We then use Dyda's
formula~\cite{Dyda} and its derivative with respect
to $s$ to prove the boundary estimates.

\begin{lemma}
\label[lemma]{lem:interior}
There exist constants $C=C(n,s)>0$ and
$L_0=L_0(n,s)>0$ such that
$\|\pl\|_\infty\le C$ for $L\ge L_0$.
Moreover, for every $r\in(0,1)$, there exist
$m_r>0$ and $L_{\mathrm{int}}(r)>0$, depending only on $n,s,r$,
such that
$\pl\ge m_r$ a.e. in $B_r$ for $L\ge L_{\mathrm{int}}(r)$.
\end{lemma}

\begin{proof}[\textnormal{\textbf{Proof}}]
\textbf{Step 1: Uniform boundedness.}
For sufficiently large $L$, we have
$r_L:=e^{(L+b_{n,s})/2}>2$.
Direct radial integration gives
\[
\kappa_L:=\|K_{s,L}^-\|_1
=\frac{c_{n,s}n\omega_n}{2s^2}
e^{-s(L+b_{n,s})}.
\]
Since $K_{s,L}^-(r)=0$ for $0<r\le2$,
for $u,v\in\Hflzero(B)$,
\[
I_L^-(u,v)=\kappa_L\langle u,v\rangle,
\qquad
\QL(u,v)
=I_L^+(u,v)-\kappa_L\langle u,v\rangle.
\]
Moreover, for all sufficiently large $L$,
\[
K_{s,L}^+(r)\ge\frac L2c_{n,s}r^{-n-2s},
\qquad 0<r<2.
\]
Splitting the fractional energy into
$|x-y|<2$ and $|x-y|\ge2$, we obtain
\begin{equation}\label{eq:frac-positive-comparison}
\Es(v,v)
\le\frac2L I_L^+(v)+C\|v\|_2^2,
\qquad v\in\Hfl(\R^n),
\end{equation}
where $C=C(n,s)$ is independent of $L$. For $p\ge2$ and $N>0$, define
\[
F_N(t):=t\min\{t,N\}^{p-2},
\qquad
H_N(t):=\int_0^t\sqrt{F_N'(b)}\dd b,
\qquad t\ge0.
\]
Both functions are Lipschitz and vanish
at zero. By Cauchy--Schwarz, for all $a,b,t\ge0$,
\[(a-b)\bigl(F_N(a)-F_N(b)\bigr)\ge\bigl(H_N(a)-H_N(b)\bigr)^2,\quad
H_N(t)^2\le  tF_N(t)\le t^p.\]
By Lemmas~\ref{lem:ball-support}
and~\ref{lem:kernel-properties},
$F_N(\pl)$ and $H_N(\pl)$ belong to
$\Hflzero(B)$. Testing the eigenvalue
equation with $F_N(\pl)$ yields
\[
I_L^+(H_N(\pl))\le I_L^+(\pl,F_N(\pl))=(\lambda_L+\kappa_L)
\int_B\pl F_N(\pl)\dd x\le CL\|\pl\|_p^p,
\]
where we used $\lambda_L/L\to\nu_{1,s}$
and the boundedness of $\kappa_L$.

Combining this estimate with
\eqref{eq:frac-positive-comparison}
and $H_N(t)^2\le t^p$, we obtain
\[
\Es(H_N(\pl),H_N(\pl))\le\frac2L I_L^+(H_N(\pl))
+C\|H_N(\pl)\|_2^2\le C\|\pl\|_p^p.
\]
Since $n\ge2$ and $0<s<1$, we have $\chi:=\frac{n}{n-2s}>1.$
The fractional Sobolev inequality
\cite[Theorem~6.5]{DNPV} gives
$\|H_N(\pl)\|_{2\chi}^2 \le C\Es(H_N(\pl),H_N(\pl)) \le C\|\pl\|_p^p$.
For every $t\ge0$,
\[
\lim_{N\to\infty}H_N(t)
=\frac{2\sqrt{p-1}}p\,t^{p/2}.
\]
Hence Fatou's lemma yields
\[
\frac{4(p-1)}{p^2}\|\pl\|_{p\chi}^p
\le C\|\pl\|_p^p,
\]
and therefore $\|\pl\|_{p\chi}
\le(Cp)^{1/p}\|\pl\|_p.$
Iterating with $p_k=2\chi^k$ and using
\[
\|\pl\|_2=1,\qquad
\sum_{k=0}^\infty
\frac{\log(Cp_k)}{p_k}<\infty,
\]
we conclude that $\|\pl\|_\infty\le C(n,s),$
uniformly for sufficiently large $L$.

\smallskip
\noindent
\textbf{Step 2: Interior positivity.}
Let $\varphi_s$ be the normalized positive
first eigenfunction of $\Es$ on $B$.
By Lemma~\ref{lem:gap},
\[
\nu_{1,s}\le\Es(\pl,\pl)
\le\frac{\lambda_L+(es)^{-1}}L
\longrightarrow\nu_{1,s}.
\]
The sequence $\{\pl\}$ is bounded in
$\mathcal H_0^s(B)$. By the compact embedding
$\mathcal H_0^s(B)\hookrightarrow L^2(B)$,
every sequence $L_j\to\infty$ has a subsequence
such that
\[
\phi_{L_j}\rightharpoonup\varphi
\quad\text{in }\mathcal H_0^s(B),
\qquad
\phi_{L_j}\to\varphi
\quad\text{in }L^2(B).
\]
Weak lower semicontinuity gives
\[
\Es(\varphi,\varphi)
\le\liminf_{j\to\infty}\Es(\phi_{L_j},\phi_{L_j})
=\nu_{1,s}.
\]
Since $\|\varphi\|_2=1$ and $\varphi\ge0$,
the simplicity of $\nu_{1,s}$ implies
$\varphi=\varphi_s$.
Consequently,
$\pl\longrightarrow\varphi_s$ strongly in $L^2(B)$ as $L\to\infty$.

Fix $0<r<r'<1$ and set
$A:=B_{r'}\setminus B_r$.
Since $\pl$ is radially nonincreasing,
for almost every $x\in B_r$,
\[
\pl(x)^2
\ge\frac1{|A|}\int_A\pl(y)^2\dd y.
\]
Moreover,
\[
\frac1{|A|}\int_A\pl(y)^2\dd y
\longrightarrow
\frac1{|A|}\int_A\varphi_s(y)^2\dd y>0.
\]
Thus, choosing
\[
m_r^2:=
\frac1{2|A|}\int_A\varphi_s(y)^2\dd y,
\]
we have $\pl\ge m_r$ almost everywhere
in $B_r$ for all sufficiently large $L$.
\end{proof}

To compare the power barriers with $\pl$ near
$\partial B$, we need a comparison principle on a thin
boundary annulus. The next lemma gives it on every
subset of $B$ with sufficiently small measure, with
constants independent of large $L$.

\begin{lemma}
\label[lemma]{lem:small-comparison}
There exist $\varepsilon_0=\varepsilon_0(n,s)>0$
and $L_0=L_0(n,s)>0$ such that, for every
$L\ge L_0$ and every measurable set
$A\subset B$ with $|A|\le\varepsilon_0$,
the following holds: if $w\in\Hflzero(B)$
satisfies $w\ge0$ a.e. in $B\setminus A$ and
$\QL(w,v)-\lambda_L\langle w,v\rangle\ge0$
for every nonnegative $v\in\Hflzero(B)$
vanishing a.e. in $B\setminus A$, then
$w\ge0$ a.e. in $B$.
\end{lemma}

\begin{proof}[\textnormal{\textbf{Proof}}]
Let $\chi=n/(n-2s)>1$. For every
$v\in\Hflzero(B)$ vanishing almost
everywhere in $B\setminus A$, H\"older's
inequality and the fractional Sobolev
inequality~\cite[Theorem~6.5]{DNPV} give
\[
\begin{aligned}
\|v\|_2^2
&\le |A|^{2s/n}\|v\|_{2\chi}^2\le C|A|^{2s/n}\Es(v,v).
\end{aligned}
\]
By Lemma \ref{lem:gap}, we have 
$\lambda_L+(es)^{-1}\le CL$ for all
sufficiently large $L$. Consequently,
\[
\begin{aligned}
&\QL(v,v)-\lambda_L\|v\|_2^2\ge
L\left(1-C|A|^{2s/n}\right)\Es(v,v).
\end{aligned}
\]
Choosing $\varepsilon_0>0$ sufficiently
small, we obtain
\[\QL(v,v)-\lambda_L\|v\|_2^2
\ge\frac L2\Es(v,v)\]
whenever $|A|\le\varepsilon_0$ and
$L\ge L_0$.

Now let $w$ satisfy the assumptions.
By Lemmas~\ref{lem:ball-support}
and~\ref{lem:kernel-properties},
$w_-\in\Hflzero(B)$, and $w_-=0$
almost everywhere in $B\setminus A$.
Moreover, for $L\ge L_0$ sufficiently
large, $K_{s,L}(r)>0$ for $0<r<2$.
Hence
\[
\QL(w_+,w_-)
=-\iint_{B\times B}
w_+(x)w_-(y)K_{s,L}(|x-y|)
\dd x\dd y\le0.
\]
Testing the weak inequality with $w_-$,
we obtain
\[
0\le\QL(w,w_-)-\lambda_L\langle w,w_-\rangle\le-\frac L2\Es(w_-,w_-).
\]
Thus $\Es(w_-,w_-)=0$,
and hence $w\ge0$ almost everywhere in $B$.
\end{proof}

Now, we establish boundary bounds for $\pl$,
the normalized first eigenfunction of $\QL$
on the unit ball, with constants independent
of $L$. Together with Lemma~\ref{lem:interior},
these bounds verify the assumptions of
\cref{thm:functional}.
We use Dyda's power-function formula~\cite{Dyda}
and differentiate it with respect to the
fractional order, keeping the exponent
of the power function fixed.

\begin{proposition}
\label[proposition]{prop:barriers}
Let $0<\eta<\min\{s,1-s\}$. There exist
constants $c,C,L_0>0$, depending only on
$n,s,\eta$, such that $\pl$ satisfies
\eqref{eq:powers} with $c_0=c$ and $C_0=C$
for every $L\ge L_0$.
\end{proposition}

\begin{proof}[\textnormal{\textbf{Proof}}]
\textbf{Step 1: Admissibility of the power barriers.}
For $\theta\in\{s-\eta,s+\eta\}$, set
$g_\theta(x):=(1-|x|^2)_+^\theta$.
For $x\in B$, let $d(x)=1-|x|$. We have
$g_\theta(x)\le Cd(x)^\theta$ and $|\nabla g_\theta(x)| \le Cd(x)^{\theta-1}$.
For $h\in\R^n$ with $\ell:=|h|<1/8$,
we split the integral into a boundary layer
of thickness $2\ell$ and its complement.
The preceding estimates give
\[
\|g_\theta(\cdot+h)-g_\theta\|_2^2
\le C\left(
\ell^{2\theta+1}
+\ell^2\int_{2\ell}^1t^{2\theta-2}\dd t
\right).
\]
Since, for $0<\rho<1$,
\[
\mathcal E_\rho(g_\theta,g_\theta)
\asymp
\int_{\R^n}
\frac{\|g_\theta(\cdot+h)-g_\theta\|_2^2}
{|h|^{n+2\rho}}\dd h,
\]
the preceding estimate implies
$g_\theta\in\mathcal H^\rho(\R^n)$ for $0<\rho<\min\{1,\theta+1/2\}$.
Since $\eta<1/2$, we may choose $s<\rho<\min\{1,\theta+1/2\}.$
The continuous embedding
$\mathcal H^\rho(\R^n)\hookrightarrow\Hfl(\R^n)$
then gives $g_\theta\in\Hfl(\R^n)$.
As $g_\theta=0$ on $B^c$, Lemma~\ref{lem:ball-support}
implies $g_\theta\in\Hflzero(B).$

\smallskip
\noindent
\textbf{Step 2: Boundary expansions.}
Set
$t:=1-|x|^2$ and $A_L:=(-\Delta)^{s+\ln}+L(-\Delta)^s$.
For $0<\sigma<1$, Dyda's formula
\cite[Theorem~1, (1.4)--(1.5)]{Dyda}
gives, for $x\in B$,
\[
\begin{aligned}
(-\Delta)^\sigma g_\theta(x)
&=\frac{4^\sigma\Gamma(1+\theta)
\Gamma(n/2+\sigma)}
{\Gamma(n/2)\Gamma(1+\theta-\sigma)}\times
{}_2F_1\left(
\frac n2+\sigma,\,
\sigma-\theta;\,
\frac n2;\,
1-t
\right).
\end{aligned}
\]
Here ${}_2F_1$ denotes the Gauss
hypergeometric function.

Fix a compact interval $I\Subset(0,1)$
containing $s$ such that
$-1<\theta-2\sigma<0$ and $\sigma-\theta\ne0$ for every $\sigma\in I$.
By the Gauss connection formula
\cite[Eq.~(15.8.4), p.~390]{NISTHandbook},
we obtain
\[
(-\Delta)^\sigma g_\theta
=a_{\theta,\sigma}t^{\theta-2\sigma}
+R_{\theta,\sigma}(t),
\]
where
\[
a_{\theta,\sigma}
=\frac{4^\sigma\Gamma(1+\theta)
\Gamma(2\sigma-\theta)}
{\Gamma(1+\theta-\sigma)
\Gamma(\sigma-\theta)}.
\]
More precisely, the connection formula gives
\[
\begin{aligned}
(-\Delta)^\sigma g_\theta
={}&a_{\theta,\sigma}t^{\theta-2\sigma}
G_{\theta,\sigma}(t)
+q_{\theta,\sigma}H_{\theta,\sigma}(t),
\end{aligned}
\]
where
\[
\begin{aligned}
G_{\theta,\sigma}(t)
&:={}_2F_1\left(
-\sigma,\frac n2+\theta-\sigma;
1+\theta-2\sigma;t
\right),\\
H_{\theta,\sigma}(t)
&:={}_2F_1\left(
\frac n2+\sigma,\sigma-\theta;
1+2\sigma-\theta;t
\right),
\end{aligned}
\]
and
\[
q_{\theta,\sigma}
=\frac{4^\sigma\Gamma(1+\theta)
\Gamma(n/2+\sigma)\Gamma(\theta-2\sigma)}
{\Gamma(1+\theta-\sigma)
\Gamma(-\sigma)\Gamma(n/2+\theta-\sigma)}.
\]
Thus,
\[
\begin{aligned}
R_{\theta,\sigma}(t)
={}&a_{\theta,\sigma}t^{\theta-2\sigma}
\bigl(G_{\theta,\sigma}(t)-1\bigr)+q_{\theta,\sigma}H_{\theta,\sigma}(t).
\end{aligned}
\]

Since $I\Subset(0,1)$ and
$-1<\theta-2\sigma<0$ for $\sigma\in I$,
the hypergeometric series and their
parameter derivatives satisfy
\[
|G_{\theta,\sigma}(t)-1|
+|\partial_\sigma G_{\theta,\sigma}(t)|\le Ct,\quad 
|H_{\theta,\sigma}(t)|
+|\partial_\sigma H_{\theta,\sigma}(t)|\le C
\]
uniformly for $\sigma\in I$ and
$0<t\le1/2$.
The coefficients $a_{\theta,\sigma}$,
$q_{\theta,\sigma}$ and their
$\sigma$-derivatives are also bounded on $I$. Moreover, there exists $\delta>0$ such that $1+\theta-2\sigma\ge\delta,\, \sigma\in I.$
Hence
\[
\sup_{\substack{\sigma\in I,\,0<t\le1/2}}
\left(
|R_{\theta,\sigma}(t)|
+|\partial_\sigma R_{\theta,\sigma}(t)|
\right)<\infty.
\]

For each fixed $x\in B$, differentiation
with respect to $\sigma$ is justified
by the symmetric second-difference
representation and dominated convergence.
Differentiating at $\sigma=s$, yields
\[
\begin{aligned}
A_Lg_\theta
=t^{\theta-2s}\bigg[
&a_{\theta,s}
\left(L+2\log\frac1t\right)+\left.\partial_\sigma
a_{\theta,\sigma}\right|_{\sigma=s}
\bigg]+O(L+1),
\end{aligned}
\]
where the remainder is uniform for
$0<t\le1/2$ and $L\ge1$.

The coefficients satisfy $a_{s-\eta,s}>0,\,
a_{s+\eta,s}<0,$
since $\Gamma(\eta)>0$ and $\Gamma(-\eta)<0$.
Moreover,
$\theta-2s=-s\pm\eta<0$ and $\lambda_L\le CL$
for all sufficiently large $L$.
By the preceding expansion, there exist
$c,C,L_0>0$, depending only on $n,s,\eta$,
such that, for $L\ge L_0$ and $0<t<1/2$,
\[
(A_L-\lambda_L)g_{s-\eta}\ge cLt^{-s-\eta}-CL,\quad
(A_L-\lambda_L)g_{s+\eta}\le-cLt^{-s+\eta}+CL.
\]
Since $s+\eta>0$ and $s-\eta>0$,
we may choose $t_0\in(0,1/2)$, such that for every $L\ge L_0$,
\begin{equation}\label{eq:barriersigns}
(A_L-\lambda_L)g_{s-\eta}\ge0,\quad
(A_L-\lambda_L)g_{s+\eta}\le0
\qquad\text{in }
A:=\{x\in B:0<t<t_0\}.
\end{equation}

\smallskip
\noindent
\textbf{Step 3: Weak comparison on the annulus.}
We first extend the pointwise identities
in Step 2 to weak tests.
The fractional Hardy inequality on $B$
(see~\cite[Lemma~A.2]{GNR}) gives
\begin{equation}\label{eq:hardy}
\int_Bd(x)^{-2s}|v(x)|^2\dd x
\le C\Es(v,v),
\qquad v\in\mathcal H_0^s(B).
\end{equation}
Near $\partial B$, the boundary expansion
in Step 2 gives
\[
|d^s A_Lg_\theta|
\le C_L\left[
d^{\theta-s}(1+|\log d|)+1
\right].
\]
Since $\theta-s\ge-\eta>-1/2$, $d^sA_Lg_\theta\in L^2(B).$
Consequently, for $v\in\Hflzero(B)$,
\[
\left|\int_B(A_Lg_\theta)v\dd x\right|\le\|d^sA_Lg_\theta\|_2
\|d^{-s}v\|_2\le C_L\Es(v,v)^{1/2}.
\]
The identity
$\QL(g_\theta,v) =\int_B(A_Lg_\theta)v\dd x$
holds first for $v\in C_c^\infty(B)$
and extends to $\Hflzero(B)$ by density.
Thus \eqref{eq:barriersigns} also holds
in the weak sense for nonnegative tests
supported in $A$.

Finally, decrease $t_0$ if necessary so that $|A|\le\eps_0$,
where $\eps_0$ is as in \cref{lem:small-comparison}.
Let $r_0:=\sqrt{1-t_0}$, so that $B\setminus A$ agrees with $B_{r_0}$
up to a null set.
By Lemma~\ref{lem:interior}, there exist
constants $c,C>0$, independent of $L$,
such that
$cg_{s+\eta}\le\pl\le Cg_{s-\eta}$ on $B_{r_0}$.

Set
$w_1:=\pl-cg_{s+\eta}$ and $w_2:=Cg_{s-\eta}-\pl$.
For every nonnegative $v\in\Hflzero(B)$
vanishing a.e. in $B\setminus A$,
\eqref{eq:barriersigns} gives
$\QL(w_k,v)-\lambda_L\langle w_k,v\rangle\ge0$ for $k=1,2$.
Lemma~\ref{lem:small-comparison} then applies
to both $w_1$ and $w_2$, yielding
$cg_{s+\eta}\le\pl\le Cg_{s-\eta}$ a.e. in $B$.
Since
$d(x)\le1-|x|^2\le2d(x)$ for $x\in B$,
this proves \eqref{eq:powers}.
\end{proof}

\section{Level-set estimates and radial derivative bounds}
\label{sec:levels}

We first recall the extension identities
\cite{BCV,CS} and express the energy difference
between $U$ and its slicewise rearrangement $V$
in terms of level-set deficits.
We then control $q/\rho$ and $(q_\rho)_+$
using a bounded radial flow in place of the
homothetic deformation in \cite[Lemma~3.2]{GMR}.
The resulting estimate holds without the
confinement assumption in
\cite[Proposition~3.4]{GNR}.
Adapting the fixed-volume differentiation
in \cite[Lemma~3.5 and Proposition~3.6]{GNR},
we establish a weak vertical flux identity
for general nonnegative $f$.
Finally, we use the radial monotonicity
and boundary bounds of $\phi$ to obtain
pointwise and averaged estimates for $p_0$.
These results are used in \cref{sec:corner}
to prove \cref{thm:functional}.

\smallskip

Fix $D,f,\phi$ as in \cref{thm:functional} and
assume for now that $D$ is bounded. The passage
to arbitrary finite-measure open sets is given
at the end of the proof of \cref{thm:functional}. Set
$\mathfrak d = \Es(f,f)-\Es(f^*,f^*) +\Es(f^*-\phi,f^*-\phi)$.

We first recall the Caffarelli--Silvestre extension
for the fractional Laplacian; see \cite{CS}.
For each integer $m\ge1$ and $z>0$, define the
Poisson kernel on $\R^m$ by
\[
P_z^{(m,s)}(x)
:=
a_{m,s}
\frac{z^{2s}}{(|x|^2+z^2)^{(m+2s)/2}},
\qquad
a_{m,s}
:=
\frac{\Gamma(m/2+s)}
{\pi^{m/2}\Gamma(s)}.
\]
The normalization constant $a_{m,s}$ is chosen so that for every $z>0$, we have
\[
P_z^{(m,s)}\ge0,
\qquad
\int_{\R^m}P_z^{(m,s)}(x)\,\dd x=1.
\]
For $g\in\mathcal H^s(\R^n)$, its extension to
the upper half-space $\R^{n+1}_+:=\R^n\times(0,\infty)$ is defined by
\[
\Ext g(x,z)
:=
(P_z^{(n,s)}*g)(x)
=
\int_{\R^n}P_z^{(n,s)}(x-y)g(y)\,\dd y.
\]
The convolution is taken in the horizontal
variable $x$. The function $\Ext g$ satisfies
\[
\begin{cases}
\operatorname{div}
\bigl(z^{1-2s}\nabla\Ext g\bigr)=0
&\text{in }\R^{n+1}_+,\\
\operatorname{Tr}(\Ext g)=g
&\text{on }\R^n.
\end{cases}
\]
Here $\operatorname{Tr}$ denotes the trace on $z=0$,
and $\nabla=(\nabla_x,\partial_z)$, where
$\nabla_x$ denotes the horizontal gradient.

We next introduce the normalization constant
\[
d_s
:=
2^{2s-1}\frac{\Gamma(s)}{\Gamma(1-s)}
\]
and define the weighted Dirichlet energy of a function
$Y$ on $\R^{n+1}_+$ by
\[
\|Y\|_{\cD}^2
:=
d_s\int_{\R^{n+1}_+}
z^{1-2s}|\nabla Y|^2\,\dd x\,\dd z.
\]
By the Caffarelli--Silvestre extension identity
\cite[Section~3.2]{CS}
and \cite[Proposition~2.6]{BCV},
we have
$\|\Ext g\|_{\cD}^2=\Es(g,g)$ for $g\in\mathcal H^s(\R^n)$,
and
\begin{equation}\label{eq:compar trace}
    \|\Ext g\|_{\cD}^2
=
\min_{\operatorname{Tr}Y=g}\|Y\|_{\cD}^2,
\qquad g\in\mathcal H^s(\R^n),
\end{equation}
where the minimum is taken over all finite-energy
extensions with trace $g$.

For $f$ and $\phi$ as above, set
$U=\Ext f$, $V(\cdot,z)=U(\cdot,z)^*$, and $W=\Ext\phi$.
Here $*$ denotes the symmetric decreasing
rearrangement in the horizontal variable $x$
at each fixed height $z>0$.
In general, $V$ does not coincide with $\Ext(f^*)$.

\smallskip

We now verify that \(V\) has finite extension energy and trace \(f^*\). Since $f\ge0$ and
the Poisson kernel is nonnegative, $U\ge0$.
By the horizontal P\'olya--Szeg\H{o}
inequality \cite[Lemma~7.17]{LL}, for almost every $z>0$,
$\|\nabla_xV(\cdot,z)\|_2^2 \le \|\nabla_xU(\cdot,z)\|_2^2$.
Moreover, the $L^2$ contraction of symmetric
decreasing rearrangement \cite[Theorem~3.5]{LL} gives
$\|V(\cdot,z+h)-V(\cdot,z)\|_2 \le \|U(\cdot,z+h)-U(\cdot,z)\|_2$
whenever $z,z+h>0$.
Since $U\in W^{1,2}_{\mathrm{loc}}
((0,\infty);L^2(\R^n))$, taking difference
quotients yields
\[
V\in W^{1,2}_{\mathrm{loc}}
((0,\infty);L^2(\R^n)),
\qquad
\|V_z(\cdot,z)\|_2
\le
\|U_z(\cdot,z)\|_2
\]
for almost every $z>0$.
Integrating the horizontal and vertical
estimates against $z^{1-2s}$, we obtain
$\|V\|_{\cD}^2 \le \|U\|_{\cD}^2 = \Es(f,f)<\infty$.
Finally, since the Poisson kernel is an
approximate identity, the $L^2$ contraction of rearrangement
gives
\[
\|V(\cdot,z)-f^*\|_2
\le
\|U(\cdot,z)-f\|_2
\longrightarrow0
\qquad\text{as }z\downarrow0.
\]
Hence $\operatorname{Tr}V=f^*$; see also
\cite[Lemma~2.1]{GNR}.

\smallskip

Set $H=\Ext(f^*)$ and $A=V-H$.
Since $\operatorname{Tr}A=0$, the Dirichlet principle
\eqref{eq:compar trace} gives
$\langle A,\Ext g\rangle_{\cD}=0$ for every
$g\in\mathcal H^s(\R^n)$; this is the orthogonality
used in \cite[Lemma~2.2]{GNR}.
Applying it to $g=f^*$ and $g=f^*-\phi$ yields
\[
\|V\|_{\cD}^2=\|H\|_{\cD}^2+\|A\|_{\cD}^2,
\qquad
\|V-W\|_{\cD}^2=\|H-W\|_{\cD}^2+\|A\|_{\cD}^2.
\]

Consequently, the extension identity gives
\begin{equation}\label{eq:extsplit}
\mathfrak d=
\|U\|_{\cD}^2-\|H\|_{\cD}^2
+\|H-W\|_{\cD}^2=
\bigl(\|U\|_{\cD}^2-\|V\|_{\cD}^2\bigr)
+\|V-W\|_{\cD}^2.
\end{equation}
Both terms on the right-hand side are
nonnegative. Hence
\[
0\le
\|U\|_{\cD}^2-\|V\|_{\cD}^2
\le\mathfrak d,
\qquad
\|V-W\|_{\cD}^2\le\mathfrak d.
\]
This is the orthogonal splitting of
\cite[Lemma~2.2]{GNR}, here applied to
general $f$ and $\phi$.

\subsection{Regular levels and horizontal motion}

Since $f\ge0$ is nonzero, integrable, and
compactly supported, the Poisson representation
implies that, for every $z>0$, $U(\cdot,z)$
is strictly positive, real analytic, and tends
to zero at infinity; see also
\cite[Lemma~2.1]{GNR}.
In particular, $U(\cdot,z)$ is nonconstant
and attains a positive maximum.

For each $z>0$, define
\[
M_U(z):=\max_{x\in\R^n}U(x,z),
\qquad
E(t,z):=\{x\in\R^n:U(x,z)>t\},
\]
and let
$m(t,z):=|E(t,z)|$ denote the volume of the superlevel set for $0<t<M_U(z)$.
Since $U(\cdot,z)$ is nonconstant and real
analytic, both the level set $\{x\in\R^n:U(x,z)=t\}$
and the horizontal critical set
$\{x\in\R^n:\nabla_xU(x,z)=0\}$
have zero $n$-dimensional Lebesgue measure
for every $z>0$ and $t>0$.
Moreover, for every compact interval
$J\Subset(0,\infty)$ and $\delta>0$,
the sets
$\{x\in\R^n:U(x,z)\ge\delta\}$ for $z\in J$
are contained in a common compact subset
of $\R^n$.

By the coarea formula \cite[Theorem~3.11]{EG}
and the nullity of the horizontal critical set,
for $0<t_1<t_2<M_U(z)$,
\[
\begin{aligned}
m(t_1,z)-m(t_2,z)
&=|\{x:t_1<U(x,z)<t_2\}|=\int_{t_1}^{t_2}
\int_{\{U=t\}}
\frac1{|\nabla_xU|}
\,\dd\mathscr H^{n-1}\,\dd t.
\end{aligned}
\]
Hence $m(\cdot,z)$ is locally absolutely
continuous. Since $U(\cdot,z)$ is continuous
and $U(\R^n,z)=(0,M_U(z)]$, the set
$\{t_1<U(\cdot,z)<t_2\}$ is nonempty
and open. Thus $m(\cdot,z)$ is strictly
decreasing. Positivity of $U$ and the
nullity of its maximum level set give
\[
\lim_{t\downarrow0}m(t,z)=+\infty,
\qquad
\lim_{t\uparrow M_U(z)}m(t,z)=0.
\]

Define the volume radius
\[
\rho(t,z)
:=
\left(\frac{m(t,z)}{\omega_n}\right)^{1/n}.
\]
Since $m(\cdot,z)$ is a strictly decreasing
continuous bijection from $(0,M_U(z))$
onto $(0,\infty)$, so is $\rho(\cdot,z)$.
We denote its inverse by $t=t(\rho,z)$.
By equimeasurability and radial monotonicity,
we may choose the continuous radial
representative of $V(\cdot,z)$ such that
$V(x,z)=t(|x|,z)$ for $x\in\R^n\setminus\{0\}$.
For $\rho>0$, define
\[
E_{\rho,z}:=E(t(\rho,z),z),
\qquad
P_\rho:=n\omega_n\rho^{n-1}
=\mathscr H^{n-1}(\partial B_\rho).
\]
Then
$|E_{\rho,z}|=|B_\rho|=\omega_n\rho^n$.

Fix $(\rho,z)$ such that $t(\rho,z)$
is a regular value of $U(\cdot,z)$.
Then
$\Sigma:=\partial E_{\rho,z} =\{x\in\R^n:U(x,z)=t(\rho,z)\}$
is a compact smooth hypersurface.
On $\Sigma$, set
$g:=|\nabla_xU|>0$ and $k:=U_z$,
and denote the outward unit normal
to $E_{\rho,z}$ by
\[
\nu=-\frac{\nabla_xU}{g}.
\]
We also define
\[
P:=\mathscr H^{n-1}(\Sigma),
\quad
a:=\int_\Sigma\frac1g,
\quad
b:=\int_\Sigma g,
\quad
\gamma:=\int_\Sigma\frac{k}{g},
\]
where all surface integrals are taken
with respect to $\mathscr H^{n-1}$.
Introduce the level-set deficits
\[
D_H:=ab-P^2,\quad
D_I:=P^2-P_\rho^2,\quad
D_V:=a\int_\Sigma\frac{k^2}{g}-\gamma^2.
\]
By Cauchy--Schwarz and the isoperimetric
inequality,
$D_H\ge0$, $D_I\ge0$, and $D_V\ge0$.

For each fixed $z>0$, define the set
of critical values of $U(\cdot,z)$ by
\[
\mathcal C_z
:=
\{t\in(0,M_U(z)):
U(x,z)=t,\ \nabla_xU(x,z)=0
\text{ for some }x\in\R^n\}.
\]
Since $U(\cdot,z)$ is smooth, Sard's theorem
\cite[Chapter~3, Theorem~1.3]{Hirsch}
gives $\mathcal L^1(\mathcal C_z)=0$.
By Fubini's theorem, the set
$\mathcal N := \{(t,z):z>0,\ t\in\mathcal C_z\}$
satisfies $\mathcal L^2(\mathcal N)=0$.
Since $t\mapsto\rho(t,z)$ is locally
absolutely continuous, it maps null
sets to null sets. Applying Fubini's
theorem again gives
\[
\mathcal L^2(\widetilde{\mathcal N})=0,
\qquad
\widetilde{\mathcal N}
:=
\{(\rho(t,z),z):(t,z)\in\mathcal N\}.
\]

At a regular pair $(t,z)$, the smooth
dependence of the nearby level surfaces
implies that $m$ is locally $C^1$.
The outward normal velocities of
$\Sigma=\{U(\cdot,z)=t\}$ with respect
to $t$ and $z$ are $-1/g$ and $k/g$,
respectively. The first variation of volume
therefore gives
\[
m_t=-\int_\Sigma\frac1g=-a,
\qquad
m_z=\int_\Sigma\frac{k}{g}=\gamma.
\]
Since $m_t=-a<0$, the implicit function
theorem gives the local $C^1$ regularity
of $t(\rho,z)$. Differentiating $m(t(\rho,z),z)=\omega_n\rho^n$
with respect to $\rho$ and $z$ gives
\begin{equation}\label{eq:speed}
w:=-t_\rho=\frac{P_\rho}{a},
\qquad
t_z=\frac{\gamma}{a}.
\end{equation}

Moreover, since
$m(t,z)=\omega_n\rho(t,z)^n$,
\[
\rho_t=\frac{m_t}{P_\rho}
=-\frac{a}{P_\rho}<0
\]
almost everywhere. As $\rho(\cdot,z)$
is strictly decreasing and locally
absolutely continuous with $\rho_t<0$ almost everywhere,
its inverse $t(\cdot,z)$ is also locally absolutely
continuous. Since the nonregular pairs have measure
zero and $V$ has finite extension energy,
its classical derivatives agree almost
everywhere with its weak derivatives.
Recalling $V(x,z)=t(|x|,z)$, we obtain
\[
\nabla_xV(x,z)
=
-\frac{P_\rho}{a}\frac{x}{|x|},
\qquad
V_z(x,z)=\frac{\gamma}{a}
\]
for almost every $(x,z)$,
where $\rho=|x|$ and all level-set
quantities are evaluated at
$t=t(\rho,z)$.

\smallskip

We next express the horizontal and vertical
energy differences in terms of the level-set
deficits. By the coarea formula and the
nullity of the horizontal critical set,
for almost every $z>0$,
\[
\begin{aligned}
\int_{\R^n}|\nabla_xU|^2\,\dd x
&=
\int_0^{M_U(z)}b\,\dd t,\quad
\int_{\R^n}|U_z|^2\,\dd x=
\int_0^{M_U(z)}
\int_\Sigma\frac{k^2}{g}
\,\dd\mathscr H^{n-1}\,\dd t.
\end{aligned}
\]
On the other hand, since
$V(x,z)=t(|x|,z)$, polar integration gives
\[
\begin{aligned}
\int_{\R^n}|\nabla_xV|^2\,\dd x
&=
\int_0^\infty
P_\rho|t_\rho|^2\,\dd\rho,\quad
\int_{\R^n}|V_z|^2\,\dd x=
\int_0^\infty
P_\rho|t_z|^2\,\dd\rho.
\end{aligned}
\]
For fixed $z>0$, \eqref{eq:speed} gives
the change of variables
\[
t_\rho=-\frac{P_\rho}{a},
\qquad
P_\rho\,\dd\rho=-a\,\dd t.
\]
Consequently,
\[
\begin{aligned}
\int_{\R^n}|\nabla_xV|^2\,\dd x
&=
\int_0^{M_U(z)}
\frac{P_\rho^2}{a}\,\dd t,\quad
\int_{\R^n}|V_z|^2\,\dd x=
\int_0^{M_U(z)}
\frac{\gamma^2}{a}\,\dd t.
\end{aligned}
\]
In these integrals, the level-set
quantities are evaluated at
$\rho=\rho(t,z)$.

Since
\[
ab-P_\rho^2=D_H+D_I,
\qquad
a\int_\Sigma\frac{k^2}{g}-\gamma^2=D_V,
\]
subtracting the corresponding energy
identities yields
\begin{equation}\label{eq:coarea-horizontal}
\int_{\R^n}
\bigl(|\nabla_xU|^2-|\nabla_xV|^2\bigr)
\,\dd x
=
\int_0^{M_U(z)}
\frac{D_H+D_I}{a}\,\dd t,
\end{equation}
and
\begin{equation}\label{eq:coarea-vertical}
\int_{\R^n}
\bigl(|U_z|^2-|V_z|^2\bigr)
\,\dd x
=
\int_0^{M_U(z)}
\frac{D_V}{a}\,\dd t.
\end{equation}
The changes of variables are first justified
on compact intervals of regular values.
Since the critical values and their images
under $t\mapsto\rho(t,z)$ have measure zero,
monotone convergence extends the nonnegative
energy identities to the full intervals.

\smallskip

For $\rho,z>0$, define
\[
q(\rho,z)
:=
\inf_{y\in\R^n}
|E_{\rho,z}\triangle B_\rho(y)|,
\]
where $\triangle$ denotes the symmetric
difference. The following lemma controls
$q/\rho$ and the positive part of $q_\rho$
by the horizontal deficits $D_H+D_I$.
We use a bounded radial flow in place of
the homothetic deformation in
\cite[Lemma~3.2]{GMR}. This yields a
scale-invariant estimate for all $\rho,z>0$,
with a constant depending only on $n$,
without the confinement assumption in
\cite[Proposition~3.4]{GNR}.

\begin{lemma}
\label[lemma]{lem:horizontal}
There exists a constant $C_n>0$, depending
only on $n$, such that
\begin{equation}\label{eq:horizontal}
\frac{q^2}{\rho^2}+(q_\rho)_+^2
\le C_n(D_H+D_I)
\end{equation}
for almost every
$(\rho,z)\in(0,\infty)^2$,
where the deficits are evaluated at
$t=t(\rho,z)$.
Moreover, for every $\rho,z>0$, $0\le q(\rho,z)\le2\omega_n\rho^n,$
and
$|q(\rho,z)-q(\sigma,z)|\le2\omega_n|\rho^n-\sigma^n|$ for every $\sigma>0$.
\end{lemma}

\begin{proof}[\textnormal{\textbf{Proof}}]
\textbf{Step 1: Lipschitz continuity in the radius.}
Fix $z>0$ and write
$E_\rho=E_{\rho,z}$ and $q(\rho)=q(\rho,z)$.
For $0<\rho<\sigma$, the inclusions $E_\rho\subset E_\sigma,\,
B_\rho(y)\subset B_\sigma(y)$
give, for every $y\in\R^n$,
\[
\begin{aligned}
&\bigl|
|E_\rho\triangle B_\rho(y)|
-
|E_\sigma\triangle B_\sigma(y)|
\bigr|\le
|E_\sigma\setminus E_\rho|
+
|B_\sigma(y)\setminus B_\rho(y)|=
2\omega_n(\sigma^n-\rho^n).
\end{aligned}
\]
Taking infima over $y$ yields
\[
|q(\rho)-q(\sigma)|
\le2\omega_n|\rho^n-\sigma^n|,
\qquad
0\le q(\rho)\le2\omega_n\rho^n.
\]
Thus $q$ is locally Lipschitz on $(0,\infty)$,
uniformly in $z$ on compact radius intervals.

Fix $\rho>0$ where $q_\rho$
exists and $t(\rho,z)$ is a regular value.
Since $|E_\rho|=|B_\rho|=\omega_n\rho^n$,
\[
q(\rho)
=
2\omega_n\rho^n
-
2\sup_{y\in\R^n}|E_\rho\cap B_\rho(y)|.
\]
The function
$y\longmapsto|E_\rho\cap B_\rho(y)| = (\one_{E_\rho}*\one_{B_\rho})(y)$
is continuous and compactly supported,
since $E_\rho$ is bounded.
Its supremum is positive and therefore
attained at some $y\in\R^n$. Hence $q(\rho)=|E_\rho\triangle B_\rho(y)|.$

\smallskip
\noindent
\textbf{Step 2: Comparison by a bounded radial flow.}
Choose $\chi\in C^\infty([0,\infty))$ with
\[
0\le\chi\le1,\qquad
\chi=0\ \text{on }[0,1/4],\qquad
\chi=1\ \text{on }[1/2,\infty).
\]
Define
\[
X(x)
=
\chi\left(\frac{|x-y|}{\rho}\right)
\frac{x-y}{|x-y|},
\qquad X(y)=0.
\]
Then
\[
\|X\|_\infty\le1,\qquad
\|DX\|_\infty\le\frac{C_n}{\rho},
\qquad
X=\nu_{B_\rho(y)}
\quad\text{on }\partial B_\rho(y).
\]

Let $\Phi_h$ be the flow of $X$:
$\partial_h\Phi_h(x)=X(\Phi_h(x))$ and $\Phi_0(x)=x$.
Since $X$ is smooth and globally Lipschitz,
$\Phi_h$ is a diffeomorphism of $\R^n$.
For $0<h<\rho/4$, $\Phi_h(B_\rho(y))=B_{\rho+h}(y).$
Moreover,
\[
\det D\Phi_h(x)
=
\exp\left(
\int_0^h
\operatorname{div}X(\Phi_\tau(x))
\,\dd\tau
\right).
\]
Since $\|\operatorname{div}X\|_\infty
\le C_n/\rho$, we obtain $\det D\Phi_h(x)\le e^{C_nh/\rho}.$
Using the minimizing center $y$ and
the triangle inequality for symmetric
differences, we get
\[
\begin{aligned}
q(\rho+h)
&\le
|E_{\rho+h}\triangle B_{\rho+h}(y)|\\
&\le
|E_{\rho+h}\triangle\Phi_h(E_\rho)|+
|\Phi_h(E_\rho)
\triangle\Phi_h(B_\rho(y))|\\
&\le
|E_{\rho+h}\triangle\Phi_h(E_\rho)|
+
e^{C_nh/\rho}q(\rho).
\end{aligned}
\]

We next estimate the first term.
Set $t=t(\rho,z)$ and
$\Sigma=\partial E_\rho =\{x:U(x,z)=t\}$.
Since $\Sigma$ is compact and regular,
$g=|\nabla_xU|$ has a positive minimum
on $\Sigma$. Choose a tubular neighborhood
$\mathcal N$ of $\Sigma$ and a compact
set $K$ such that
$\{U(\cdot,z)\ge t/2\} \subset\operatorname{int}K$.
The function $|U(\cdot,z)-t|$ has
a positive minimum on $K\setminus\mathcal N$,
while $U<t/2$ outside $K$.
Hence all level surfaces sufficiently
close to $\Sigma$ lie in $\mathcal N$.

By the implicit function theorem,
$\partial E_{\rho+h}$ and $\Phi_h(\Sigma)$
are normal graphs over $\Sigma$ for
sufficiently small $h>0$.
Denote their normal displacements by
$\theta_h$ and $\zeta_h$, respectively.
Since \eqref{eq:speed} gives
\[
t(\rho+h,z)=t-hw+o(h),
\qquad
w=\frac{P_\rho}{a},
\]
the identity $U(x+\theta_h(x)\nu(x),z)
=t(\rho+h,z)$
implies
\[
\theta_h(x)=h\frac{w}{g(x)}+o(h).
\]
Similarly, from
$\Phi_h(x)=x+hX(x)+o(h)$, $\zeta_h(x)=hX(x)\cdot\nu(x)+o(h).$
Both expansions are uniform on $\Sigma$.
In the normal coordinates $x+r\nu(x)$,
the volume Jacobian satisfies
$\mathcal J(x,r)=1+O(|r|)$
uniformly for $x\in\Sigma$ and small $r$.
The two sets agree outside $\mathcal N$
for sufficiently small $h$. Therefore
\[
|E_{\rho+h}\triangle\Phi_h(E_\rho)|=
\int_\Sigma
\left|
\int_{\zeta_h(x)}^{\theta_h(x)}
\mathcal J(x,r)\,\dd r
\right|
\,\dd\mathscr H^{n-1}(x).
\]
Dividing by $h$ and letting $h\downarrow0$
gives
\[
\lim_{h\downarrow0}
\frac{|E_{\rho+h}\triangle\Phi_h(E_\rho)|}{h}=
\int_\Sigma
\left|\frac wg-X\cdot\nu\right|
\,\dd\mathscr H^{n-1}.
\]

Returning to the comparison inequality
and using the differentiability of $q$
at $\rho$, we obtain
\begin{equation}\label{eq:horizontal-motion}
q_\rho
\le
\frac{C_n}{\rho}q
+
\int_\Sigma
\left|\frac wg-X\cdot\nu\right|
\,\dd\mathscr H^{n-1}.
\end{equation}

\smallskip
\noindent
\textbf{Step 3: Estimates by the level-set deficits.}
Set
\[
Y:=\frac wg,\qquad
\overline Y:=\frac{P_\rho}{P}\le1,
\qquad
d_P:=P-P_\rho\ge0.
\]
Since $w=P_\rho/a$, $\int_\Sigma Y=P_\rho.$
Moreover,
\[
\begin{aligned}
\int_\Sigma\frac{(Y-\overline Y)^2}{Y}
&=
P_\rho-2\overline YP
+\frac{\overline Y^2}{w}b=
\frac{P_\rho}{P^2}(ab-P^2)
=
\frac{P_\rho}{P^2}D_H.
\end{aligned}
\]
Weighted Cauchy--Schwarz therefore gives
\[
\begin{aligned}
\left(\int_\Sigma|Y-\overline Y|\right)^2
&\le
\left(\int_\Sigma Y\right)
\left(\int_\Sigma
\frac{(Y-\overline Y)^2}{Y}\right)=
\frac{P_\rho^2}{P^2}D_H
\le D_H.
\end{aligned}
\]

The divergence theorem and $\int_{B_\rho(y)}\operatorname{div}X=P_\rho$ give
\[
\begin{aligned}
\int_\Sigma(1-X\cdot\nu)
&=
P-\int_{E_\rho}\operatorname{div}X\le
d_P+\frac{C_n}{\rho}q.
\end{aligned}
\]
Since $\|X\|_\infty\le1$ and
$0<\overline Y\le1$,
\[
\begin{aligned}
\int_\Sigma|\overline Y-X\cdot\nu|
&\le
P(1-\overline Y)
+\int_\Sigma(1-X\cdot\nu)\le
2d_P+\frac{C_n}{\rho}q.
\end{aligned}
\]
Combining these estimates with
\eqref{eq:horizontal-motion} yields
\[
(q_\rho)_+
\le
C_n\left(
\frac q\rho+\sqrt{D_H}+d_P
\right).
\]

Finally, the quantitative isoperimetric
inequality \cite[Theorem~1.1]{FMP08}
gives
$q^2 \le C_n\rho^{n+1}(P-P_\rho) = C_n\rho^{n+1}d_P$.
Since $D_I=d_P(P+P_\rho),$
and $P+P_\rho\ge P_\rho=n\omega_n\rho^{n-1}$,
we obtain
\[
\frac{q^2}{\rho^2}
\le
C_n\frac{\rho^{n-1}}{P+P_\rho}D_I
\le C_nD_I.
\]
Furthermore, $d_P^2
\le d_P(P+P_\rho)=D_I.$
Consequently, $(q_\rho)_+^2
\le C_n(D_H+D_I),$
which, together with the bound for $q^2/\rho^2$,
proves \eqref{eq:horizontal}.
\end{proof}

\subsection{Differentiation at fixed volume}

Recall that $V(\cdot,z)=U(\cdot,z)^*$ is
the symmetric decreasing rearrangement of
$U(\cdot,z)$, and $W=\Ext\phi$
is the extension of $\phi$.
We introduce the signed boundary coordinate
$r=1-\rho$ and express $V$, $W$, and $q$
in these coordinates. Define the rearranged
level function by
$v(r,z):=t(1-r,z)=V((1-r)e_1,z)$.
The corresponding reference function is
$v_0(r,z):=W((1-r)e_1,z)$.
The level-set asymmetry becomes $Q(r,z):=q(1-r,z).$
Set $F:=v-v_0$ and denote the inward
radial derivatives by
$p:=v_r=w(1-r,z)$ and $p_0:=(v_0)_r$.
Here $p>0$ almost everywhere. For $r<0$, the corresponding superlevel set
has volume greater than $|B|$. We include
these levels because the averaging interval
crosses $r=0$.

\smallskip

To control the variation of the radial averages
with respect to $z$, we need a weak vertical
derivative identity for the fixed-volume
asymmetry $Q$. Since $Q$ need not be absolutely
continuous in $z$, we work with the product
$pQ$. Adapting the fixed-volume differentiation
and weak change-of-variables arguments in
\cite[Lemma~3.5 and Proposition~3.6]{GNR},
we obtain the following identity and weighted
estimates for general nonnegative $f$,
without using a torsion equation.

\begin{lemma}
\label[lemma]{lem:flux}
Let $0<\delta<1$, $h>0$, and set
$\mathcal R_{\delta,h}=(-\delta,\delta)\times(0,h)$.
There exists $J\in L^2_{\mathrm{loc}}(\mathcal R_{\delta,h})$
such that
\begin{equation}\label{eq:flux}
\partial_z(pQ)
=
J+\partial_r(v_zQ)-v_zQ_r
\end{equation}
in $\mathcal D'(\mathcal R_{\delta,h})$.
Moreover,
\begin{equation}\label{eq:action}
\iint_{\mathcal R_{\delta,h}}
\wgt\left(
|\nabla F|^2
+p^2Q^2
+p^2(Q_r)_-^2
+|J|^2
\right)\dd r\dd z
\le C_{n,s,\delta}\mathfrak d.
\end{equation}
In addition, $|Q_r|\le C_n$ for almost every
$(r,z)\in\mathcal R_{\delta,h}$.
Here $C_{n,s,\delta}>0$ depends only on
$n,s,\delta$, while $C_n>0$ depends only
on $n$. Both constants are independent of
$h$, $f$, and $\mathfrak d$.
\end{lemma}

\begin{proof}[\textnormal{\textbf{Proof}}]
\textbf{Step 1: Weak derivatives in level coordinates.}
Let
$\mathcal O = \{(t,z):z>0,\ 0<t<M_U(z)\}$.
For $(t,z)\in\mathcal O$, define
\[
S(t,z)
=
\inf_{y\in\R^n}
|E(t,z)\triangle B_{\rho(t,z)}(y)|.
\]

For a measurable set $E$ of positive
finite measure, let $\mathcal S(E):=|E|\cA(E).$
Comparison with balls having a common
center gives
\[
|\mathcal S(E)-\mathcal S(E')|
\le
|E\triangle E'|+\bigl||E|-|E'|\bigr|
\le2|E\triangle E'|.
\]
Since $S(t,z)=\mathcal S(E(t,z))$
and $E(t_2,z)\subset E(t_1,z)$
for $t_1<t_2$, the Lipschitz estimate
for $\mathcal S$ and the coarea formula give
\[
\begin{aligned}
|S(t_2,z)-S(t_1,z)|
&\le2|E(t_1,z)\triangle E(t_2,z)|=2\int_{t_1}^{t_2}a(t,z)\,\dd t.
\end{aligned}
\]
Hence $S(\cdot,z)$ is locally absolutely
continuous, with $|S_t|\le2a,\, m_t=-a.$

We next establish the vertical derivatives.
Fix a compact rectangle contained in
$\mathcal O$. Its associated superlevel
sets lie in a common compact spatial set.
Since $U$ is continuous and its positive
level sets have zero Lebesgue measure,
$m$ and $S$ are continuous on this rectangle.

At regular levels, define
\[
\vartheta(t,z)
=
\int_{\partial E(t,z)}
\frac{|U_z|}{|\nabla_xU|}
\,\dd\mathscr H^{n-1}.
\]
For almost every $t$, let $\mu_t$ be the
nonnegative measure on positive height
intervals $I$ defined by
\[
\mu_t(I)
=
\int_{\R^n}
\left|
D_z\one_{\{U(x,\cdot)>t\}}
\right|(I)\,\dd x.
\]
For every nonnegative continuous function
$\Phi$ compactly supported in the chosen
rectangle, the one-dimensional $BV$ coarea
formula and horizontal coarea formula give
\[
\begin{aligned}
\int\!\int\Phi(t,z)\,\dd\mu_t(z)\,\dd t
&=
\iint_{\R^n\times(0,\infty)}
|U_z(x,z)|\Phi(U(x,z),z)
\,\dd x\dd z\\
&=
\iint\Phi(t,z)\vartheta(t,z)
\,\dd t\dd z.
\end{aligned}
\]
These integrals are locally finite.
By disintegration, for almost every $t$, $\dd\mu_t(z)=\vartheta(t,z)\,\dd z.$
Consequently, for almost every $t$ and
$z_1<z_2$ in the chosen height interval,
\[
|E(t,z_2)\triangle E(t,z_1)|
\le\mu_t([z_1,z_2])=\int_{z_1}^{z_2}\vartheta(t,z)\,\dd z.
\]
The $L^1$-continuity of the superlevel
sets extends this estimate to all
endpoints in the height interval.
The Lipschitz estimate for $\mathcal S$
then gives, almost everywhere in
the chosen rectangle,
$|S_z|\le2\vartheta$ and $|m_z|\le\vartheta$.
At regular levels, the first variation
of volume gives $m_z=\gamma$.
Combining these estimates with the
horizontal derivative bounds yields $S,m\in W^{1,1}_{\mathrm{loc}}(\mathcal O).$

\smallskip
\noindent
\textbf{Step 2: Fixed-volume differentiation and weak flux.}
At regular levels, define
\[
Z=\partial_z+\frac{\gamma}{a}\partial_t.
\]
Since $m_t=-a$ and $m_z=\gamma$, $Zm=0$.
Thus $Z$ differentiates along levels
of fixed volume.

Near a regular pair, the level surfaces
vary as smooth normal graphs, so $S$ is
locally Lipschitz. At a regular
differentiability point, fix
$\rho=\rho(t,z)$ and set
$t_\varepsilon=t(\rho,z+\varepsilon)$.
By \eqref{eq:speed}, $t_\varepsilon
=
t+\varepsilon\frac{\gamma}{a}
+o(\varepsilon).$
Uniformly on $\Sigma$, the normal displacement
of $\partial E(t_\varepsilon,z+\varepsilon)$
relative to $\Sigma=\partial E(t,z)$ is $\varepsilon\frac{k-\gamma/a}{g}
+o(\varepsilon).$
Since the two superlevel sets have
the same volume, comparison with balls
of the same radius and the normal graph
formula give
\[
\begin{aligned}
|S(t_\varepsilon,z+\varepsilon)-S(t,z)|
&\le
|E(t_\varepsilon,z+\varepsilon)
\triangle E(t,z)|\\
&=
|\varepsilon|\int_\Sigma
\frac{|k-\gamma/a|}{g}
\,\dd\mathscr H^{n-1}
+o(|\varepsilon|).
\end{aligned}
\]
Dividing by $|\varepsilon|$ and letting
$\varepsilon\to0$, we obtain
\[
|ZS|\le
\int_\Sigma
\frac{|k-\gamma/a|}{g}
\,\dd\mathscr H^{n-1}\le
\left(
a\int_\Sigma
\frac{(k-\gamma/a)^2}{g}
\,\dd\mathscr H^{n-1}
\right)^{1/2}=\sqrt{D_V}.
\]

Define $J(r,z)
=
p(r,z)(ZS)(v(r,z),z)$
at regular differentiability points,
and set $J=0$ on the remaining null set.
Then, for almost every
$(r,z)\in\mathcal R_{\delta,h}$, $|J|^2\le p^2D_V.$

We next justify the change of variables.
Since
\[
r(t,z)
=
1-\left(\frac{m(t,z)}{\omega_n}\right)^{1/n},
\]
the identities $m_t=-a$ and $m_z=\gamma$
give
$r_t=\frac{a}{P_\rho},\,
r_z=-\frac{\gamma}{P_\rho}$.
By inversion and the chain rule,
\[
v_r=p=\frac{P_\rho}{a},
\qquad
v_z=\frac{\gamma}{a},
\qquad
Q_r=pS_t.
\]
In particular, $r_z=-\frac{v_z}{p}$ at fixed level $t$,
and $\dd t=p\,\dd r$ at fixed height $z$.
Since $|S_t|\le2a$, we have
\[
|Q_r|
\le2pa
=
2P_\rho
\le C_n,\quad\text{in }\mathcal R_{\delta,h}.
\]
We also have
\[
\begin{aligned}
|v_z|
&=
\left|\frac{\gamma}{a}\right|
\le\sup_\Sigma|U_z|,\quad
0<p=
\frac{P_\rho}{a}
\le
\frac{P_\rho}{P}\sup_\Sigma g
\le\sup_\Sigma g.
\end{aligned}
\]
Hence $p$, $v_z$, and $Q_r$ are locally
bounded on $\mathcal R_{\delta,h}$.

Let $\psi\in C_c^\infty(\mathcal R_{\delta,h})$
and set $\Psi(t,z)=\psi(r(t,z),z).$
The preimage of $\operatorname{supp}\psi$
is compactly contained in $\mathcal O$.
Since $S,m\in W^{1,1}_{\mathrm{loc}}(\mathcal O)$
and $m>0$, we also have
$r\in W^{1,1}_{\mathrm{loc}}(\mathcal O)$.
The functions $S$ and $r$ are locally
bounded, so the weak product and chain
rules apply to $S\Psi$. Using the definition
of $J$ and $\dd t=p\,\dd r$, we obtain
\[
\begin{aligned}
\iint_{\mathcal R_{\delta,h}}J\psi\,\dd r\dd z
&=
\iint_{\mathcal O}(ZS)\Psi\,\dd t\dd z=
-\iint_{\mathcal O}S\Psi_z\,\dd t\dd z
+\iint_{\mathcal O}
\frac{\gamma}{a}S_t\Psi\,\dd t\dd z\\
&=
-\iint_{\mathcal R_{\delta,h}}
pQ\psi_z\,\dd r\dd z+
\iint_{\mathcal R_{\delta,h}}
v_zQ\psi_r\,\dd r\dd z+
\iint_{\mathcal R_{\delta,h}}
v_zQ_r\psi\,\dd r\dd z.
\end{aligned}
\]
Here we used
\[
\Psi_z
=
\psi_z+r_z\psi_r,
\qquad
r_z=-\frac{v_z}{p},
\qquad
Q_r=pS_t.
\]
This proves \eqref{eq:flux}.

\smallskip
\noindent
\textbf{Step 3: Energy control.}
Since $\rho=1-r\in(1-\delta,1+\delta)
\subset(0,2)$ and $Q_r=-q_\rho$,
the scale-invariant estimate
\eqref{eq:horizontal} gives, for almost every
$(r,z)\in\mathcal R_{\delta,h}$,
$Q^2+(Q_r)_-^2 \le C_n(D_H+D_I)$.
Together with $|J|^2\le p^2D_V$,
this yields
\begin{equation}\label{eq:flux-deficit}
p^2Q^2+p^2(Q_r)_-^2+|J|^2
\le
C_np^2(D_H+D_I+D_V).
\end{equation}

Since $a=\frac{P_\rho}{p},\,
\dd t=p\,\dd r$,
the change of variables $t=v(r,z)$
at fixed height gives
\[
\int_{v(-\delta,z)}^{v(\delta,z)}
\frac{D_H+D_I+D_V}{a}\,\dd t
=
\int_{-\delta}^{\delta}
\frac{p^2}{P_{1-r}}
(D_H+D_I+D_V)\,\dd r.
\]
On $\mathcal R_{\delta,h}$, we have
$P_{1-r}\asymp_{n,\delta}1$.
Thus \eqref{eq:extsplit},
\eqref{eq:coarea-horizontal}, and
\eqref{eq:coarea-vertical} imply
\[
\begin{aligned}
&\iint_{\mathcal R_{\delta,h}}
\wgt p^2(D_H+D_I+D_V)
\,\dd r\dd z\le
\frac{C_{n,\delta}}{d_s}
\bigl(\|U\|_{\cD}^2-\|V\|_{\cD}^2\bigr)
\le C_{n,s,\delta}\mathfrak d.
\end{aligned}
\]
Combining this with
\eqref{eq:flux-deficit}, we obtain
\[
\iint_{\mathcal R_{\delta,h}}
\wgt\left(
p^2Q^2+p^2(Q_r)_-^2+|J|^2
\right)\dd r\dd z
\le C_{n,s,\delta}\mathfrak d.
\]
In particular,
$J\in L^2_{\mathrm{loc}}(\mathcal R_{\delta,h})$.
Since $V$ and $W$ are radial in $x$,
polar integration gives
\[
\begin{aligned}
&d_s\iint_{\mathcal R_{\delta,h}}
\wgt P_{1-r}|\nabla F|^2
\,\dd r\dd z\le
\|V-W\|_{\cD}^2
\le\mathfrak d.
\end{aligned}
\]
Using $P_{1-r}\asymp_{n,\delta}1$ again,
\[
\iint_{\mathcal R_{\delta,h}}
\wgt|\nabla F|^2
\,\dd r\dd z
\le C_{n,s,\delta}\mathfrak d.
\]
Combining these estimates proves
\eqref{eq:action}.
\end{proof}

\subsection{Radial derivative estimates for Poisson extensions}
\label{sec:radial-derivatives}

The energy estimate \eqref{eq:action} does not provide
a positive lower bound for the reference radial
derivative $p_0$. We derive the required estimates
from the radial monotonicity and boundary bounds
of $\phi$.

Throughout this subsection, let
$0<\alpha\le\beta$ with $\alpha<2s$.
Suppose that $\phi$ is nonnegative, radial,
and radially nonincreasing, vanishes almost
everywhere outside $B$, and satisfies, for
almost every $x\in B$,
$c_0d(x)^\beta\le\phi(x)\le C_0d(x)^\alpha$.
In the application to \cref{thm:functional},
we take $\alpha=s-\eta$ and $\beta=s+\eta$.

We first represent $\phi$ as a positive
superposition of characteristic functions
of concentric balls. Let
$g(r)=\phi(re_1)$, $0<r<1$, be its
right-continuous nonincreasing representative.
The boundary bounds give
$0\le g(r)\le C_0(1-r)^\alpha$ for $0<r<1$.
In particular, $g(1-)=0$ and $g(0+)\le C_0$.
Set $g(1)=0$ and let $\mu$ be the positive
Lebesgue--Stieltjes measure on $(0,1]$
defined by
$\mu((a,b])=g(a)-g(b)$ for $0<a<b\le1$.
Then $\mu((0,1])=g(0+)\le C_0$.
For every $0<r<1$, we have
$\mu((r,1])=g(r)$ and $\mu([r,1])=g(r-) =\lim_{t\uparrow r}g(t)$.
Consequently, for almost every $x\in\R^n$,
\[
\phi(x)
=\int_{(0,1]}\one_{B_\tau}(x)\,\dd\mu(\tau).
\]

The boundary bounds on $\phi$ now give,
for every $0<h<1$,
$c_0h^\beta \le\mu([1-h,1]) \le C_0h^\alpha$.
We also need to control the contribution
of radii away from $1$. Fix $b>\alpha$
and $0<h<1$. For each $k\ge0$, set
$A_k =\{\tau\in(0,1]: 2^kh\le1-\tau<2^{k+1}h\}$.
Since $\mu(A_k)\le C_0(2^{k+1}h)^\alpha,$
we obtain
\[
\int_{A_k}(1-\tau)^{-b}\,\dd\mu(\tau)
\le(2^kh)^{-b}\mu(A_k)\le 2^\alpha C_0\,2^{k(\alpha-b)}h^{\alpha-b}.
\]
Here the bound for $\mu(A_k)$ also holds
when $2^{k+1}h\ge1$, since
$\mu((0,1])\le C_0$ and $\alpha>0$.
As $b>\alpha$, summing the geometric
series gives
\begin{equation}\label{eq:mutail}
\int_{1-\tau\ge h}
(1-\tau)^{-b}\,\dd\mu(\tau)
\le C_{b,\alpha}C_0h^{\alpha-b}.
\end{equation}

Following the dimension-raising argument in the proof of
\cite[Lemma~A.1]{GNR}, we represent the radial derivative
of the Poisson extension of $\one_{B_\tau}$ using
the Poisson kernel in dimension $n+2$. Integrating this representation
against $\mu$ will yield the estimates for $p_0$
in \cref{lem:radial-estimates}, extending the
ball-speed estimates of \cite[Lemma~A.1]{GNR}
to general radial nonincreasing functions
satisfying the boundary bounds above.

\begin{lemma}
\label[lemma]{lem:lift}
For $\rho,\tau,z>0$, let
\[
F_\tau(\rho,z)
=
(P_z^{(n,s)}*\one_{B_\tau})(\rho e_1),
\qquad
k_\tau=-\partial_\rho F_\tau.
\]
Then
\begin{equation}\label{eq:lift}
k_\tau(\rho,z)
=
\frac{\rho}{\tau}
\int_{\partial B_\tau^{n+2}}
P_z^{(n+2,s)}(\rho e_1-y)
\,\dd\mathscr H^{n+1}(y),
\end{equation}
where $B_\tau^{n+2}$ is the ball
of radius $\tau$ in $\R^{n+2}$. Moreover, uniformly for $\frac12\le\rho,\tau\le\frac32,\,
0<z\le\frac14,$
one has
\begin{equation}\label{eq:cap}
k_\tau(\rho,z)
\asymp_{n,s}
\frac{z^{2s}}
{\bigl((\rho-\tau)^2+z^2\bigr)^{(1+2s)/2}}.
\end{equation}
\end{lemma}

\begin{proof}[\textnormal{\textbf{Proof}}]
By the Gauss--Green formula
\cite[Section~5.8]{EG}, we obtain
\[
k_\tau(\rho,z)
=
\int_{\partial B_\tau^n}
P_z^{(n,s)}(\rho e_1-y)
\frac{y_1}{\tau}
\,\dd\mathscr H^{n-1}(y).
\]

Set
\[
\kappa=\frac{n+2s}{2},
\qquad
A(u)=\rho^2+\tau^2+z^2-2\rho\tau u.
\]
Integration by parts gives
\[
\int_{-1}^1
u(1-u^2)^{(n-3)/2}A(u)^{-\kappa}\,\dd u=
\frac{2\kappa\rho\tau}{n-1}
\int_{-1}^1
(1-u^2)^{(n-1)/2}
A(u)^{-\kappa-1}\,\dd u.
\]
Using spherical coordinates in dimensions $n$ and
$n+2$, together with
\[
a_{n+2,s}=\frac{\kappa}{\pi}a_{n,s},
\qquad
|\sphere^n|=\frac{2\pi}{n-1}|\sphere^{n-2}|,
\]
we obtain \eqref{eq:lift}. 

We next prove \eqref{eq:cap}. Set $A=(\rho-\tau)^2+z^2.$
By \eqref{eq:lift} and polar integration
on $\partial B_\tau^{n+2}$,
\[
\frac{k_\tau(\rho,z)}{z^{2s}}
\asymp_{n,s}
\int_0^\pi
\frac{\sin^n\theta}
{\bigl(A+2\rho\tau(1-\cos\theta)\bigr)
^{(n+2+2s)/2}}
\,\dd\theta.
\]
Since $\rho\tau\asymp1$, the inequalities $1-\cos\theta\ge\frac{2\theta^2}{\pi^2},\,
\sin\theta\le\theta$
give
\[
\begin{aligned}
\frac{k_\tau(\rho,z)}{z^{2s}}
&\le
C_{n,s}
\int_0^\infty
\frac{\theta^n}
{(A+\theta^2)^{(n+2+2s)/2}}
\,\dd\theta=
C_{n,s}A^{-(1+2s)/2}.
\end{aligned}
\]

For the lower bound, restrict the angular
integral to $0<\theta<\min\{1,\sqrt A\}.$
On this interval, $\sin\theta\ge c\theta,\,
1-\cos\theta\le\frac{\theta^2}{2},$
and hence
\[
\frac{k_\tau(\rho,z)}{z^{2s}}\ge
c_{n,s}A^{-(n+2+2s)/2}
\int_0^{\min\{1,\sqrt A\}}
\theta^n\,\dd\theta\ge
c_{n,s}A^{-(1+2s)/2},
\]
where the last inequality uses
$A\le17/16$ in the stated parameter range.
\end{proof}

We now derive the estimates for $p_0$ needed
in the moving and fixed radial averages.
The pointwise bounds control the moving weight,
while the fixed-scale estimates provide a
positive lower bound for the averaging denominator
and control the vertical variation of $v_0$.

Fix a nonnegative $\chi_0\in C_c^\infty((-2,4))$
such that
$0\le\chi_0\le1$ and $\chi_0=1$ on $[-1,3]$.

\begin{lemma}
\label[lemma]{lem:radial-estimates}
There exists $h_0\in(0,1/32)$, depending
only on $n,s$, such that the following
estimates hold: for $0<z<h_0$ and $z\le r\le2z$, $p_0(r,z)\ge cz^{\beta-1};$ for $|r|\le1/4$ and $0<z<1/4$,
\[
p_0(r,z)>0,
\qquad
|\nabla p_0(r,z)|
\le\frac C z p_0(r,z).
\]
Moreover, for $0<h<h_0$,
\begin{equation}\label{eq:fixedprofile}
\begin{aligned}
\inf_{0<z\le h}
\int_{\R}
p_0(r,z)\chi_0(r/h)\,\dd r
&\ge ch^\beta,\quad
\int_0^h\int_{-2h}^{4h}
|(v_0)_z(r,z)|\,\dd r\,\dd z\le Ch^{1+\alpha}.
\end{aligned}
\end{equation}
All constants depend only on
$n,s,\alpha,\beta,c_0,C_0$ and the fixed cutoff.
\end{lemma}

\begin{proof}[\textnormal{\textbf{Proof}}]
\textbf{Step 1: Pointwise speed and derivative bounds.}
By the Stieltjes representation,
\[
p_0(r,z)
=
\int_{(0,1]}
k_\tau(1-r,z)\,\dd\mu(\tau).
\]
Suppose that $0<z<h_0,\,
z\le r\le2z.$
For $1-z\le\tau\le1$, $|(1-r)-\tau|
\le2z.$
By \eqref{eq:cap}, $k_\tau(1-r,z)\ge\frac c z.$
Therefore,
\[
p_0(r,z)\ge
\frac c z\mu([1-z,1])\ge
cz^{\beta-1}.
\]

To estimate the derivatives, define the
finite positive measure on $\R^{n+2}$
\[
\widetilde\mu
=
\int_{(0,1]}
\frac1\tau
\mathscr H^{n+1}
\big|_{\partial B_\tau^{n+2}}
\,\dd\mu(\tau).
\]
Its total mass satisfies
\[
\begin{aligned}
\widetilde\mu(\R^{n+2})
&=
|\sphere^{n+1}|
\int_{(0,1]}\tau^n\,\dd\mu(\tau)\le C_nC_0.
\end{aligned}
\]
By \eqref{eq:lift},
\[
\frac{p_0(r,z)}{1-r}
=
\bigl(P_z^{(n+2,s)}*\widetilde\mu\bigr)
((1-r)e_1).
\]
Direct differentiation of the Poisson kernel
gives
\[
|\nabla_{x,z}P_z^{(m,s)}(x)|
\le
\frac{C_{m,s}}zP_z^{(m,s)}(x).
\]
Since $\widetilde\mu$ is positive and nonzero,
we have $p_0(r,z)>0$ for $r<1$ and $z>0$.
Moreover, for $|r|\le1/4$ and $0<z<1/4$,
we have $1-r\asymp1$, and hence
\[
|\partial_rp_0(r,z)|
+
|\partial_zp_0(r,z)|
\le
\frac C z p_0(r,z).
\]
This proves the derivative estimate.

\smallskip
\noindent
\textbf{Step 2: Lower bound for the fixed-scale integral.}
Fix $0<z\le h<h_0$.
For $1-h\le\tau\le1$, set $d_\tau=1-\tau\in[0,h].$
If $|r-d_\tau|\le z$, then $-h\le r\le2h,\,
\chi_0(r/h)=1,$
and $|(1-r)-\tau|=|r-d_\tau|\le z.$
Thus \eqref{eq:cap} gives
\[
k_\tau(1-r,z)\ge\frac c z
\qquad
\text{for }|r-d_\tau|\le z.
\]
By Tonelli's theorem,
\[
\begin{aligned}
\int_{\R}
p_0(r,z)\chi_0(r/h)\,\dd r
&=
\int_{(0,1]}\int_{\R}
k_\tau(1-r,z)\chi_0(r/h)
\,\dd r\,\dd\mu(\tau)\\
&\ge
\int_{[1-h,1]}
\int_{d_\tau-z}^{d_\tau+z}
\frac c z\,\dd r\,\dd\mu(\tau)\ge
c\mu([1-h,1])\ge ch^\beta.
\end{aligned}
\]
The lower bound is uniform for $0<z\le h$.

\smallskip
\noindent
\textbf{Step 3: Integrated vertical variation.}
Since the Poisson kernel has unit integral,
differentiation with respect to $z$ gives $\int_{\R^n}\partial_zP_z^{(n,s)}(x)\,\dd x=0.$
Moreover, direct differentiation yields
\[
|\partial_zP_z^{(n,s)}(x)|
\le\frac{C_{n,s}}zP_z^{(n,s)}(x).
\]
Fix $\rho,\tau,z>0$ and set
$\ell=|\rho-\tau|$. Using the vanishing
integral of $\partial_zP_z^{(n,s)}$,
we can write
\[
\partial_zF_\tau(\rho,z)
=
\begin{cases}
\displaystyle
\int_{B_\tau}
\partial_zP_z^{(n,s)}(\rho e_1-y)\,\dd y,
&\rho\ge\tau,\\[6pt]
\displaystyle
-\int_{\R^n\setminus B_\tau}
\partial_zP_z^{(n,s)}(\rho e_1-y)\,\dd y,
&\rho<\tau.
\end{cases}
\]
In the first case, $|\rho e_1-y|\ge\ell$
for $y\in B_\tau$; in the second case,
the same inequality holds for
$y\in\R^n\setminus B_\tau$.
Consequently,
\[
|\partial_zF_\tau(\rho,z)|
\le\frac{C_{n,s}}z
\int_{|x|\ge\ell}P_z^{(n,s)}(x)\,\dd x.
\]
By polar integration and the normalization
of the Poisson kernel,
\[
\int_{|x|\ge\ell}P_z^{(n,s)}(x)\,\dd x
\le C_{n,s}
\left(\frac z{z+\ell}\right)^{2s}.
\]
Combining these estimates, we obtain
\begin{equation}\label{eq:profile-vertical-kernel}
|\partial_zF_\tau(\rho,z)|
\le C_{n,s}
\frac{z^{2s-1}}
{(z+|\rho-\tau|)^{2s}}.
\end{equation}

Set
\[
I_\tau(h)
=
\int_0^h\int_{-2h}^{4h}
|\partial_zF_\tau(1-r,z)|
\,\dd r\,\dd z,
\qquad
d_\tau=1-\tau.
\]
If $d_\tau\le8h$, then
\eqref{eq:profile-vertical-kernel} and
the change of variables $z=hZ,\,r=hR$
give
\[
\begin{aligned}
I_\tau(h)
&\le
C_{n,s}h
\int_0^1 Z^{2s-1}
\int_0^{10}(Z+T)^{-2s}\,\dd T\,\dd Z\le C_sh.
\end{aligned}
\]
The last integral is finite for every
$0<s<1$, as follows by splitting
the inner integral at $T=Z$.
If $d_\tau>8h$, then $|r-d_\tau|\ge\frac{d_\tau}{2}$ for $-2h<r<4h.$
Hence
\[
I_\tau(h)\le
C_{n,s}h\,d_\tau^{-2s}
\int_0^h z^{2s-1}\,\dd z\le
C_{n,s}h^{1+2s}d_\tau^{-2s}.
\]

Finally, the Stieltjes representation and
Tonelli's theorem give
\[
\begin{aligned}
&\int_0^h\int_{-2h}^{4h}
|(v_0)_z(r,z)|\,\dd r\,\dd z\le
\int_{(0,1]}I_\tau(h)\,\dd\mu(\tau)\\
\qquad\le&\,
Ch\mu([1-8h,1])+
Ch^{1+2s}
\int_{1-\tau>8h}
(1-\tau)^{-2s}\,\dd\mu(\tau).
\end{aligned}
\]
Since $\alpha<2s$, the boundary mass estimate
and \eqref{eq:mutail} with $b=2s$ yield
\[
\begin{aligned}
&\int_0^h\int_{-2h}^{4h}
|(v_0)_z(r,z)|\,\dd r\,\dd z\le
Ch^{1+\alpha}
+
Ch^{1+2s}(8h)^{\alpha-2s}\le
Ch^{1+\alpha}.
\end{aligned}
\]
This completes the proof.
\end{proof}

\section{Radial averages and proof of the functional rearrangement inequality}
\label{sec:corner}

We prove \cref{thm:functional} by controlling
$q(1,z)$ as $z\downarrow0$. Motivated by
the averaging method in \cite[Theorem~3.10]{GNR},
we use two different radial averages:
a moving average on intervals of length $O(z)$
for $h\le z\le z_0$, and a fixed average
on an interval of length $O(h)$ for $0<z\le h$.
Both averages are weighted by $p=v_r$.
The estimates for $p_0=(v_0)_r$ and the
following lemma provide positive lower bounds
for their denominators. The weak vertical
flux identity controls their variation in $z$.
We then recover $\cA(D)$ from the fixed-volume
superlevel sets of $U(\cdot,z)$ by controlling
$|D\setminus\{f>0\}|$.

Throughout this section, let
$\alpha=s-\eta$ and $\beta=s+\eta$, with $0<\eta<\min\{s,1-s,1/6\}$,
as in \cref{thm:functional}. 
Apply \cref{lem:flux} with $\delta=h=1/4$, and set
$\mathcal R := \mathcal R_{1/4,1/4} = (-1/4,1/4)\times(0,1/4)$.
By \cref{lem:horizontal}, there exists
$A_n>0$, depending only on $n$, such that
\begin{equation}\label{eq:lipQ}
    |Q(r,z)-Q(r',z)|
\le A_n|r-r'|
\end{equation}
for all $r,r'\in(-1/4,1/4)$ and $0<z<1/4$.
Choose $C_*>0$ sufficiently large that
\eqref{eq:action} on $\mathcal R$ holds with
right-hand side $\mathfrak e:=C_*\mathfrak d.$

The next estimate controls the difference between averages
of $p$ and $p_0$ on a radial interval of length $h$.
It will ensure that the averaging denominators remain positive.

\begin{lemma}
\label[lemma]{lem:window}
Let $h>0$ be sufficiently small that
$(-3h,5h)\times(0,2h)\subset\mathcal R$.
If $\psi_h\in C_c^\infty((-2h,4h))$ satisfies $|\psi_h|+h|\psi_h'|\le C_1,$
then
\[\sup_{0<z\le h}
\left|\int F_r(r,z)\psi_h(r)\,\dd r\right|
\le CC_1h^{s-1/2}\mathfrak e^{1/2}.\]
Here $F_r$ denotes the weak derivative of $F$ with respect to $r$.
The constant $C>0$ depends only on $s$ and is independent of
$h$, $\psi_h$, $C_1$, and $\mathfrak e$.
\end{lemma}

\begin{proof}[\textnormal{\textbf{Proof}}]
Set
\[
T_h(z)=\int F_r(r,z)\psi_h(r)\,\dd r
=-\int F(r,z)\psi_h'(r)\,\dd r.
\]
Since $\|\psi_h\|_{L^2(\mathbb R)}^2\le CC_1^2h,\,
\|\psi_h'\|_{L^2(\mathbb R)}^2\le CC_1^2h^{-1},$
the Cauchy--Schwarz inequality and \eqref{eq:action} give
\[
\int_0^{2h}z^{1-2s}|T_h(z)|^2\,\dd z\le CC_1^2h\mathfrak e,\quad
\int_0^{2h}z^{1-2s}|T_h'(z)|^2\,\dd z\le CC_1^2h^{-1}\mathfrak e,
\]
where $T_h'(z)=-\int F_z(r,z)\psi_h'(r)\,\dd r$
in the weak sense.

Since $\int_h^{2h}z^{1-2s}\,\dd z\asymp_s h^{2-2s}$,
the weighted mean-value inequality yields some
$z_*\in(h,2h)$ such that $|T_h(z_*)|
\le CC_1h^{s-1/2}\mathfrak e^{1/2}.$
For $0<z\le h$, the weighted Cauchy--Schwarz inequality yields
\[
\begin{aligned}
|T_h(z)|
&\le |T_h(z_*)|+\int_z^{z_*}|T_h'(t)|\,\dd t\\
&\le |T_h(z_*)|
+\left(\int_0^{2h}t^{2s-1}\,\dd t\right)^{1/2}
 \left(\int_0^{2h}t^{1-2s}|T_h'(t)|^2\,\dd t\right)^{1/2}\le CC_1h^{s-1/2}\mathfrak e^{1/2}.
\end{aligned}
\]
The continuous representative of $T_h$ agrees with its
horizontal slice pairing by integration by parts and the
joint continuity of $v$ and $v_0$ at positive heights.
This completes the proof.
\end{proof}

We now prove the rearrangement theorem. The proof first controls \(q(1,z)\) as \(z\downarrow0\) using moving and fixed radial averages. We then estimate \(\mathcal A(D)\) by comparing \(D\) with the fixed-volume superlevel sets of \(U(\cdot,z)\) and controlling \(|D\setminus\{f>0\}|\).

\begin{proof}[\textnormal{\textbf{Proof of \cref{thm:functional}}}]
We first assume that $D$ is bounded.
Since $\cA(D)\le 2$, the conclusion follows by enlarging the
constant in \eqref{eq:functional} when $\mathfrak e\ge\mathfrak e_0$.
We therefore assume $0<\mathfrak e<\mathfrak e_0$, where
$0<\mathfrak e_0<1$ will be chosen sufficiently small. Fix $z_0>0$
small enough that the estimates in \cref{lem:radial-estimates}, \cref{lem:window}
apply and all the regions below lie in $\mathcal R$. Set $h=\mathfrak e^{1/[2(1-2\eta)]}<\frac{z_0}{4}.$

\smallskip
\noindent
\textbf{Step 1: Moving averages for $h\le z\le z_0$.}
Choose $0\le\chi\in C_c^\infty((1,2))$ and
$\int\chi=1$. Define
\[
\zeta(r,z)=\frac{z^{\beta-1}\chi(r/z)}{p_0(r,z)},\quad
M(z)=\int p\zeta\,\dd r,\quad
N(z)=\int pQ\zeta\,\dd r,\quad
\overline Q(z)=\frac{N(z)}{M(z)}.
\]
By \cref{lem:radial-estimates}, on the support of $\zeta$,
\begin{equation}\label{eq:three esti}
    |\zeta|+z|\zeta_r|+z|\zeta_z|\le C,
\qquad
\int p_0\zeta\,\dd r=z^\beta.
\end{equation}
Since $p_0\zeta=z^{\beta-1}\chi(r/z)$, we also have
\begin{equation}\label{eq:moving-test}
\partial_z(p_0\zeta)
=\frac{\beta}{z}p_0\zeta
 -\partial_r\left(\frac rz p_0\zeta\right).
\end{equation}
By \eqref{eq:three esti} and applying \cref{lem:window} at scale $z$ with
$\psi_z=\zeta(\cdot,z)$ gives
\[|M(z)-z^\beta|=\left|\int F_r\zeta\,\dd r\right|
\le Cz^{s-1/2}\mathfrak e^{1/2},\]
thus, we obtain
\[
\frac{|M(z)-z^\beta|}{z^\beta}
\le C\mathfrak e^{1/2}h^{-1/2-\eta}
=C\mathfrak e^{(1-6\eta)/[4(1-2\eta)]}.
\]
Since $\eta<1/6$, we may decrease $\mathfrak e_0$ so that
\begin{equation}\label{eq:den}
M(z)\ge\tfrac12 z^\beta,
\qquad h\le z\le z_0.
\end{equation}
As $p\zeta\ge0$ and $\zeta$ is supported in $I_z=(z,2z)$,
the Lipschitz bound for $Q$ in \eqref{eq:lipQ} implies
\begin{equation}\label{eq:moving-oscillation}
|Q(r,z)-\overline Q(z)|\le A_nz,
\qquad r\in I_z.
\end{equation}

The flux identity \eqref{eq:flux} and
$\partial_zp=\partial_rv_z$ give, for almost every
$z\in(h,z_0)$,
\[
M'(z)=\int(-v_z\zeta_r+p\zeta_z)\,\dd r,\quad
N'(z)=\int\bigl(J\zeta-v_z\partial_r(Q\zeta)
                   +pQ\zeta_z\bigr)\,\dd r.
\]
These formulas hold in the weak sense. In particular,
$M,N,\overline Q\in W^{1,1}_{\mathrm{loc}}((h,z_0))$.
Subtracting $\overline Q M'$ from $N'$ yields
\begin{equation}\label{eq:moving-raw}
M\overline Q'
={}\int J\zeta\,\dd r-\int v_zQ_r\zeta\,\dd r+\int(Q-\overline Q)(p\zeta_z-v_z\zeta_r)\,\dd r.
\end{equation}

Using $\partial_zp_0=\partial_r(v_0)_z$ and
\eqref{eq:moving-test}, we obtain
\[
p_0\zeta_z-(v_0)_z\zeta_r
=\partial_z(p_0\zeta)-\partial_r((v_0)_z\zeta)=\frac\beta z p_0\zeta
-\partial_r\left[\left(\frac rz p_0+(v_0)_z\right)\zeta\right].
\]
Integration by parts and
$\int(Q-\overline Q)p\zeta\,\dd r=0$ therefore give
\[
\begin{aligned}
&\int(Q-\overline Q)
       (p_0\zeta_z-(v_0)_z\zeta_r)\,\dd r
 -\int(v_0)_zQ_r\zeta\,\dd r\\
\quad=&\,\frac\beta z\int(Q-\overline Q)p_0\zeta\,\dd r
 +\int\frac rz p_0\zeta Q_r\,\dd r\\
\quad=&\,-\frac\beta z\int(Q-\overline Q)F_r\zeta\,\dd r
 +\int\frac rz p_0\zeta Q_r\,\dd r.
\end{aligned}
\]
Substituting $p=p_0+F_r$ and
$v_z=(v_0)_z+F_z$ into \eqref{eq:moving-raw} now yields
\begin{equation}\label{eq:average}
\begin{aligned}
M\overline Q'
={}&\int J\zeta\,\dd r
 +\int\frac rz p_0\zeta Q_r\,\dd r
 -\int F_zQ_r\zeta\,\dd r\\
&+\int(Q-\overline Q)
 \left[F_r\left(\zeta_z-\frac\beta z\zeta\right)
       -F_z\zeta_r\right]\,\dd r.
\end{aligned}
\end{equation}

For $r\in I_z$, by \eqref{eq:lipQ}, we have
$0\le(Q_r)_-\le A_n$. Since $p_0(Q_r)_-\le p(Q_r)_-+A_n|F_r|,$
the negative part of the second integral in \eqref{eq:average}
is bounded by
\[
\begin{aligned}
\left(\int\frac rz p_0\zeta Q_r\,\dd r\right)_-
&\le C\int_{I_z}\bigl(p(Q_r)_-+|F_r|\bigr)\,\dd r\\
&\le Cz^{1/2}\left(
 \|p(Q_r)_-\|_{L^2(I_z)}+\|F_r\|_{L^2(I_z)}\right).
\end{aligned}
\]
Moreover, \eqref{eq:moving-oscillation} and
\eqref{eq:three esti} give
\[
\left|\int(Q-\overline Q)
 \left[F_r\left(\zeta_z-\frac\beta z\zeta\right)
       -F_z\zeta_r\right]\,\dd r\right|
\le Cz^{1/2}\|\nabla F(\cdot,z)\|_{L^2(I_z)}.
\]
Also,
\[
\left|\int J\zeta\,\dd r-\int F_zQ_r\zeta\,\dd r\right|
\le Cz^{1/2}\bigl(\|J(\cdot,z)\|_{L^2(I_z)}
                     +\|F_z(\cdot,z)\|_{L^2(I_z)}\bigr).
\]
Hence, by \eqref{eq:den}, we have
\[(\overline Q'(z))_-
\le Cz^{1/2-\beta}e(z)^{1/2},\]
where
\[
e(z):=\|J(\cdot,z)\|_{L^2(I_z)}^2
     +\|p(Q_r)_-(\cdot,z)\|_{L^2(I_z)}^2
     +\|\nabla F(\cdot,z)\|_{L^2(I_z)}^2.
\]
By \eqref{eq:action},
$\int_0^{z_0}z^{1-2s}e(z)\,\dd z\le\mathfrak e$.
Since $\beta=s+\eta$ and $2\eta<1$, weighted
Cauchy--Schwarz gives
\[
\int_h^{z_0}(\overline Q'(z))_-\,\dd z\le C\left(\int_h^{z_0}z^{-2\eta}\,\dd z\right)^{1/2}
\left(\int_h^{z_0}z^{1-2s}e(z)\,\dd z\right)^{1/2}\le C\mathfrak e^{1/2}.
\]

For $z\in[z_0/2,z_0]$, the Cauchy--Schwarz inequality
and $\|\zeta(\cdot,z)\|_2^2\le Cz$ give
\[
N(z)^2
\le Cz\int_{I_z}p(r,z)^2Q(r,z)^2\,\dd r.
\]
Since $\overline Q=N/M$, the lower bound
\eqref{eq:den} yields
\[
\overline Q(z)^2
\le C\int_{I_z}p(r,z)^2Q(r,z)^2\,\dd r.
\]
The $p^2Q^2$ term in \eqref{eq:action} therefore gives
\[
\int_{z_0/2}^{z_0}\overline Q(z)^2\,\dd z
\le C\int_{z_0/2}^{z_0}\int_{I_z}
 z^{1-2s}p^2Q^2\,\dd r\,\dd z
\le C\mathfrak e.
\]
By averaging, there exists $z_*\in(z_0/2,z_0)$ with
$\overline Q(z_*)\le C\mathfrak e^{1/2}$. Thus
\begin{equation}\label{eq:moving-bottom}
\overline Q(h)
\le\overline Q(z_*)+\int_h^{z_*}(\overline Q')_-\,\dd z
\le C\mathfrak e^{1/2}.
\end{equation}

\smallskip
\noindent
\textbf{Step 2: Fixed averages for $0<z\le h$.}
Let $\chi_0\in C_c^\infty((-2,4))$ be the nonnegative
cutoff fixed in \cref{lem:radial-estimates}. For
$0<z\le h$, define
\[
\chi_h(r)=\chi_0(r/h),\qquad
M_h(z)=\int p\chi_h\,\dd r,\qquad
N_h(z)=\int pQ\chi_h\,\dd r,\qquad
\overline Q_h(z)=\frac{N_h(z)}{M_h(z)}.
\]
For every $0<z\le h$, \cref{lem:radial-estimates,lem:window}
and the smallness condition used in \eqref{eq:den} give
\[
M_h(z)\ge ch^\beta-Ch^{s-1/2}\mathfrak e^{1/2}
\ge\tfrac c2h^\beta.
\]
For almost every $z\in(0,h)$, the flux identity
\eqref{eq:flux}, $\partial_zp=\partial_rv_z$,
and the quotient rule yield
\[
M_h\overline Q_h'
={}\int J\chi_h\,\dd r
-\int v_zQ_r\chi_h\,\dd r
-\int v_z(Q-\overline Q_h)\chi_h'\,\dd r.
\]
 Since $p\chi_h\ge0$,
the Lipschitz bound for $Q$ yields
$|Q(r,z)-\overline Q_h(z)|\le6A_nh$ for $-2h<r<4h$.
Together with $|Q_r|\le A_n$ and $|\chi_h'|\le C/h$,
this gives
\[
|\overline Q_h'(z)|
\le Ch^{-\beta}\int_{-2h}^{4h}
\bigl(|J|+|F_z|+|(v_0)_z|\bigr)\,\dd r.
\]
By weighted Cauchy--Schwarz inequality and \eqref{eq:action},
\[
\begin{aligned}
\int_0^h\int_{-2h}^{4h}(|J|+|F_z|)\,\dd r\,\dd z
&\le C\mathfrak e^{1/2}
\left(\int_0^h\int_{-2h}^{4h}z^{2s-1}\,\dd r\,\dd z\right)^{1/2}\le Ch^{s+1/2}\mathfrak e^{1/2}.
\end{aligned}
\]
The vertical variation estimate in \eqref{eq:fixedprofile} gives
\[
\int_0^h\int_{-2h}^{4h}|(v_0)_z|\,\dd r\,\dd z
\le Ch^{1+\alpha}.
\]
Consequently, since $\alpha=s-\eta$ and $\beta=s+\eta$,
\[
\int_0^h|\overline Q_h'(z)|\,\dd z
\le C\left(h^{1/2-\eta}\mathfrak e^{1/2}
              +h^{1-2\eta}\right)\le C\mathfrak e^{1/2}.
\]

The weak continuity of $p(\cdot,z)\,\dd r=\dd_rv(\cdot,z)$
at positive heights ensures that both averages agree
at $z=h$ with their absolutely continuous representatives.
Set
\[
w_1(r)=\frac{p(r,h)\zeta(r,h)}{M(h)},
\qquad
w_2(r)=\frac{p(r,h)\chi_h(r)}{M_h(h)}.
\]
Since $w_1,w_2\ge0$, both have integral one and
are supported in $(-2h,4h)$, the Lipschitz estimate
\eqref{eq:lipQ} gives
\[
\begin{aligned}
|\overline Q_h(h)-\overline Q(h)|
&=\left|\iint
[Q(r,h)-Q(t,h)]w_2(r)w_1(t)
\,\dd r\dd t\right|\le6A_nh.
\end{aligned}
\]
Moreover, since $\overline Q_h\in W^{1,1}_{\mathrm{loc}}((0,h))$
and $\overline Q_h'\in L^1((0,h))$, the limit
$\lim_{z\downarrow0}\overline Q_h(z)$ exists.
Combining the preceding estimates with
\eqref{eq:moving-bottom} and $h\le\mathfrak e^{1/2}$,
we obtain
\begin{equation}\label{eq:bottom}
\begin{aligned}
\lim_{z\downarrow0}\overline Q_h(z)
&\le\overline Q_h(h)
+\int_0^h|\overline Q_h'(z)|\,\dd z\le C\mathfrak e^{1/2}.
\end{aligned}
\end{equation}

\smallskip
\noindent
\textbf{Step 3: Recovery of the asymmetry of $D$.}
Let $G=\{x\in D:f(x)>0\}$ and set
\[
R_G=\left(\frac{|G|}{\omega_n}\right)^{1/n},
\qquad \ell=1-R_G.
\]
Since $\|f\|_2=1$ and $f=0$ almost everywhere
outside $D$, we have $0<|G|\le\omega_n$, and hence
$0\le\ell<1$. If $\ell=0$, then $|D\setminus G|=0$,
so the estimate below is immediate.
We may therefore assume $0<\ell<1$. By equimeasurability, $f^*=0$ almost everywhere
on $B\setminus B_{R_G}$. Using \eqref{eq:hardy}
and the lower bound in \eqref{eq:powers}, we obtain
\[
\begin{aligned}
\mathfrak d
&\ge\Es(f^*-\phi,f^*-\phi)\ge c\int_{B\setminus B_{R_G}}
   \frac{|\phi(x)|^2}{(1-|x|)^{2s}}\,\dd x
\ge c\ell^{1+2\eta}.
\end{aligned}
\]
Consequently,
\begin{equation}\label{eq:missing-mass}
|D\setminus G|
=\omega_n(1-R_G^n)
\le n\omega_n\ell\le C\mathfrak e^{1/(1+2\eta)}
\le C\mathfrak e^{1/2},
\end{equation}
where the last inequality follows from
$\eta<1/2$ and $0<\mathfrak e<1$.

\smallskip

We adapt the recovery argument of \cite[Lemma~3.9]{GNR},
allowing $f$ to vanish on a subset of $D$.
Let $E_z=E_{1,z}$, so that $|E_z|=|D|=\omega_n$.
Since $E_z$ is a superlevel set of $U(\cdot,z)$,
\[
\int_{D\setminus E_z}U(x,z)\,\dd x
\le\int_{E_z\setminus D}U(x,z)\,\dd x.
\]
Using $f=0$ almost everywhere outside $D$, we obtain
\[
\begin{aligned}
0\le\int_{D\setminus E_z}f(x)\,\dd x
&\le\int_{D\triangle E_z}|U(x,z)-f(x)|\,\dd x\le(2\omega_n)^{1/2}
   \|U(\cdot,z)-f\|_{L^2(\mathbb R^n)}
\rightarrow0
\quad z\downarrow0.
\end{aligned}
\]
For any $a>0$,
\[
|D\setminus E_z|
\le|D\setminus G|+|\{0<f\le a\}|
 +\frac1a\int_{D\setminus E_z}f\,\dd x.
\]
First letting $z\downarrow0$ and then $a\downarrow0$ gives
$\limsup_{z\downarrow0}|D\setminus E_z|\le|D\setminus G|$.
Since $|E_z|=|D|$,
\begin{equation}\label{eq:recovery-sets}
\limsup_{z\downarrow0}|D\triangle E_z|
\le2|D\setminus G|.
\end{equation}

By the triangle inequality for symmetric differences,
$\omega_n\cA(D)\le q(1,z)+|D\triangle E_z|$.
Moreover, $\overline Q_h(z)$ is a nonnegative weighted
average of $Q(\cdot,z)$ over $(-2h,4h)$. Hence
$q(1,z)=Q(0,z)\le\overline Q_h(z)+4A_nh$.
Taking $z\downarrow0$ and using \eqref{eq:bottom},
\eqref{eq:missing-mass}, and \eqref{eq:recovery-sets},
we obtain
\[
\omega_n\cA(D)
\le C\mathfrak e^{1/2}+4A_nh+2|D\setminus G|
\le C\mathfrak e^{1/2}.
\]
Since $\mathfrak e=C_*\mathfrak d$, this proves
\eqref{eq:functional}. 
If $\mathfrak d=0$, the left-hand side of
\eqref{eq:action} vanishes. We may therefore
repeat the argument with any
$0<\varepsilon<\mathfrak e_0$ in place of
$\mathfrak e$, taking
$h=\varepsilon^{1/[2(1-2\eta)]}$.
This gives $\cA(D)\le C\varepsilon^{1/2}$,
and letting $\varepsilon\downarrow0$ yields
$\cA(D)=0$.

\smallskip
\noindent
\textbf{Step 4: Open sets of finite measure.}
Let $D\subset\R^n$ be open with $|D|=\omega_n$.
Choose $0\le\chi\le1$ in $C_c^\infty(B_2)$ with
$\chi=1$ on $B$, and, for all sufficiently large $j$, set
\[
f_j=\frac{\chi(\cdot/j)f}{\|\chi(\cdot/j)f\|_2}.
\]
The fractional product estimate \cite[Lemma~5.3]{DNPV},
with $\|\nabla[\chi(\cdot/j)]\|_\infty\le\|\nabla\chi\|_\infty$,
gives
\[
\sup_{j\ge1}\|\chi(\cdot/j)u\|_{\mathcal H^s}
\le C\|u\|_{\mathcal H^s},
\qquad u\in\mathcal H^s(\R^n).
\]
Since $\chi(\cdot/j)u=u$ for all sufficiently large $j$
whenever $u\in C_c^\infty(\R^n)$, density
\cite[Theorem~2.4]{DNPV} yields
$\chi(\cdot/j)f\to f$ strongly in $\mathcal H^s(\R^n)$.
In particular, $\|\chi(\cdot/j)f\|_2\to1$, and hence
$f_j\to f$ strongly in $\mathcal H^s(\R^n)$.

Choose a ball $A_j$ outside $B_{2j}$ with
$|A_j|=|D\setminus B_{2j}|$, taking
$A_j=\varnothing$ when this measure is zero, and set $D_j=(D\cap B_{2j})\cup A_j.$
Then $D_j$ is bounded and open, $|D_j|=\omega_n$,
and $f_j=0$ almost everywhere on $D_j^c$. Moreover, $|D_j\triangle D|
\le2|D\setminus B_{2j}|\rightarrow0.$
Since $|D_j|=|D|=\omega_n$, the triangle inequality
for symmetric differences gives
\[
|\cA(D_j)-\cA(D)|
\le\frac{|D_j\triangle D|}{\omega_n}
\longrightarrow0.
\]

By the $L^2$ contraction of rearrangement
\cite[Theorem~3.5]{LL}, $\|f_j^*-f^*\|_2
\le\|f_j-f\|_2\rightarrow0.$
The fractional P\'olya--Szeg\H{o} inequality
\cite[Theorem~9.2(i)]{AL} gives $\Es(f_j^*,f_j^*)\le\Es(f_j,f_j).$
Thus $(f_j^*)$ is bounded in $\mathcal H^s(\R^n)$.
Together with its strong $L^2$ convergence, this
implies $f_j^*\rightharpoonup f^*$ weakly in
$\mathcal H^s(\R^n)$. Consequently,
\[
\begin{aligned}
&\Es(f_j,f_j)-\Es(f_j^*,f_j^*)
 +\Es(f_j^*-\phi,f_j^*-\phi)\\=&\Es(f_j,f_j)+\Es(\phi,\phi)-2\Es(f_j^*,\phi)\longrightarrow
\Es(f,f)+\Es(\phi,\phi)-2\Es(f^*,\phi).
\end{aligned}
\]
Applying the bounded set estimate to $(D_j,f_j)$,
 and passing to the limit proves \eqref{eq:functional}.
\end{proof}

\section{Spectral stability and sharpness}
\label{sec:applications}

We combine the functional rearrangement inequality with the
spectral and boundary estimates to prove \cref{thm:main}.
For signed functions, the loss in the volumes of the positive
and negative supports controls the interaction arising from
the negative part of the kernel.
We then prove sharpness by adapting the affine deformation
in~\cite[Lemma~5.1]{GNR} to the differentiated Fourier symbol,
and recover the fixed-order fractional inequality by dilation.

\subsection{Signed test functions}

Fix $\eta<\frac12\min\{s,1-s,1/6\}$,
and choose $L_0=L_0(n,s)>0$ sufficiently large that
\cref{lem:gap,prop:barriers} hold for all $L\ge L_0$.
We may enlarge $L_0$ further whenever necessary.
For every nonnegative $f\in\Hfl(\R^n)$ with
$\|f\|_2=1$ and $f=0$ a.e. on $D^c$,
where $D\subset\R^n$ is open and $|D|=\omega_n$, set
$\mathfrak d_L(f) := \Es(f,f)-\Es(f^*,f^*) +\Es(f^*-\pl,f^*-\pl)$.
By \eqref{eq:transfer}, \cref{prop:barriers},
and \cref{thm:functional},
\begin{equation}\label{eq:positive}
\QL(f,f)-\lambda_L
\ge cL\mathfrak d_L(f),
\qquad
\mathfrak d_L(f)\ge c\cA(D)^2.
\end{equation}

We extend \eqref{eq:positive} to functions
that may change sign. The volume loss of
the positive and negative supports allows
us to absorb the mixed term arising from
the negative part of the kernel, following
the argument in
\cite[proof of Theorem~1.1, Step~2]{CCHua}.

\begin{lemma}
\label[lemma]{lem:signed}
Let $D\subset\R^n$ be open with $|D|=\omega_n$,
and let $v\in\Hfl(\R^n)$ satisfy $\|v\|_2=1$
and $v=0$ almost everywhere on $D^c$.
There exist $L_0>0$ and $c=c(n,s)>0$
such that, for every $L\ge L_0$,
\begin{equation}\label{eq:signed}
\QL(v,v)-\lambda_L
\ge cL\cA(D)^2.
\end{equation}
\end{lemma}

\begin{proof}[\textnormal{\textbf{Proof}}]
Set $v_\pm=\max\{\pm v,0\}$ and, for
$i\in\{+,-\}$, define
\[
m_i=\|v_i\|_2^2,
\qquad
a_i=\frac{|\{v_i>0\}|}{\omega_n},
\qquad
f_i=\frac{v_i}{\sqrt{m_i}}
\quad\text{if }m_i>0.
\]
Since the two sign supports are disjoint, $m_++m_-=1,\,
a_++a_-\le1.$

\smallskip
\noindent
\textbf{Step 1: Estimates for the sign parts.}
For $0<a\le1$, set
$b=a^{1/n}$ and $t=\frac2n\log\frac1a\ge0$.
The scaling identity gives
$F_L(B_b)=a^{-2s/n}F_{L+t}(B)$.
By Lemma \ref{lem:gap}, we obtain
\[
F_{L+t}(B)\ge\lambda_L+t\nu_{1,s},
\qquad
\lambda_L\ge\frac{\nu_{1,s}}2L,
\]
and $a^{-2s/n}-1\ge\frac{2s}{n}(1-a)$,
we obtain
\[
F_L(B_b)-\lambda_L
\ge\lambda_L(a^{-2s/n}-1)
\ge\frac{s\nu_{1,s}}nL(1-a).
\]

By Lemma \ref{lem:kernel-properties}, both $v_+$ and $v_-$ belong to $\Hfl(\R^n)$.
For each $i\in\{+,-\}$ with $m_i>0$,
\cref{lem:rearr,lem:ball-support} give
$\QL(f_i,f_i) \ge\QL(f_i^*,f_i^*) \ge F_L(B_{a_i^{1/n}})$.
Consequently, $\QL(f_i,f_i)-\lambda_L
\ge cL(1-a_i).$
Since $f_i$ is also admissible in
\eqref{eq:positive} on $D$,
$\QL(f_i,f_i)-\lambda_L \ge cL\cA(D)^2$.
Hence, we obtain
\begin{equation}\label{eq:signed-parts}
\sum_{i=\pm}
\left[\QL(v_i,v_i)-m_i\lambda_L\right]
\ge cL\left[
\cA(D)^2+\sum_{i=\pm}m_i(1-a_i)
\right].
\end{equation}

\smallskip
\noindent
\textbf{Step 2: Estimate of the mixed term.}
Since $v_+v_-=0$ almost everywhere,
\eqref{eq:kernel} gives
\[
\QL(v_+,v_-)
=
-\iint_{\R^n\times\R^n}
v_+(x)v_-(y)K_{s,L}(|x-y|)
\,\dd x\dd y.
\]
For $r=r_Lt$ with $t>1$, where $r_L$
is defined in \eqref{eq:rl}, $K_{s,L}^-(r)
=
2c_{n,s}r_L^{-n-2s}
\frac{\log t}{t^{n+2s}}.$
Hence
$\|K_{s,L}^-\|_\infty \le Ce^{-(n+2s)L/2}$.
By H\"older's inequality, $\|v_i\|_1
\le|\{v_i>0\}|^{1/2}\|v_i\|_2
=(\omega_na_im_i)^{1/2}.$
It follows that
\begin{equation}\label{eq:signed-mixed}
\QL(v_+,v_-)
\le
\omega_n\|K_{s,L}^-\|_\infty
\sqrt{a_+a_-m_+m_-}.
\end{equation}

\smallskip
\noindent
\textbf{Step 3: Absorption and conclusion.}
Since $a_++a_-\le1$,
\[
\sum_{i=\pm}m_i(1-a_i)
\ge m_+a_-+m_-a_+
\ge2\sqrt{a_+a_-m_+m_-}.
\]
Combining this with \eqref{eq:signed-mixed},
we obtain
\[
2\QL(v_+,v_-)
\le
\omega_n\|K_{s,L}^-\|_\infty
\sum_{i=\pm}m_i(1-a_i).
\]
Enlarge $L_0$ so that $\omega_n\|K_{s,L}^-\|_\infty
\le\frac c2L,$
where $c$ is the constant in
\eqref{eq:signed-parts}. Then
\[
2\QL(v_+,v_-)
\le\frac{cL}{2}
\sum_{i=\pm}m_i(1-a_i).
\]

Finally, since $v=v_+-v_-$ and
$m_++m_-=1$,
\[
\QL(v,v)-\lambda_L
=
\sum_{i=\pm}
\left[\QL(v_i,v_i)-m_i\lambda_L\right]
-2\QL(v_+,v_-).
\]
By \eqref{eq:signed-parts} and the preceding
estimate,
\[
\QL(v,v)-\lambda_L\ge cL\cA(D)^2
+\frac{cL}{2}\sum_{i=\pm}m_i(1-a_i)\ge cL\cA(D)^2.
\]
This proves \eqref{eq:signed}, including
the case where one sign part vanishes.
\end{proof}

\subsection{The spectral inequality and its sharpness}

We complete the proof of \cref{thm:main}.
The lower bound follows from \cref{lem:signed},
while sharpness is established by testing the energy
on volume-preserving affine deformations of the ball
with the transported ball ground state.

\begin{proof}[\textnormal{\textbf{Proof of \cref{thm:main}}}]
\smallskip
\noindent
\textbf{Step 1: The spectral lower bound.}
Let $0<R<R_0:=e^{-L_0/2}$ and set $D:=R^{-1}\Omega,\,L:=L_R=-2\log R.$
Then $|D|=\omega_n$ and $L>L_0$.
By \cref{lem:signed}, every $v\in\Hflzero(D)$ with $\|v\|_2=1$ satisfies
\eqref{eq:signed}.
Taking the Rayleigh infimum and using
\eqref{eq:scale} and
$\cA(D)=\cA(\Omega)$ proves \eqref{eq:main}.

\smallskip
\noindent

\smallskip
\noindent
\textbf{Step 2: Trial energy on ellipsoids.} For $|\eps|$ sufficiently small, let
$T_\eps =\operatorname{diag}(e^\eps,e^{-\eps},1,\ldots,1)$ and $E_\eps=T_\eps B$.
Since $\det T_\eps=1$, we have
$|E_\eps|=\omega_n$.
Let $\pl$ be the $L^2$-normalized first eigenfunction
of $\QL$ on $B$, and set
$v_\eps(x)=\pl(T_\eps^{-1}x)$.
The linear change of variables maps
$C_c^\infty(B)$ into $C_c^\infty(E_\eps)$
and preserves convergence in $\Hfl(\R^n)$.
Hence $v_\eps\in\Hflzero(E_\eps)$
and $\|v_\eps\|_2=1$.

For $0\le\sigma\le1$, define
\[
M_\sigma(\eps)
=
\fint_{\sphere^{n-1}}
|T_\eps^{-T}\theta|^{2\sigma}
\,\dd\mathscr H^{n-1}(\theta).
\]
Since $\widehat{\pl}$ is radial, a Fourier
change of variables followed by polar
integration gives
\begin{equation}\label{eq:affine-energy}
\QL(v_\eps,v_\eps)
=
M_s(\eps)\lambda_L
+
\left.\partial_\sigma M_\sigma(\eps)
\right|_{\sigma=s}
\Es(\pl,\pl).
\end{equation}

We establish an expansion of $M_\sigma$
uniform in $0\le\sigma\le1$.
Set $a(\theta)=\theta_1^2-\theta_2^2,\,
b(\theta)=\theta_1^2+\theta_2^2.$
Since
\[
|T_\eps^{-T}\theta|^2
=
e^{-2\eps}\theta_1^2
+e^{2\eps}\theta_2^2
+\sum_{j=3}^n\theta_j^2,
\]
we have, uniformly on $\sphere^{n-1}$,
\[
\log|T_\eps^{-T}\theta|^2
=
-2\eps a(\theta)
+2\eps^2\bigl(b(\theta)-a(\theta)^2\bigr)
+O_n(|\eps|^3).
\]
The spherical moments satisfy
\[
\fint_{\sphere^{n-1}}a\,\dd\mathscr H^{n-1}=0,
\quad
\fint_{\sphere^{n-1}}b\,\dd\mathscr H^{n-1}
=\frac2n,\quad
\fint_{\sphere^{n-1}}a^2\dd\mathscr H^{n-1}
=\frac4{n(n+2)}.
\]

Writing
\[
|T_\eps^{-T}\theta|^{2\sigma}
=
\exp\left(
\sigma\log|T_\eps^{-T}\theta|^2
\right),
\]
we see that its derivatives of orders
$1,\ldots,4$ with respect to $\eps$
are bounded by $C_n\sigma$, while
the $\sigma$-derivative of its fourth
$\eps$-derivative is bounded by $C_n$,
uniformly for $0\le\sigma\le1$ and
$|\eps|\le\eps_0(n)$.
Moreover, $M_\sigma$ is even in $\eps$,
since exchanging the first two coordinates
replaces $\eps$ by $-\eps$.
Taylor's theorem therefore gives,
uniformly for $0\le\sigma\le1$,
\begin{equation}\label{eq:affine-angular}
M_\sigma(\eps)
=
1+\frac{4\sigma(n+2\sigma)}{n(n+2)}\eps^2
+O_n(\sigma\eps^4),\quad
\partial_\sigma M_\sigma(\eps)=
\frac{4(n+4\sigma)}{n(n+2)}\eps^2
+O_n(\eps^4).
\end{equation}
In particular, $0\le M_\sigma(\eps)-1
\le C_n\sigma\eps^2$
for $0\le\sigma\le1$ and sufficiently
small $|\eps|$.

By \cref{lem:gap}, $\lambda_L\le CL$
and $\Es(\pl,\pl)\le C$ uniformly
for $L\ge L_0$.
Combining these estimates with
\eqref{eq:affine-energy} and
\eqref{eq:affine-angular}, we obtain $F_L(E_\eps)-\lambda_L
\le
\QL(v_\eps,v_\eps)-\lambda_L
\le CL\eps^2.$
By \cite[Lemma~5.1]{GNR},
$\cA(E_\eps)\asymp|\eps|$ for sufficiently
small $|\eps|$. Dilation by $R$ and
\eqref{eq:scale} complete the proof.
\end{proof}

We now apply \cref{thm:functional} to prove sharp quadratic
stability for the fractional Poincar\'e--Sobolev inequalities
throughout the subcritical range.

\begin{proof}[\textnormal{\textbf{Proof of \cref{thm:frac-sobolev}}}]
By scaling, it suffices to consider an open set
$D\subset\R^n$ with $|D|=\omega_n$.
Throughout the proof, write
$\Lambda_D=\Lambda_{s,q}(D)$,
$\Lambda=\Lambda_{s,q}(B)$, and
$\|w\|_s=\Es(w,w)^{1/2}$.
By the fractional P\'olya--Szeg\H{o} inequality,
$\Lambda_D\ge\Lambda>0$.
Since $\cA(D)\le2$, we may assume that
$\delta:=\Lambda_D-\Lambda\le1$.

\smallskip
\noindent
\textbf{Step 1: Existence and uniform boundedness of minimizers.}
We extend the existence argument in \cite[Lemma~2.1]{BCV}
from bounded open sets to open sets of finite measure.
The fractional Sobolev inequality and the finite
measure of $D$ imply that
$\mathcal H_0^s(D)$ embeds continuously into $L^q(D)$.
The embedding is compact: local compactness follows
from \cite[Theorem~7.1]{DNPV}, while H\"older's inequality
and the Sobolev inequality give
\[
\|w\|_{L^q(D\setminus B_R)}
\le C|D\setminus B_R|^{1/q-1/2_s^*}\|w\|_s.
\]
Since $q<2_s^*$ and $|D|<\infty$, the right-hand side
tends to zero uniformly on bounded subsets of
$\mathcal H_0^s(D)$ as $R\to\infty$.
Hence there exists a nonnegative minimizer
$u\in\mathcal H_0^s(D)$ with
$\|u\|_q=1$ and $\Es(u,u)=\Lambda_D$, satisfying
\[
\Es(u,w)
=\Lambda_D\int_Du^{q-1}w\,\dd x
\qquad\text{for every }w\in\mathcal H_0^s(D).
\]
For $q=1$, we use the equivalent linear constraint
$\int_Du\,\dd x=1$ and interpret $u^{q-1}$ as $1$.

We claim that
\begin{equation}\label{eq:sobolev-uniform-bound}
\|u\|_\infty\le C(n,s,q).
\end{equation}
For $M>0$, take $w=(u-M)_+$ as a test function.
The integrand in the Gagliardo representation of
$\Es(u,w)$ is nonnegative.
If $u(x)>M$ and $u(y)\le u(x)/2$, then
\[
u(x)-u(y)\ge\frac{u(x)}2,
\qquad
w(x)-w(y)\ge\frac{w(x)}2.
\]
Moreover, since $\|u\|_q=1$,
\[
|\{y:u(y)>u(x)/2\}|
\le 2^qu(x)^{-q}.
\]
Comparing the complement of this set with the
complement of a ball centered at $x$ gives
\[
\int_{\{u(y)\le u(x)/2\}}
\frac{\dd y}{|x-y|^{n+2s}}
\ge c\,u(x)^{2sq/n}.
\]
Consequently,
\[
\begin{aligned}
c\int_{\{u>M\}}
u^{1+2sq/n}(u-M)\,\dd x
\le\Es(u,w)=\Lambda_D\int_{\{u>M\}}
u^{q-1}(u-M)\,\dd x.
\end{aligned}
\]
Since $2-q+\frac{2sq}{n}>0,$
by the subcriticality of $q$, we may choose
$M=M(n,s,q)$ sufficiently large that $cM^{2-q+2sq/n}>\Lambda+1\ge\Lambda_D.$
It follows that $|\{u>M\}|=0$, proving
\eqref{eq:sobolev-uniform-bound}.

\smallskip
\noindent
\textbf{Step 2: An auxiliary problem on the ball.}
Set $g=u^*$.
Since $g\in\mathcal H^s(\R^n)$ vanishes almost
everywhere outside $B$, \cref{lem:ball-support} gives
$g\in\mathcal H_0^s(B)$.
Moreover, $\|g\|_q=1$ and $\|g\|_\infty\le M$.

Let $\varphi\in\mathcal H_0^s(B)$ be the unique
weak solution of
\begin{equation}\label{eq:sobolev-auxiliary}
\begin{cases}
(-\Delta)^s\varphi=\Lambda g^{q-1}
&\text{in }B,\\
\varphi=0&\text{in }\R^n\setminus B.
\end{cases}
\end{equation}
For $q=1$, the right-hand side is understood
as the constant $\Lambda$.
Equivalently, $\varphi$ is the unique minimizer of
\[
w\longmapsto
\frac12\Es(w,w)
-\Lambda\int_Bg^{q-1}w\,\dd x
\]
over $\mathcal H_0^s(B)$.
Since $g$ is nonnegative and radially nonincreasing,
the fractional P\'olya--Szeg\H{o} inequality and
the Hardy--Littlewood inequality, together with
uniqueness, give
$\varphi\ge0$ and $\varphi=\varphi^*$.
The next calculation is the quadratic duality argument
in \cite[Theorem~2.10]{Carlen}.
Testing \eqref{eq:sobolev-auxiliary} with $g$ yields
\[
\Es(\varphi,g)
=\Lambda\int_Bg^q\,\dd x
=\Lambda.
\]
Testing with $\varphi$ and using H\"older's inequality
and the definition of $\Lambda$, we obtain
\[
\begin{aligned}
\|\varphi\|_s^2
=\Lambda\int_Bg^{q-1}\varphi\,\dd x\le\Lambda\|\varphi\|_q
\le\Lambda^{1/2}\|\varphi\|_s.
\end{aligned}
\]
In particular, $\|\varphi\|_s^2\le\Lambda$.
Therefore,
\begin{equation}\label{eq:sobolev-energy-distance}
\begin{aligned}
\|g-\varphi\|_s^2
=\Es(g,g)-2\Es(g,\varphi)+\Es(\varphi,\varphi)\le\Es(g,g)-\Lambda.
\end{aligned}
\end{equation}

We next establish uniform two-sided boundary bounds
for $\varphi$.
Choose $r_0\in(0,1)$ such that
$M^q|B_{r_0}|\le1/2$.
Since $\|g\|_q=1$ and $g$ is radially nonincreasing,
\[
\frac12
\le\int_{B\setminus B_{r_0}}g^q\,\dd x
\le\omega_n g(x)^q
\qquad\text{for a.e. }x\in B_{r_0}.
\]
Thus there exist $c_0,C_0>0$, depending only on
$n,s,q$, such that
\[
c_0\one_{B_{r_0}}
\le\Lambda g^{q-1}\le C_0
\qquad\text{a.e. in }B.
\]

Let $\tau\in\mathcal H_0^s(B)$ be the solution of
$(-\Delta)^s\tau=1$ in $B$.
By the explicit formula
\cite[formula~(1.4)]{ROS},
\[
\tau(x)=\kappa_{n,s}(1-|x|^2)_+^s,
\]
where $\kappa_{n,s}>0$.
The comparison principle gives $\varphi\le C_0\tau$.

For the lower bound, we adapt the subsolution in
\cite[proof of Lemma~3.2]{ROS}. Fix a nonnegative,
nonzero function $\zeta\in C_c^\infty(B_{r_0})$.
For $x\in B\setminus B_{r_0}$, the integral
representation of the fractional Laplacian gives
\[
(-\Delta)^s\zeta(x)
=-c_{n,s}\int_{B_{r_0}}
\frac{\zeta(y)}{|x-y|^{n+2s}}\,\dd y
\le-c_\zeta
\]
for some $c_\zeta>0$.
Choose $A>0$ such that
$(-\Delta)^s(\tau+A\zeta)\le0$
in $B\setminus B_{r_0}$.
Since $(-\Delta)^s(\tau+A\zeta)$ is bounded in $B$,
there exists $b>0$ such that
\[
(-\Delta)^s\bigl(b(\tau+A\zeta)\bigr)
\le c_0\one_{B_{r_0}}
\le(-\Delta)^s\varphi
\qquad\text{in }B.
\]
By comparison, $b\tau\le b(\tau+A\zeta)\le\varphi\le C_0\tau.$
Hence
\begin{equation}\label{eq:sobolev-boundary}
c\,d(x)^s\le\varphi(x)\le C\,d(x)^s
\qquad\text{a.e. in }B,
\end{equation}
where $c,C>0$ depend only on $n,s,q$.

\smallskip
\noindent
\textbf{Step 3: Application of the quantitative
rearrangement inequality.}
By \eqref{eq:sobolev-energy-distance},
\[
\begin{aligned}
\Es(u,u)-\Es(g,g)+\|g-\varphi\|_s^2\le\Es(u,u)-\Lambda=\delta.
\end{aligned}
\]
The Poincar\'e inequality on $B$ gives $\|g-\varphi\|_2\le C\sqrt{\delta}.$
By \eqref{eq:sobolev-boundary}, we have
$\|\varphi\|_2\ge c>0$.
Thus, for sufficiently small $\delta$,
$\|u\|_2=\|g\|_2\ge c/2$.

Set
\[
f=\frac{u}{\|u\|_2},
\qquad
\phi=\frac{\varphi}{\|\varphi\|_2}.
\]
Using $\|\varphi\|_s\le\Lambda^{1/2}$ and $|\|g\|_2-\|\varphi\|_2|
\le\|g-\varphi\|_2,$
we obtain
\[
\begin{aligned}
\|f^*-\phi\|_s
\le\frac{\|g-\varphi\|_s}{\|g\|_2}
+\frac{|\|g\|_2-\|\varphi\|_2|}
{\|g\|_2\|\varphi\|_2}\|\varphi\|_s\le C\sqrt{\delta}.
\end{aligned}
\]
Consequently,
\[
\Es(f,f)-\Es(f^*,f^*)
+\|f^*-\phi\|_s^2
\le C\delta.
\]
By \eqref{eq:sobolev-boundary}, $\phi$ satisfies
\eqref{eq:powers} for any fixed
$0<\eta<\min\{s,1-s,1/6\}$,
with constants depending only on $n,s,q$.
All the hypotheses of \cref{thm:functional}
are therefore satisfied, and we conclude that
\[
\cA(D)^2
\le C\bigl(\Lambda_{s,q}(D)-\Lambda_{s,q}(B)\bigr).
\]
For larger deficits, the same inequality follows
from $\cA(D)\le2$ by increasing $C$.
The scaling identity
\[
\Lambda_{s,q}(RD)
=R^{-2s-n(2/q-1)}\Lambda_{s,q}(D)
\]
gives the claimed inequality.

\smallskip
\noindent
\textbf{Step 4: Optimality of the exponent.}
By compactness and rearrangement, there exists
a nonnegative radial minimizer
$\psi\in\mathcal H_0^s(B)$ with
$\|\psi\|_q=1$ and $\Es(\psi,\psi)=\Lambda$.
Let $E_\eps=T_\eps B$, where $T_\eps$ is the
volume-preserving linear map in \cref{thm:main}.
The function $\psi_\eps:=\psi\circ T_\eps^{-1}$
belongs to $\mathcal H_0^s(E_\eps)$ and has unit
$L^q$ norm.
By radiality of $\widehat\psi$ and a Fourier
change of variables,
$\Es(\psi_\eps,\psi_\eps)=M_s(\eps)\Lambda$.
Hence \eqref{eq:affine-angular} gives
\[
0\le\Lambda_{s,q}(E_\eps)-\Lambda_{s,q}(B)
\le\bigl(M_s(\eps)-1\bigr)\Lambda
\le C\eps^2.
\]
Since $\cA(E_\eps)\asymp_n|\eps|$, the power $2$
cannot be decreased.
\end{proof}

\section{Uniform fractional stability and the logarithmic endpoint}
\label{sec:fixed-energy}

We prove \cref{thm:small-order,thm:log-endpoint}.
The heat semigroup comparison and the ball eigenvalue
expansions in~\cite{FJW} bound a fixed logarithmic
rearrangement loss and the distance from the ball eigenfunction
by the fractional deficit divided by $s$. We use an
explicit extension of this fixed energy and prove uniform
boundary and radial derivative estimates. The level-set
argument then gives the lower bound in \cref{thm:small-order}.
Ellipsoidal tests give the matching upper bound, and passage
to $s=0$ yields \cref{thm:log-endpoint}.

Throughout this section, constants denoted by $C_n$ depend
only on $n$. The parameter $s_0=s_0(n)>0$ may be decreased
whenever necessary.

\subsection{A fixed comparison of fractional deficits}

Recall that $\nu_{1,s}$ and $\nu_{2,s}$ are the first
two fractional Dirichlet eigenvalues on $B$.
Let $\varphi_s$ be the positive, radially nonincreasing
first Dirichlet eigenfunction of the fractional Laplacian
$(-\Delta)^s$ on $B$, normalized by $\|\varphi_s\|_2=1$.
 Define
\[
\mathscr H(u)
=
\int_{\R^n}
\log(1+|\xi|^2)|\widehat u(\xi)|^2\dd\xi,
\]
on the domain
$\mathcal D(\mathscr H) = \{u\in L^2(\R^n):\mathscr H(u)<\infty\}$.
Since $\log(1+x)\le C_s(1+x^s)$ for $x\ge0$,
we have $\mathcal H^s(\R^n)\subset\mathcal D(\mathscr H)$
for every $s>0$.

\smallskip

The following lemma provides a small-order
counterpart of \cref{lem:rearr,lem:gap}.
It controls the rearrangement loss and
the distance from $\varphi_s$ in the fixed
energy $\mathscr H$, with a constant
independent of $s$ as $s\downarrow0$.

\begin{lemma}
\label[lemma]{lem:fixed-energy}
Let $n\ge2$. There exist $s_0\in(0,1/4)$
and $C_n>0$ such that, for every $0<s<s_0$
and every nonnegative $f\in\mathcal H^s(\R^n)$
satisfying $\|f\|_2=1,\,
|\{f>0\}|\le\omega_n,$
the Schwarz rearrangement $g=f^*$ satisfies
\begin{equation}\label{eq:fixed-energy}
\begin{aligned}
&\mathscr H(f)-\mathscr H(g)
+\mathscr H(g-\varphi_s)
+\|g-\varphi_s\|_2^2\le
C_n\frac{\Es(f,f)-\nu_{1,s}}{s}.
\end{aligned}
\end{equation}
\end{lemma}

\begin{proof}[\textnormal{\textbf{Proof}}]
\smallskip
\noindent
\textbf{Step 1: Comparison of the rearrangement losses.}
For $x\ge0$ and $0<s<1$, the following two integral identities hold:
\[
\frac{x^s}{s}
=
\frac1{\Gamma(1-s)}
\int_0^\infty
(1-e^{-tx})\frac{\dd t}{t^{1+s}},\quad
\log(1+x)
=
\int_0^\infty
(1-e^{-tx})e^{-t}\frac{\dd t}{t}.
\]
Since $t^{-s}\ge e^{-t}$ for $t>0$ and
$0<s<1/4$, and $\Gamma(1-s)$ is uniformly
bounded in this range, there exists $c>0$,
independent of $s$ and $t$, such that
\[
\frac{t^{-1-s}}{\Gamma(1-s)}
\ge c\,\frac{e^{-t}}{t},
\qquad 0<s<1/4,\quad t>0.
\]

Since $f\ge0$, $\|f\|_2=1$, and
$|\{f>0\}|\le\omega_n$, both $f$ and $g$
belong to $L^1(\R^n)\cap L^2(\R^n)$.
For $t>0$, define
$A(t) = \langle g,e^{t\Delta}g\rangle -\langle f,e^{t\Delta}f\rangle$.
The Gaussian heat kernel is nonnegative,
radial, and radially decreasing.
Hence Riesz's rearrangement inequality
\cite[Theorem~3.7]{LL} gives $A(t)\ge0$ for $t>0$.
By Plancherel's theorem, the integral
representations above, and
$\|f\|_2=\|g\|_2$, we obtain
\[
\frac{\Es(f,f)-\Es(g,g)}{s}
=
\frac1{\Gamma(1-s)}
\int_0^\infty
A(t)\frac{\dd t}{t^{1+s}}\ge
c\int_0^\infty
A(t)e^{-t}\frac{\dd t}{t}=
c\bigl(\mathscr H(f)-\mathscr H(g)\bigr).
\]

\smallskip
\noindent
\textbf{Step 2: A uniform spectral estimate on the ball.}

Let $\lambda_k^{\ln}(B)$, $k=1,2$,
denote the first two Dirichlet eigenvalues
of the logarithmic Laplacian.
Since $B$ is smooth, the eigenvalue expansion
in \cite[Theorem~1.1(i)]{FJW} applies for
$k=1,2$ and gives
$\nu_{k,s} = 1+s\lambda_k^{\ln}(B)+o(s)$ as $s\downarrow0$.
By \cite[Theorem~1.4(iii)]{CW},
the first logarithmic eigenvalue is simple.
Thus $\lambda_2^{\ln}(B)>
\lambda_1^{\ln}(B)$, and, after decreasing
$s_0$, for every $0<s<s_0$, we obtain
\begin{equation}\label{eq:small-ball-spectrum}
\nu_{1,s}
=
1+s\lambda_1^{\ln}(B)+o(s),
\qquad
\nu_{2,s}-\nu_{1,s}
\ge c_n s.
\end{equation}

We next prove that every
$u\in\mathcal H^s(\R^n)$ vanishing almost
everywhere outside $B$ satisfies
\[
\frac{\Es(u,u)-\|u\|_2^2}{s}
\ge
\mathscr H(u)-C_n\|u\|_2^2.
\]
Since $u$ vanishes outside $B$,
$\|\widehat u\|_\infty
\le C_n\|u\|_1\le C_n\|u\|_2$.
Splitting the integral into $|\xi|<1$
and $|\xi|\ge1$, we obtain
\[
\int_{\R^n}
\log(1+|\xi|^{-2})
|\widehat u(\xi)|^2\dd\xi
\le C_n\|u\|_2^2.
\]
Using $x^s\ge1+s\log x$ for $x>0$,
together with $\log(1+x)=\log x+\log(1+x^{-1}),$
we obtain
\[
\frac{\Es(u,u)-\|u\|_2^2}{s}\ge
\int_{\R^n}
\log|\xi|^2|\widehat u(\xi)|^2\dd\xi\ge
\mathscr H(u)-C_n\|u\|_2^2.
\]

Applying this estimate to $\varphi_s$,
and using $\Es(\varphi_s,\varphi_s)=\nu_{1,s}$, we conclude from
\eqref{eq:small-ball-spectrum} that
\[
\mathscr H(\varphi_s)
\le\frac{\nu_{1,s}-1}{s}+C_n
\le C_n.
\]

\smallskip
\noindent
\textbf{Step 3: Distance from the first ball eigenfunction.}

Since $|\{f>0\}|\le\omega_n$, the Schwarz
rearrangement $g=f^*$ vanishes almost
everywhere outside $B$. By the fractional
P\'olya--Szeg\H{o} inequality and
\cref{lem:ball-support}, we have
$g\in\mathcal H_0^s(B)$.
Write
$g=t\varphi_s+h$, $t=\langle g,\varphi_s\rangle$, and $h\perp\varphi_s$.
Since $g,\varphi_s\ge0$ and both have
unit $L^2$ norm, $0\le t\le1,\,
t^2+\|h\|_2^2=1.$
The eigenvalue equation for $\varphi_s$ gives
$\Es(g,g) = t^2\nu_{1,s}+\Es(h,h)$.

Set
\[
D_s=\frac{\Es(g,g)-\nu_{1,s}}{s}\ge0.
\]
By the variational characterization of
$\nu_{2,s}$ and
\eqref{eq:small-ball-spectrum},
\[
D_s\ge
\frac{\nu_{2,s}-\nu_{1,s}}{s}
\|h\|_2^2
\ge c_n\|h\|_2^2.
\]
On the other hand, the estimate from Step 2
and the bound
$|(\nu_{1,s}-1)/s|\le C_n$ imply
\[
D_s
=
\frac{\Es(h,h)-\|h\|_2^2}{s}
-\frac{\nu_{1,s}-1}{s}\|h\|_2^2\ge
\mathscr H(h)-C_n\|h\|_2^2.
\]
The spectral gap gives
$\|h\|_2^2\le C_nD_s$.
Combining this with the preceding estimate,
we obtain
$\mathscr H(h)+\|h\|_2^2 \le C_nD_s$.
Since $g-\varphi_s=h-(1-t)\varphi_s$
and $(1-t)^2\le\|h\|_2^2$, the quadratic
form inequality and the bound from Step 2 give
\[
\begin{aligned}
&\mathscr H(g-\varphi_s)
+\|g-\varphi_s\|_2^2\le
2\mathscr H(h)
+2(1-t)^2\mathscr H(\varphi_s)
+\|h\|_2^2+(1-t)^2\le C_nD_s.
\end{aligned}
\]

Finally,
\[
\begin{aligned}
\frac{\Es(f,f)-\nu_{1,s}}{s}
={}&
\frac{\Es(f,f)-\Es(g,g)}s
+\frac{\Es(g,g)-\nu_{1,s}}s.
\end{aligned}
\]
Both terms on the right are nonnegative.
The first controls
$\mathscr H(f)-\mathscr H(g)$ by Step 1,
and the second controls
$\mathscr H(g-\varphi_s)+\|g-\varphi_s\|_2^2$
by Step 3. This proves \eqref{eq:fixed-energy}.
\end{proof}

\subsection{A uniform boundary lower bound}

To obtain estimates uniform as $s\downarrow0$, we need
a lower bound for $\varphi_s$ with a fixed boundary exponent.
The uniform $L^\infty$ bound and local uniform convergence
of $\varphi_s$ follow from
\cite[Theorem~1.1(ii) and Corollary~1.3]{FJW}.
We establish the lower bound using a fixed-power barrier.

Set $a_0=\frac1{16}$ and $b_0=\frac18$.
The inequality $a_0<b_0$ will be used to control
a logarithmic factor in the extension estimates below.

\begin{lemma}
\label[lemma]{lem:small-ball-profile}
There exist $s_0,c,C>0$, depending only on $n$,
such that, for every $0<s<s_0$ and $x\in B$,
$c(1-|x|)^{a_0} \le\varphi_s(x)\le C$.
\end{lemma}

\begin{proof}[\textnormal{\textbf{Proof}}]
\smallskip
\noindent
\textbf{Step 1: Uniform interior positivity and the barrier.}
By \cite[Theorem~1.1(ii) and Corollary~1.3]{FJW},
\[
\|\varphi_s\|_\infty\le C_n,
\qquad
\varphi_s\longrightarrow\varphi_0
\quad\text{locally uniformly in }B,
\]
where $\varphi_0$ is the positive, normalized first
Dirichlet eigenfunction of the logarithmic Laplacian.
Since $\varphi_0$ is continuous, radially nonincreasing,
and positive almost everywhere in $B$, it has a positive
minimum on each closed subball. Consequently, for every
$r\in(0,1)$, there exist $m_r,s_r>0$ such that $\inf_{B_r}\varphi_s\ge m_r,\,0<s<s_r.$

Define $b(x)=(1-|x|^2)_+^{a_0}$.
Since $b$ is compactly supported and belongs to
$C^{a_0}(\R^n)$,
$\|b(\cdot+h)-b\|_2^2 \le C\min\{|h|^{2a_0},1\}$.
It follows that $b\in\mathcal H^s(\R^n)$ for
$0<s<a_0$. By \cref{lem:ball-support},
we also have $b\in\mathcal H_0^s(B)$.
In the following, we take $s_0<a_0/4$.

\smallskip
\noindent
\textbf{Step 2: Uniform convergence of the barrier equation.}

Since $b$ is compactly supported and belongs to
$C^{a_0}(\R^n)$, \cite[Lemma~5.3]{FJW} gives
\[
\frac{(-\Delta)^s b-b}{s}
\longrightarrow(-\Delta)^{\ln}b
\quad\text{uniformly on }\overline B.
\]
The limit is continuous on $\overline B$.
For $x\in\partial B$, we have $b(x)=0$, and
the integral representation in
\cite[Theorem~1.1]{CW} gives
\[
(-\Delta)^{\ln}b(x)
=
-c_n'\int_B\frac{b(y)}{|x-y|^n}\dd y<0,
\qquad
c_n'=\frac{\Gamma(n/2)}{\pi^{n/2}}.
\]
The integral is finite since
$b(y)\le C|x-y|^{a_0}$ for $x\in\partial B$.
By radial symmetry and continuity, $\sup_{x\in\partial B}(-\Delta)^{\ln}b(x)<0.$
Moreover, \eqref{eq:small-ball-spectrum} gives $\frac{\nu_{1,s}-1}{s}
\rightarrow\lambda_1^{\ln}(B).$
Therefore,
\[
\frac{((-\Delta)^s-\nu_{1,s})b}{s}
\longrightarrow
(-\Delta)^{\ln}b
-\lambda_1^{\ln}(B)b
\quad\text{uniformly on }\overline B.
\]
Since the limiting function is continuous and
strictly negative on $\partial B$, there exist
$t_0\in(0,1/2)$ and $s_0>0$, depending only on
$n$, such that, with
$A=\{x\in B:1-|x|<t_0\}$, we have
$((-\Delta)^s-\nu_{1,s})b\le0$ in $A$ for $0<s<s_0$.

\smallskip
\noindent
\textbf{Step 3: Comparison in the boundary annulus.}

By Step 1, after decreasing $s_0$ if necessary,
there exists $m>0$, independent of $s$, such that
$\varphi_s\ge m$ on $B\setminus A$
for every $0<s<s_0$.
Since $0\le b\le1$, choose $c=m/2$ and set
$w=\varphi_s-cb$. Then $w\ge m/2$ on
$B\setminus A$, and $w_-\in\mathcal H_0^s(B)$
vanishes almost everywhere outside $A$.

Since $b\in C^{a_0}(\R^n)$ and $2s<a_0$,
the pointwise formula for $(-\Delta)^s b$
defines a bounded function on $B$.
Its pairing with $w_-$ agrees with the
fractional Dirichlet form by Fubini's theorem.
Using the eigenvalue equation for $\varphi_s$
and the inequality from Step 2, we obtain
\[
\begin{aligned}
\Es(w,w_-)-\nu_{1,s}\langle w,w_-\rangle
&=-c\bigl(
\Es(b,w_-)-\nu_{1,s}\langle b,w_-\rangle
\bigr)\\
&=-c\int_A
\bigl((-\Delta)^s b-\nu_{1,s}b\bigr)
w_-\dd x\ge0.
\end{aligned}
\]

On the other hand, $w=w_+-w_-$ and
\[
\Es(w_+,w_-)
=
-c_{n,s}
\iint_{\R^n\times\R^n}
\frac{w_+(x)w_-(y)}
{|x-y|^{n+2s}}\dd x\dd y
\le0.
\]
By the variational characterization of $\nu_{1,s}$,
$\Es(w_-,w_-)\ge\nu_{1,s}\|w_-\|_2^2$.
Consequently,
\[
\begin{aligned}
0
&\le
\Es(w,w_-)-\nu_{1,s}\langle w,w_-\rangle\\
&=
\Es(w_+,w_-)
-\Es(w_-,w_-)+\nu_{1,s}\|w_-\|_2^2
\le0.
\end{aligned}
\]
If $w_-\not\equiv0$, then
$\Es(w_+,w_-)<0$, since $w_+>0$
on $B\setminus A$ and the fractional kernel
is strictly positive. This is a contradiction.
Thus $w_-=0$, and
\[
\varphi_s(x)\ge cb(x)
=c(1-|x|^2)^{a_0}
\ge c(1-|x|)^{a_0},
\qquad x\in B.
\]
Together with the uniform $L^\infty$ bound
from Step 1, this completes the proof.
\end{proof}

\subsection{A Bessel extension for the comparison energy}

Unlike the Caffarelli--Silvestre extension
used for $\Es$, we now consider an extension
associated with the fixed quadratic form
$\mathscr H$. This form corresponds to the
logarithmic Schr\"odinger operator $(I-\Delta)^{\ln}$
studied in~\cite{Feul}.
We use the Bessel weight and multiplier from the
Krein representation of the gamma process
in~\cite[Theorem~2.1, Eq.~(2.9), and Section~3.3]{DMY},
together with the variational extension theorem
of Kwa\'snicki and Mucha~\cite[Theorem~4.10]{KM}.
The calculation below fixes the energy normalization.
Orthogonality to zero-trace perturbations
gives the rearrangement energy splitting,
while the integrability of the reciprocal
weight provides a height estimate
independent of $s$.

Let $K_0$ denote the modified Bessel function
of the second kind of order zero. For $z>0$,
set $\omega(z)=zK_0(z)^2$ and define
\begin{equation}\label{eq:heat-mix}
T_zu
=
\int_0^\infty e^{t\Delta}u\,\dd\pi_z(t),
\qquad
\dd\pi_z(t)
=
\frac{e^{-t-z^2/(4t)}}{2K_0(z)}
\frac{\dd t}{t}.
\end{equation}
Throughout this subsection, $\nabla=\nabla_{x,z}$.

\begin{lemma}\label[lemma]{lem:bessel-ext}
For every $z>0$, $\pi_z$ is a probability measure,
and for every $u\in L^2(\R^n)$,
$T_zu\longrightarrow u$ in $L^2(\R^n)$ as $z\downarrow0$.
If $\mathscr H(u)<\infty$, then
\begin{equation}\label{eq:bessel-energy}
\mathscr H(u)
=
2\int_0^\infty\int_{\R^n}
\omega(z)|\nabla T_zu|^2\dd x\dd z.
\end{equation}

Moreover, for every $u\in\mathcal D(\mathscr H)$
and every $Y$ with weak derivatives satisfying
\[
\int_0^\infty\int_{\R^n}
\omega(z)|\nabla Y|^2\dd x\dd z<\infty,
\qquad
\sup_{z>0}\|Y(\cdot,z)\|_2<\infty,
\]
and $Y(\cdot,z)\to0$ in $L^2(\R^n)$
as $z\downarrow0$, one has
\[
\int_0^\infty\int_{\R^n}
\omega(z)\nabla T_zu\cdot
\nabla Y\dd x\dd z=0.
\]
\end{lemma}

\begin{proof}[\textnormal{\textbf{Proof}}]
The integral representation
\cite[Eq.~(10.32.10)]{NISTHandbook} gives
\[
2K_0(z)
=
\int_0^\infty
e^{-t-z^2/(4t)}\frac{\dd t}{t}.
\]
Hence $\pi_z$ is a probability measure.
Taking the Fourier transform in \eqref{eq:heat-mix},
we obtain
\[
\widehat{T_zu}(\xi)
=
m_k(z)\widehat u(\xi),
\qquad
m_k(z)=\frac{K_0(kz)}{K_0(z)},
\qquad
k=(1+|\xi|^2)^{1/2}.
\]
Since $K_0$ is positive and decreasing,
\[
0<m_k(z)\le1,
\qquad
m_k(z)\longrightarrow1
\quad\text{as }z\downarrow0.
\]
Plancherel's theorem and dominated convergence
therefore yield $T_zu\rightarrow u$ in $L^2(\R^n).$

The Bessel equation \cite[Eq.~(10.25.1)]{NISTHandbook}
$K_0^{\prime\prime}(z)+z^{-1}K_0^\prime(z)=K_0(z)$
implies
\[
m_k''
+
\left(\frac1z+2\frac{K_0'}{K_0}\right)m_k'
=
(k^2-1)m_k.
\]
Since $\omega(z)=zK_0(z)^2$, this is equivalent to $(\omega m_k')'
=
(k^2-1)\omega m_k.$

Set $\ell(z)=\log(2/z)-\gamma_{\mathrm E},$
where $\gamma_{\mathrm E}$ denotes Euler's constant.
By \cite[Eqs.~(10.31.2) and (10.29.3)]{NISTHandbook},
the following expansions hold as $z\downarrow0$:
\[
K_0(z)=\ell(z)+O\bigl(z^2\log(e/z)\bigr),
\qquad
K_0'(z)=-\frac1z+O\bigl(z\log(e/z)\bigr).
\]
Consequently, as $z\downarrow0$, uniformly for $k$
in compact subsets of $[1,\infty)$,
\[
\begin{aligned}
-\omega(z)m_k'(z)
&=-z\bigl[
kK_0'(kz)K_0(z)
-K_0(kz)K_0'(z)
\bigr]\rightarrow\log k.
\end{aligned}
\]
Similarly, the large-argument asymptotics
\cite[Eqs.~(10.40.2) and (10.40.4)]{NISTHandbook}
give, as $z\to\infty$, uniformly for $k$
in compact subsets of $[1,\infty)$, $\omega(z)m_k'(z)\rightarrow0.$

Multiplying the differential equation by $m_k$
and integrating by parts, we obtain
\[
\int_0^\infty
\omega(z)\bigl[
(m_k'(z))^2+(k^2-1)m_k(z)^2
\bigr]\dd z=
-\lim_{z\downarrow0}
\omega(z)m_k(z)m_k'(z)
=\log k.
\]
Since $k^2-1=|\xi|^2,\,
2\log k=\log(1+|\xi|^2),$
Plancherel's theorem and Tonelli's theorem yield
\[
\begin{aligned}
2\int_0^\infty\int_{\R^n}
\omega(z)|\nabla T_zu|^2\dd x\dd z=&
2\int_{\R^n}|\widehat u(\xi)|^2
\int_0^\infty
\omega(z)\bigl[
(m_k')^2+|\xi|^2m_k^2
\bigr]\dd z\dd\xi\\
=&
\int_{\R^n}
\log(1+|\xi|^2)
|\widehat u(\xi)|^2\dd\xi=\mathscr H(u).
\end{aligned}
\]
This proves \eqref{eq:bessel-energy}. Finally, the expansion of $K_0$ at zero gives $\omega(z)\asymp z\log^2(e/z)$ as $z\downarrow0,$
and hence
\[
\int_0^{1/4}\frac{\dd z}{\omega(z)}
\le
C\int_0^{1/4}
\frac{\dd z}{z\log^2(e/z)}
<\infty.
\]

The weight satisfies
$\omega,\omega^{-1}\in L^1_{\mathrm{loc}}([0,\infty))$
and $\int_0^\infty\omega^{-1}\dd z=\infty$;
the latter follows from
$\omega(z)\sim(\pi/2)e^{-2z}$ as $z\to\infty$.
The multiplier equation and
$\|T_zu\|_2\le\|u\|_2$ identify $T_zu$ as the
harmonic extension in~\cite[Theorem~4.9]{KM}.
The assumptions on $Y$ place it in the finite-energy
domain of~\cite[Definition~4.7]{KM}, with zero trace.
Its orthogonality to $T_zu$ therefore follows
from~\cite[Theorem~4.10]{KM}.
\end{proof}

We next apply \cref{lem:bessel-ext} to rearranged
extensions. Let $f$ satisfy the assumptions of
\cref{lem:fixed-energy}, with bounded support, and set
\[
g=f^*,
\qquad
U(x,z)=T_zf(x),
\qquad
V(\cdot,z)=U(\cdot,z)^*,
\qquad
W(x,z)=T_z\varphi_s(x).
\]
Since $T_z$ is a positive mixture of heat semigroups,
$U(\cdot,z)\ge0$. The $L^2$ contraction property of
Schwarz rearrangement \cite[Theorem~3.5]{LL}
gives, for $z,z'>0$,
\[
\|V(\cdot,z)-V(\cdot,z')\|_2
\le
\|U(\cdot,z)-U(\cdot,z')\|_2.
\]
Consequently, for almost every $z>0$,
$\|\partial_zV(\cdot,z)\|_2 \le \|\partial_zU(\cdot,z)\|_2$.
The classical P\'olya--Szeg\H{o} inequality
\cite[Lemma~7.17]{LL} also gives
\[
\int_{\R^n}|\nabla_xV(x,z)|^2\dd x
\le
\int_{\R^n}|\nabla_xU(x,z)|^2\dd x
\]
for almost every $z>0$. Hence
\[
\int_0^\infty\int_{\R^n}
\omega(z)|\nabla V|^2\dd x\dd z
\le
\int_0^\infty\int_{\R^n}
\omega(z)|\nabla U|^2\dd x\dd z.
\]

Moreover, the strong trace of $U$ and the
rearrangement contraction imply
$V(\cdot,z)\longrightarrow g$ in $L^2(\R^n)$ as $z\downarrow0$.
Set $Y(x,z)=V(x,z)-T_zg(x).$
Then $Y$ has strong zero trace, finite weighted
energy, and
$\sup_{z>0}\|Y(\cdot,z)\|_2 \le2\|f\|_2$.
Thus \cref{lem:bessel-ext} applies to $Y$. Orthogonality to $T_zg$ and $T_z(g-\varphi_s)$
gives
\[\int_0^\infty\int_{\R^n}
\omega|\nabla V|^2=
\int_0^\infty\int_{\R^n}
\omega|\nabla T_zg|^2
+
\int_0^\infty\int_{\R^n}
\omega|\nabla Y|^2,\]
and
\[
\int_0^\infty\int_{\R^n}
\omega|\nabla(V-W)|^2=
\int_0^\infty\int_{\R^n}
\omega|\nabla T_z(g-\varphi_s)|^2
+
\int_0^\infty\int_{\R^n}
\omega|\nabla Y|^2.
\]
Subtracting these identities and using
\eqref{eq:bessel-energy}, we obtain
\[
\begin{aligned}
\mathscr H(f)-\mathscr H(g)
+\mathscr H(g-\varphi_s)=
2\int_0^\infty\int_{\R^n}
\omega(z)\bigl[
|\nabla U|^2-|\nabla V|^2
+|\nabla(V-W)|^2
\bigr]\dd x\dd z.
\end{aligned}
\]

Set
\[
e_s(f)=\frac{\Es(f,f)-\nu_{1,s}}{s}.
\]
Combining the exact splitting with
\eqref{eq:fixed-energy}, we obtain
\[
\int_0^\infty\int_{\R^n}
\omega(z)|\nabla(V-W)|^2\dd x\dd z
\le C_ne_s(f),\quad \|g-\varphi_s\|_2^2\le C_ne_s(f).
\]

Since $V-W$ has strong $L^2$ trace
$g-\varphi_s$, the fundamental theorem of
calculus in $L^2$ and Cauchy--Schwarz give,
for every $0<z\le1/4$,
\[
\begin{aligned}
\|V(\cdot,z)-W(\cdot,z)\|_2
&\le\|g-\varphi_s\|_2+
\left(\int_0^z\omega(\zeta)^{-1}\dd\zeta\right)^{1/2}
\left(
\int_0^z
\omega(\zeta)
\|(V-W)_z(\cdot,\zeta)\|_2^2
\dd\zeta
\right)^{1/2}.
\end{aligned}
\]
The integrability of $\omega^{-1}$ near zero
and the preceding estimates yield
\begin{equation}\label{eq:bessel-slice}
\sup_{0<z\le1/4}
\|V(\cdot,z)-W(\cdot,z)\|_2
\le C_n\sqrt{e_s(f)}.
\end{equation}

Unlike the fractional extension weight,
whose reciprocal satisfies $\int_0^{1/4}z^{2s-1}\dd z
=
\frac{4^{-2s}}{2s},$
the reciprocal Bessel weight is integrable
with a bound independent of $s$.

\subsection{Uniform estimates for the ball extension}
\label{sec:zero-endpoint}

We establish estimates for the ball extension $T_z\varphi_s$
that are uniform as $s\downarrow0$. The radial lower bounds
keep the moving and fixed averaging denominators positive.
The vertical variation bound controls the remaining error
near height zero. The lower bounds use
\cref{lem:small-ball-profile} and the positive representation
of the radial derivative; the vertical estimate follows
from the Gaussian mixture in \eqref{eq:heat-mix}.

For $r<1$ and $z>0$, set
\[
v_0(r,z)=(T_z\varphi_s)((1-r)e_1),
\qquad
p_0(r,z)=\partial_r v_0(r,z).
\]
Fix $\chi_0\in C_c^\infty((-2,4))$ satisfying
$0\le\chi_0\le1$ and $\chi_0=1$ on $[-1,3]$.

\begin{lemma}\label[lemma]{lem:bessel-profile}
There exist $h_0\in(0,1/64]$ and $c,C>0$,
depending only on $n$, such that the following
estimates hold for every $0<s<s_0$.

(i) For $0<z<h_0$ and $z\le r\le2z$,
\[
p_0(r,z)\ge cz^{b_0-1},
\qquad
|\nabla_{r,z}p_0(r,z)|
\le\frac{C}{z}p_0(r,z).
\]

(ii) For $0<z\le h<h_0$,
\[
\int_{-2h}^{4h}
p_0(r,z)\chi_0(r/h)\dd r
\ge ch^{b_0}.
\]

(iii) For $0<h<h_0$,
\[
\int_0^h\int_{-2h}^{4h}
|\partial_zv_0(r,z)|\dd r\dd z
\le Ch.
\]
\end{lemma}

\begin{proof}[\textnormal{\textbf{Proof}}]
\smallskip
\noindent
\textbf{Step 1: Positive radial derivative and kernel estimates.} Let $\Phi_s$ be the right-continuous radial
representative of $\varphi_s$. Its monotonicity
gives a finite positive Stieltjes measure
$\mu_s$ on $(0,1]$ such that (similar to \cref{sec:radial-derivatives}) $\varphi_s(x)
=
\int_{(0,1]}\one_{B_\tau}(x)\dd\mu_s(\tau).$
By \cref{lem:small-ball-profile},
\[
\mu_s((0,1])\le C_n,
\qquad
\mu_s([1-h,1])\ge c_nh^{a_0},
\quad 0<h<1.
\]

For every integer $d\ge1$, the convolution
kernel of $T_z$ on $\R^d$ is
\[
P_z^{(d)}(x)
=
\frac1{2K_0(z)(4\pi)^{d/2}}
\int_0^\infty
t^{-1-d/2}
e^{-t-(z^2+|x|^2)/(4t)}\dd t.
\]
As in \cref{sec:radial-derivatives},
Gauss--Green and angular integration by parts
give, 
\[
-\partial_\rho
\bigl(H_t^{(n)}*\one_{B_\tau}\bigr)(\rho e_1)=
\frac{\rho}{\tau}
\int_{\partial B_\tau^{n+2}}
H_t^{(n+2)}(\rho e_1-y)
\dd\mathscr H^{n+1}(y),
\]
where $H_t^{(d)}(x)
=
(4\pi t)^{-d/2}e^{-|x|^2/(4t)}.$
Integrating against $\pi_z$ in
\eqref{eq:heat-mix} yields
\begin{equation}\label{eq:bessel-lift}
-\partial_\rho
\bigl(P_z^{(n)}*\one_{B_\tau}\bigr)(\rho e_1)=
\frac{\rho}{\tau}
\int_{\partial B_\tau^{n+2}}
P_z^{(n+2)}(\rho e_1-y)
\dd\mathscr H^{n+1}(y),\quad \rho,\tau,z>0.
\end{equation}

Set $k_\tau(\rho,z)
=
-\partial_\rho
\bigl(P_z^{(n)}*\one_{B_\tau}\bigr)(\rho e_1),$
where $k_\tau(\rho,z)>0$ for $\rho,\tau,z>0$. Since $\rho=1-r$, the layer representation
and \eqref{eq:bessel-lift} give $p_0(r,z)
=
\int_{(0,1]}k_\tau(1-r,z)\dd\mu_s(\tau).$

For $d\ge1$, write
\[
I_d(q)
=
\int_0^\infty
t^{-1-d/2}e^{-t-q^2/(4t)}\dd t,
\qquad
q=(|x|^2+z^2)^{1/2}.
\]
The substitution $t=q^2v$ gives
\[
I_d(q)
=
q^{-d}\int_0^\infty
v^{-1-d/2}e^{-q^2v-1/(4v)}\dd v.
\]
For $0<q\le4$, the integral on the right
is bounded above and below by positive
constants depending only on $d$. Hence
$I_d(q)\asymp q^{-d}$ and $I_{d+2}(q)\le C_dq^{-2}I_d(q)$.
Differentiating under the integral,
\[
\partial_{x_j}I_d(q)
=-\frac{x_j}{2}I_{d+2}(q),
\qquad
\partial_zI_d(q)
=-\frac z2I_{d+2}(q).
\]
Moreover, the Bessel expansions
\cite[Eqs.~(10.29.3) and (10.31.2)]{NISTHandbook}
give $|K_0'(z)|/K_0(z)\le C/z$.
Consequently, for $0<z\le1/4$ and $q\le4$,
\[
P_z^{(d)}(x)
\asymp\frac{q^{-d}}{K_0(z)},
\qquad
|\nabla_{x,z}P_z^{(d)}(x)|
\le\frac{C_d}{z}P_z^{(d)}(x).
\]

Fix $\rho,\tau\in[3/4,5/4]$ and
$0<z\le h_0$. Set $\ell=z+|\rho-\tau|.$
A spherical cap of geodesic radius $c\ell$
centered at $\tau e_1$ on
$\partial B_\tau^{n+2}$ has measure at least
$c_n\ell^{n+1}$. On this cap, $(z^2+|\rho e_1-y|^2)^{1/2}\le C\ell.$
Using the kernel lower bound in
\eqref{eq:bessel-lift}, we obtain
\[
k_\tau(\rho,z)
\ge
\frac{c_n}{K_0(z)(z+|\rho-\tau|)}.
\]

If $z\le r\le2z$ and $\tau\in[1-z,1]$,
then $|(1-r)-\tau|\le2z$. Therefore
\[
p_0(r,z)\ge
\frac{c_n}{zK_0(z)}
\mu_s([1-z,1])\ge
\frac{c_nz^{a_0-1}}{K_0(z)}
\ge cz^{b_0-1}.
\]
The last inequality follows from
$a_0<b_0$ and
$K_0(z)\asymp\log(e/z)$ as $z\downarrow0$.

For $\rho\in[3/4,5/4]$, $\tau\in(0,1]$,
and $0<z\le h_0$, the kernel derivative bound
and \eqref{eq:bessel-lift} give
$|\nabla_{\rho,z}k_\tau(\rho,z)|
\le Cz^{-1}k_\tau(\rho,z)$.
Integrating against $\mu_s$, we obtain
$|\nabla_{r,z}p_0(r,z)|
\le Cz^{-1}p_0(r,z)$.

\smallskip
\noindent
\textbf{Step 2: The fixed-interval lower bound.}

Let $0<z\le h<h_0$ and
$\tau\in[1-h,1]$. Put $d_\tau=1-\tau\in[0,h].$
Since $[d_\tau-h,d_\tau+h]\subset[-h,2h],$
the cutoff $\chi_0(r/h)$ equals one
on this interval. The kernel lower bound
from Step 1 gives
\[
\begin{aligned}
\int_{-2h}^{4h}
p_0(r,z)\chi_0(r/h)\dd r&\ge
\frac c{K_0(z)}
\int_{[1-h,1]}
\int_{d_\tau-h}^{d_\tau+h}
\frac{\dd r}{z+|r-d_\tau|}
\dd\mu_s(\tau)\\
&=
\frac{2c\,\mu_s([1-h,1])}{K_0(z)}
\log(1+h/z)\ge
ch^{a_0}\frac{\log(1+h/z)}{K_0(z)}.
\end{aligned}
\]
Since $0<z\le h<h_0$,
\[
\begin{aligned}
\frac{\log(1+h/z)}{K_0(z)}
&\ge
c\frac{1+\log(h/z)}
{\log(e/h)+\log(h/z)}\ge
\frac c{\log(e/h)}
\ge ch^{b_0-a_0}.
\end{aligned}
\]
Consequently,
\[
\int_{-2h}^{4h}
p_0(r,z)\chi_0(r/h)\dd r
\ge ch^{b_0}.
\]

\smallskip
\noindent
\textbf{Step 3: Uniform vertical total variation.}

For $x\in\R^n$ and $\tau\in(0,1]$, set $G_{x,\tau}(t)
=
(e^{t\Delta}\one_{B_\tau})(x),\,t>0.$
If $Z$ is a standard Gaussian vector in
$\R^n$, then $G_{x,\tau}(t)
=
\mathbb E\,
\one_{B_\tau}(x+\sqrt{2t}\,Z).$
For each fixed $Z$, the intersection of
the ray $\{x+\sqrt{2t}\,Z:t>0\}$
with $B_\tau$ is an interval, possibly empty.
The corresponding indicator therefore
has total variation at most two.
Taking expectations gives $\operatorname{Var}_{t>0}G_{x,\tau}\le2.$

For $0<z_1<z_2$, the ratio
\[
\frac{\dd\pi_{z_2}}{\dd\pi_{z_1}}(t)
=
\frac{K_0(z_1)}{K_0(z_2)}
\exp\left(-\frac{z_2^2-z_1^2}{4t}\right)
\]
is nondecreasing in $t$.
Since $\pi_{z_1}$ and $\pi_{z_2}$
are probability measures, their tails $F_z(t)=\pi_z((t,\infty))$
satisfy $F_{z_2}(t)\ge F_{z_1}(t),\,t>0.$

Let $DG_{x,\tau}$ be the signed
Stieltjes derivative of $G_{x,\tau}$.
Fubini's theorem gives
\[
\int_0^\infty G_{x,\tau}(t)\dd\pi_z(t)
=
G_{x,\tau}(0+)
+
\int_{(0,\infty)}
F_z(t)\dd DG_{x,\tau}(t).
\]
Hence, for every
$0<z_0<z_1<\cdots<z_N$,
\[
\begin{aligned}
\sum_{j=1}^N
\left|
\int G_{x,\tau}\dd\pi_{z_j}
-
\int G_{x,\tau}\dd\pi_{z_{j-1}}
\right|&\le
\int_{(0,\infty)}
\sum_{j=1}^N
\bigl(F_{z_j}(t)-F_{z_{j-1}}(t)\bigr)
\dd|DG_{x,\tau}|(t)\\
&\le
|DG_{x,\tau}|((0,\infty))
\le2.
\end{aligned}
\]
Since $\int_0^\infty G_{x,\tau}(t)\dd\pi_z(t)
=
(P_z^{(n)}*\one_{B_\tau})(x)$
and the right-hand side is smooth
for $z>0$, we obtain
\[
\int_0^h
\left|
\partial_z
(P_z^{(n)}*\one_{B_\tau})(x)
\right|\dd z
\le2.
\]

Finally, the layer representation,
Tonelli's theorem, and the bound
$\mu_s((0,1])\le C_n$ give
\[
\begin{aligned}
\int_0^h\int_{-2h}^{4h}
|\partial_zv_0(r,z)|\dd r\dd z&\le
\int_{(0,1]}
\int_{-2h}^{4h}
\int_0^h
\left|
\partial_z
(P_z^{(n)}*\one_{B_\tau})
((1-r)e_1)
\right|
\dd z\dd r\dd\mu_s(\tau)\\
&\le
12h\,\mu_s((0,1])
\le C_nh.
\end{aligned}
\]
This completes the proof.
\end{proof}

\subsection{Recovering the asymmetry with dimensional constants}

Let $D\subset\R^n$ be a bounded measurable set with
$|D|=\omega_n$, and let $f\in\mathcal H^s(\R^n)$
satisfy $f\ge0$, $\|f\|_2=1$, and
$f=0$ a.e. on $D^c$.
Set
\[
U(x,z)=T_zf(x),\qquad
V(\cdot,z)=U(\cdot,z)^*,\qquad
W(x,z)=T_z\varphi_s(x).
\]
We use the radial coordinates and notation
$r,v,v_0,p,p_0,Q,F,J$ from \cref{sec:levels}.
In particular,
$v(r,z)=V((1-r)e_1,z)$, $F=v-v_0$, and $p=v_r$.

We first verify that the horizontal level-set estimates
and the weak flux identity from \cref{sec:levels}
apply to the Bessel extension. For every $z>0$, the function $U(\cdot,z)$ is
strictly positive, real analytic, nonconstant,
and vanishes at spatial infinity. Indeed, the
Fourier multiplier of $T_z$ is
\[
\frac{K_0(z\sqrt{1+|\xi|^2})}{K_0(z)},
\]
which, together with its derivatives, decays
exponentially in $|\xi|$ on compact positive-height
intervals. Hence the horizontal critical set and
every positive level surface of $U(\cdot,z)$
have zero Lebesgue measure.

Positive superlevel sets with thresholds bounded
away from zero are uniformly bounded when $z$
ranges over a compact subset of $(0,\infty)$.
Moreover, the horizontal and vertical derivatives
of $U$ belong locally to $L^2$ in positive height. Thus the coarea identities
\eqref{eq:coarea-horizontal} and
\eqref{eq:coarea-vertical}, the horizontal estimate
in \cref{lem:horizontal}, and the weak change of
variables in \cref{lem:flux} remain valid.
In particular, on $\mathcal R=(-1/3,1/3)\times(0,1/4),$
we have
$\partial_z(pQ) = J+\partial_r(v_zQ)-v_zQ_r$
in distributions, and $|Q_r|\le C_n$ a.e. on $\mathcal R.$ The exact energy splitting following
\cref{lem:bessel-ext} and
\eqref{eq:fixed-energy} give
\[
\begin{aligned}
&\int_0^\infty\int_{\R^n}
\omega(z)\bigl(
|\nabla U|^2-|\nabla V|^2
+|\nabla(V-W)|^2
\bigr)\dd x\dd z\le C_ne_s(f).
\end{aligned}
\]

To transfer this estimate to $\mathcal R$,
recall that the horizontal and vertical
coarea identities have respective densities $\frac{D_H+D_I}{a},\,
\frac{D_V}{a},$
where $a=\int_\Sigma|\nabla_xU|^{-1}$.
Since $p=\frac{P_\rho}{a},\,
|\dd t|=p|\dd\rho|,$
the change of variables gives
\[
\frac{D_H+D_I+D_V}{a}|\dd t|
=
\frac{p^2}{P_\rho}
(D_H+D_I+D_V)|\dd\rho|.
\]
By \cref{lem:horizontal} and the definition of $J$,
$p^2Q^2+p^2(Q_r)_-^2+|J|^2 \le C_np^2(D_H+D_I+D_V)$.
Moreover, $P_{1-r}\asymp1$ on $\mathcal R$,
and the radial part of
$\int\omega|\nabla(V-W)|^2$
controls $\int_{\mathcal R}\omega|\nabla F|^2$.

Consequently, for a dimensional constant
$C_*>0$ sufficiently large, we obtain
\begin{equation}\label{eq:uniform-action}
\iint_{\mathcal R}
\omega(z)\bigl(
|\nabla F|^2+p^2Q^2
+p^2(Q_r)_-^2+|J|^2
\bigr)\dd r\dd z
\le\delta,
\qquad
\delta=C_*e_s(f).
\end{equation}

We now combine \cref{lem:bessel-profile} with
\eqref{eq:uniform-action} to estimate the level-set
asymmetry at height zero. The $L^2$ distance from
$\varphi_s$ also controls the part of $D$ on which
$f$ vanishes. Together, these estimates recover
$\cA(D)$ with a dimensional constant.

\begin{lemma}
\label[lemma]{lem:uniform-corner}
There exist $s_0>0$ and $C_n>0$ such that,
for every $0<s<s_0$ and every $D,f$
as above, $\cA(D)^2\le C_ne_s(f)$.
\end{lemma}

\begin{proof}[\textnormal{\textbf{Proof}}]
We follow the moving- and fixed-averaging argument
in the proof of \cref{thm:functional}, using the
uniform estimates established above.
Write $\delta=C_*e_s(f)$ as in
\eqref{eq:uniform-action}.
If $\delta\ge\delta_0$, the conclusion follows
from $\cA(D)\le2$, for a fixed $\delta_0>0$
depending only on $n$.
We henceforth assume $0<\delta<\delta_0$.

\smallskip
\noindent
\textbf{Step 1: Uniform trace estimate and transition height.}

By radial integration and \eqref{eq:bessel-slice}, $\sup_{0<z\le1/4}
\int_{-1/3}^{1/3}|F(r,z)|^2\dd r
\le C_n\delta.$
Hence, for every $\psi_h\in C_c^\infty((-2h,4h))$
satisfying $\|\psi_h\|_\infty
+h\|\psi_h'\|_\infty\le C_1$,
integration by parts and Cauchy--Schwarz give
\begin{equation}\label{eq:uniform-window}
\left|\int F_r(r,z)\psi_h(r)\dd r\right|
\le CC_1h^{-1/2}\sqrt\delta
\end{equation}
uniformly for $0<z\le1/4$, provided $h$ is
sufficiently small.

Fix $z_0\in(0,h_0)$ sufficiently small,
depending only on $n$, and set $h=\delta^{\frac1{2(1-b_0)}}=\delta^{4/7}.$
Since $b_0=1/8$, $h^{1-b_0}=\sqrt\delta,\,
\sqrt\delta\,h^{-1/2-b_0}=\delta^{1/7}.$
Decreasing $\delta_0$ if necessary, we may
assume $h<z_0/4$ and that all averaging
intervals below lie in $\mathcal R$.

\smallskip
\noindent
\textbf{Step 2: Moving averages for $h\le z\le z_0$.}

Choose $\chi\in C_c^\infty((1,2))$ with
$\chi\ge0$ and $\int\chi=1$. Set
\[
I_z=(z,2z),\qquad
\zeta(r,z)=\frac{z^{b_0-1}\chi(r/z)}{p_0(r,z)},
\]
and define
\[
M(z)=\int p\zeta\,\dd r,\qquad
N(z)=\int pQ\zeta\,\dd r,\qquad
\overline Q(z)=\frac{N(z)}{M(z)}.
\]
By \cref{lem:bessel-profile},
\[
0\le\zeta\le C,\qquad
|\zeta_r|+|\zeta_z|\le\frac Cz,\qquad
\int p_0\zeta\,\dd r=z^{b_0}.
\]
Using \eqref{eq:uniform-window} at scale $z$,
\[
|M(z)-z^{b_0}|
=\left|\int F_r\zeta\,\dd r\right|
\le Cz^{-1/2}\sqrt\delta.
\]
Consequently, $\frac{|M(z)-z^{b_0}|}{z^{b_0}}
\le C\delta^{1/7},$
and, after reducing $\delta_0$, we obtain $M(z)\ge\tfrac12z^{b_0},\,h\le z\le z_0.$
Since $p\zeta\ge0$ and $Q(\cdot,z)$ is
$C_n$-Lipschitz,
$|Q(r,z)-\overline Q(z)|\le C_nz$ for $r\in I_z$.

As in the moving-average calculation in the
proof of \cref{thm:functional}, the weak flux
identity and
\[
\partial_z(p_0\zeta)
=\frac{b_0}{z}p_0\zeta
-\partial_r\left(\frac rz p_0\zeta\right)
\]
give, for almost every $z\in(h,z_0)$,
\[
\begin{aligned}
M\overline Q'
={}&\int J\zeta\,\dd r
+\int\frac rz p_0\zeta Q_r\,\dd r
-\int F_zQ_r\zeta\,\dd r+\int(Q-\overline Q)
\left[
F_r\left(\zeta_z-\frac{b_0}{z}\zeta\right)
-F_z\zeta_r
\right]\dd r.
\end{aligned}
\]
Here and below, the radial integrals in
the moving averages are over $I_z$.

Since $1\le r/z\le2$, $|Q_r|\le C_n$, and $p_0(Q_r)_-\le p(Q_r)_-+C_n|F_r|,$
the preceding identity and Cauchy--Schwarz inequality yield $(\overline Q'(z))_-
\le Cz^{1/2-b_0}e(z)^{1/2},$
where
\[
e(z)=
\|J(\cdot,z)\|_{L^2(I_z)}^2
+\|p(Q_r)_-(\cdot,z)\|_{L^2(I_z)}^2
+\|\nabla F(\cdot,z)\|_{L^2(I_z)}^2.
\]
By \eqref{eq:uniform-action}, $\int_0^{z_0}\omega(z)e(z)\dd z\le\delta.$
Since $b_0<1/2$ and
$\omega(z)\asymp z\log^2(e/z)$, $\int_0^{z_0}
\frac{z^{1-2b_0}}{\omega(z)}\dd z<\infty.$
Weighted Cauchy--Schwarz inequality therefore gives
$\int_h^{z_0}(\overline Q'(z))_-\dd z \le C\sqrt\delta$.

Moreover, $\|\zeta(\cdot,z)\|_2^2\le Cz$
and the lower bound for $M$ imply
\[
\overline Q(z)^2
\le Cz^{1-2b_0}
\int_{I_z}p(r,z)^2Q(r,z)^2\dd r.
\]
Using \eqref{eq:uniform-action} on
$z\in[z_0/2,z_0]$, we obtain $\int_{z_0/2}^{z_0}\overline Q(z)^2\dd z
\le C\delta.$
Hence some $z_*\in[z_0/2,z_0]$ satisfies
$\overline Q(z_*)\le C\sqrt\delta$.
By absolute continuity,
\[
\overline Q(h)
\le\overline Q(z_*)
+\int_h^{z_*}(\overline Q'(z))_-\dd z
\le C\sqrt\delta.
\]

\smallskip
\noindent
\textbf{Step 3: Fixed averages for $0<z\le h$.}

Set $\chi_h(r)=\chi_0(r/h)$ and define
\[
M_h(z)=\int p\chi_h\,\dd r,\qquad
N_h(z)=\int pQ\chi_h\,\dd r,\qquad
\overline Q_h(z)=\frac{N_h(z)}{M_h(z)}.
\]
By \cref{lem:bessel-profile} and
\eqref{eq:uniform-window},
\[
M_h(z)\ge ch^{b_0}-Ch^{-1/2}\sqrt\delta
\ge\tfrac c2h^{b_0},
\qquad 0<z\le h,
\]
where the last inequality follows from
$\sqrt\delta\,h^{-1/2-b_0}=\delta^{1/7}$.

The fixed-average calculation in the proof
of \cref{thm:functional} gives
\[
M_h\overline Q_h'
={}\int J\chi_h\,\dd r
-\int v_zQ_r\chi_h\,\dd r
-\int v_z(Q-\overline Q_h)\chi_h'\,\dd r.
\]
Since $p\chi_h\ge0$, $|Q_r|\le C_n$,
and $Q(\cdot,z)$ is $C_n$-Lipschitz, $|Q(r,z)-\overline Q_h(z)|\le C_nh$
on the support of $\chi_h$. Thus
\[
|\overline Q_h'(z)|
\le Ch^{-b_0}
\int_{-2h}^{4h}
\bigl(|J|+|F_z|+|(v_0)_z|\bigr)\dd r.
\]

By \eqref{eq:uniform-action} and
the integrability of $\omega^{-1}$,
\[
\begin{aligned}
&\int_0^h\int_{-2h}^{4h}
(|J|+|F_z|)\dd r\dd z\le C\sqrt\delta
\left(h\int_0^h\omega(z)^{-1}\dd z\right)^{1/2}
\le C\sqrt{h\delta}.
\end{aligned}
\]
Moreover, \cref{lem:bessel-profile} gives $\int_0^h\int_{-2h}^{4h}
|(v_0)_z|\dd r\dd z\le Ch.$
Consequently,
\[
\begin{aligned}
\int_0^h|\overline Q_h'(z)|\dd z
&\le C\left(
h^{1/2-b_0}\sqrt\delta+h^{1-b_0}
\right)
\le C\sqrt\delta.
\end{aligned}
\]

At positive heights, the continuity of
$v,Q$ and the identity $p\,\dd r=\dd_rv$
ensure that these averages agree with their
absolutely continuous representatives.
At $z=h$, both averages are taken over
intervals contained in $(-2h,4h)$, so $|\overline Q_h(h)-\overline Q(h)|\le C_nh.$
Similarly, for every $0<z\le h$, $|Q(0,z)-\overline Q_h(z)|\le C_nh.$
It follows that
\[
\begin{aligned}
\limsup_{z\downarrow0}Q(0,z)
&\le\overline Q(h)+C_nh
+\int_0^h|\overline Q_h'(z)|\dd z\le C\sqrt\delta,
\end{aligned}
\]
where $h=\delta^{4/7}\le\sqrt\delta$.
Since $Q(0,z)=q(1,z)$, $\limsup_{z\downarrow0}q(1,z)
\le C\sqrt\delta.$

\smallskip
\noindent
\textbf{Step 4: Recovery of the original set.}

Let
\[
S_f=\{f>0\},\qquad
\sigma=\frac{|S_f|}{\omega_n},\qquad
d_\sigma=1-\sigma^{1/n}.
\]
Since $f^*$ vanishes outside
$B_{\sigma^{1/n}}$, \cref{lem:small-ball-profile}
gives
\[
\begin{aligned}
\|f^*-\varphi_s\|_2^2
&\ge\int_{1-d_\sigma/2<|x|<1}
\varphi_s(x)^2\dd x\ge c_nd_\sigma^{1+2a_0}.
\end{aligned}
\]
By \eqref{eq:fixed-energy},
$\|f^*-\varphi_s\|_2^2\le C_n\delta$.
Since $a_0=1/16$ and $1-\sigma\le nd_\sigma$,
$|D\setminus S_f| =\omega_n(1-\sigma) \le C_n\delta^{8/9} \le C_n\sqrt\delta$.

For $z>0$, let $E_z=E_{1,z}$, so that
$|E_z|=|D|=\omega_n$.
As in Step~3 of the proof of \cref{thm:functional},
the superlevel-set property of $E_z$ and
\cref{lem:bessel-ext} give
\[
\int_{D\setminus E_z}f\dd x
\le(2\omega_n)^{1/2}\|T_zf-f\|_2
\longrightarrow0
\quad\text{as }z\downarrow0.
\]
The same argument then yields
\[
\limsup_{z\downarrow0}|D\triangle E_z|
\le2|D\setminus S_f|
\le C_n\sqrt\delta.
\]
Combining this with
$\limsup_{z\downarrow0}q(1,z)\le C_n\sqrt\delta$
and $\omega_n\cA(D)\le|D\triangle E_z|+q(1,z)$,
we obtain $\cA(D)^2\le C_ne_s(f)$. If $\delta=0$, we apply the preceding estimates
with an arbitrary positive upper bound in place
of $\delta$ and let that bound tend to zero.
\end{proof}

\subsection{Sharpness as \texorpdfstring{$s\downarrow0$}{} and the logarithmic limit}

We complete the proofs of \cref{thm:small-order,thm:log-endpoint}.
The upper bounds follow by testing the ball eigenfunction
on volume-preserving ellipsoids. We keep the remainder
in the angular expansion uniform as $s\downarrow0$.

\begin{proof}[\textnormal{\textbf{Proof of \cref{thm:small-order}}}]
\smallskip
\noindent
\textbf{Step 1: The uniform lower bound.} Let $D\subset\R^n$ be bounded and open, with
$|D|=\omega_n$. For every real
$u\in C_c^\infty(D)$ with $\|u\|_2=1$,
set $f=|u|$. Then $f\in\mathcal H^s(\R^n)$,
$f=0$ almost everywhere on $D^c$, and
the fractional Dirichlet form satisfies $\Es(f,f)\le\Es(u,u).$
Applying \cref{lem:uniform-corner} to $f$ gives
$c_n s\cA(D)^2\le \Es(f,f)-\nu_{1,s}\le \Es(u,u)-\nu_{1,s}$.
Taking the infimum over all such $u$, we obtain
$\lambda_{1}^{s}(D)-\nu_{1,s} \ge c_n s\cA(D)^2$.

Fractional homogeneity gives the estimate at every
finite positive volume. By \cref{rem:exhaustion}, it
also holds for unbounded open sets of finite measure,
with the same dimensional constant.

\smallskip
\noindent

\smallskip
\noindent
\textbf{Step 2: Optimality of the order in $s$.}
Consider the volume-preserving ellipsoids
$E_\eps=T_\eps B$ introduced in
Step~2 of the proof of \cref{thm:main}.
Let $\varphi_s$ be the normalized first
fractional eigenfunction on $B$, and set
$u_{s,\eps}(x)=\varphi_s(T_\eps^{-1}x)$.
Then $u_{s,\eps}\in\mathcal H_0^s(E_\eps)$
and $\|u_{s,\eps}\|_2=1$.
Since $\widehat{\varphi_s}$ is radial,
the Fourier change of variables gives $\Es(u_{s,\eps},u_{s,\eps})
=
\nu_{1,s}M_s(\eps).$
By \eqref{eq:affine-angular}, $0\le M_s(\eps)-1\le C_ns\eps^2$
uniformly for $0<s<s_0$ and
$|\eps|\le\eps_0(n)$.
Since $\nu_{1,s}\to1$ as $s\downarrow0$,
we obtain
\[
0\le
\lambda_{1}^{s}(E_\eps)-\nu_{1,s}
\le
\nu_{1,s}\bigl(M_s(\eps)-1\bigr)
\le C_ns\eps^2.
\]
Moreover, \cite[Lemma~5.1]{GNR} gives
$\cA(E_\eps)\asymp_n|\eps|$.
Together with \eqref{eq:uniform-small},
this yields
$c_ns\eps^2 \le \lambda_{1}^{s}(E_\eps)-\nu_{1,s} \le C_ns\eps^2$.
Fixing any $0<|\eps|<\eps_0(n)$
gives $\kappa_n(s)\le C_ns$.
The reverse bound follows from
\eqref{eq:uniform-small}.
\end{proof}

The logarithmic inequality follows by letting
$s\downarrow0$ in \eqref{eq:uniform-small}
for each fixed test function.
The optimality of the quadratic exponent
follows from the same ellipsoids.

\begin{proof}[\textnormal{\textbf{Proof of \cref{thm:log-endpoint}}}]
\smallskip
\noindent
\textbf{Step 1: The logarithmic lower bound.}

Let $D\subset\R^n$ be open, with
$|D|=\omega_n$. For every real
$u\in C_c^\infty(D)$ satisfying
$\|u\|_2=1$, the Rayleigh principle
and \eqref{eq:uniform-small} give
\[
\frac{\Es(u,u)-1}{s}
\ge
\frac{\nu_{1,s}-1}{s}
+c_n\cA(D)^2,
\qquad 0<s<s_0.
\]

We pass to the limit for this fixed function $u$.
For $0<x\le1$, $\left|\frac{x^s-1}{s}\right|
\le|\log x|,$
while for $x\ge1$ and $0<s<s_0$, $0\le\frac{x^s-1}{s}
\le x^{s_0}\log x.$
Since $u\in C_c^\infty(D)$,
its Fourier transform is bounded and
rapidly decreasing. Moreover, $\int_{|\xi|<1}
|\log|\xi|^2|\dd\xi<\infty.$
Dominated convergence therefore yields
\[
\lim_{s\downarrow0}
\frac{\Es(u,u)-1}{s}
=
\int_{\R^n}
\log|\xi|^2|\widehat u(\xi)|^2\dd\xi.
\]
By \eqref{eq:small-ball-spectrum}, $\lim_{s\downarrow0}\frac{\nu_{1,s}-1}{s}
=
\lambda_1^{\ln}(B).$
Consequently,
\[
\int_{\R^n}
\log|\xi|^2|\widehat u(\xi)|^2\dd\xi
\ge
\lambda_1^{\ln}(B)
+c_n\cA(D)^2.
\]
Taking the infimum over all normalized
$u\in C_c^\infty(D)$ gives
\[
\lambda_1^{\ln}(D)-\lambda_1^{\ln}(B)
\ge c_n\cA(D)^2.
\]
For $t>0$, the unitary dilation
$u(x)\mapsto t^{-n/2}u(x/t)$ maps
$\mathcal H_0^{\ln}(D)$ onto
$\mathcal H_0^{\ln}(tD)$ and shifts the
logarithmic Rayleigh quotient by $-2\log t$.
Applying this identity with $t=R_\Omega$ to
$D=R_\Omega^{-1}\Omega$ and to $B$
proves \eqref{eq:log-sharp};
cf.~\cite[Lemma~5.1]{CCHua}.

\smallskip
\noindent
\textbf{Step 2: Optimality of the quadratic exponent.}

Let $E_\varepsilon=T_\varepsilon B$
be the ellipsoids from the preceding proof.
For each fixed sufficiently small $\varepsilon$,
both $B$ and $E_\varepsilon$ are smooth bounded
domains. Thus \cite[Theorem~1.1(i)]{FJW}
applies to both domains and gives
\[
\nu_{1,s}=1+s\lambda_1^{\ln}(B)+o(s),\quad
\lambda_{1}^{s}(E_\varepsilon)=1+s\lambda_1^{\ln}(E_\varepsilon)+o(s),\quad s\downarrow0.
\]

From Step 2 of the preceding proof,
\[
0\le
\lambda_{1}^{s}(E_\varepsilon)-\nu_{1,s}
\le\nu_{1,s}\bigl(M_s(\varepsilon)-1\bigr).
\]
Dividing by $s$ and letting $s\downarrow0$,
we obtain
\[
0\le
\lambda_1^{\ln}(E_\varepsilon)
-\lambda_1^{\ln}(B)\le
\fint_{\sphere^{n-1}}
\log|T_\varepsilon^{-T}\theta|^2
\dd\mathscr H^{n-1}(\theta).
\]
Using the angular expansion and spherical
moments computed above, we have
\[
\begin{aligned}
&\fint_{\sphere^{n-1}}
\log|T_\varepsilon^{-T}\theta|^2
\dd\mathscr H^{n-1}(\theta)=
\frac4{n+2}\varepsilon^2
+O_n(\varepsilon^4).
\end{aligned}
\]
Here the fourth-order remainder follows
from smoothness and the evenness of the
spherical average under
$\varepsilon\mapsto-\varepsilon$. Consequently, for sufficiently small
$|\varepsilon|$,
$0\le \lambda_1^{\ln}(E_\varepsilon) -\lambda_1^{\ln}(B) \le C_n\varepsilon^2$.
This proves the optimality of the
quadratic exponent.
\end{proof}

\medskip
\noindent\textbf{Conflict of interest.}
The authors declare no conflict of interest.

\medskip
\noindent\textbf{Data availability.}
No datasets were generated or analyzed during this study.

\medskip
\noindent\textbf{AI disclosure.}
The problem studied in this paper has been under
consideration since the completion of~\cite{CCHua}.
Although our earlier approach did not yield the sharp
quadratic stability estimate, subsequent developments
in~\cite{GMR,GNR}, particularly the ideas in~\cite{GNR},
led us to revisit the problem and complete the proof.
The main results were formulated and proved by the authors.

ChatGPT (GPT-6) was used to assist with specific integral
calculations and to improve the writing and presentation
of the manuscript. All mathematical arguments in the
final manuscript have been independently verified and
rewritten by the authors. The authors take full
responsibility for the correctness and content of the paper.

\end{document}